\documentclass[arxiv]{bbpaper}

\usepackage{mathtools}
\mathtoolsset{showonlyrefs}
\usepackage{enumitem}
\RemoveFromHook{env/theorem/before}[bbpaper]
\RemoveFromHook{env/lemma/before}[bbpaper]
\RemoveFromHook{env/proposition/before}[bbpaper]
\RemoveFromHook{env/corollary/before}[bbpaper]
\RemoveFromHook{env/assumption/before}[bbpaper]
\RemoveFromHook{env/remark/before}[bbpaper]
\makeatletter
\let\c@lemma\c@theorem
\let\c@proposition\c@theorem
\let\c@corollary\c@theorem
\makeatother

\counterwithout{assumption}{section}
\counterwithout{remark}{section}
\newtheorem*{theorem*}{Theorem}

\newcommand{\R}{\mathbb{R}}
\newcommand{\Sph}{\mathbb{S}}

\usepackage{todonotes}
\usepackage{orcidlink}

\colorlet{darkblue}{blue!90!black}
\colorlet{darkred}{red!90!black}
\colorlet{dr}{red!90!black}

\title{Exact small-noise asymptotics of the top Lyapunov exponent for a stochastic Euler triad}
\author{Ketan Kalgi and Sam Punshon-Smith\texorpdfstring{\,}{}\orcidlink{0000-0003-1827-220X}}
\institute{Department of Mathematics, Tulane University, New Orleans, LA 70118, USA\\
\email{\href{mailto:kkalgi@tulane.edu}{kkalgi@tulane.edu}, \href{mailto:spunshonsmith@tulane.edu}{spunshonsmith@tulane.edu}}}
\date{\today}

\begin{document}
\maketitle

\begin{abstract}
Weak random forcing can create exponential instability in systems with periodic conservative motion, where nearby orbits have different periods, and noise combined with this shear makes tangent vectors grow. We study this mechanism for an Euler--Poinsot triad with damping $\epsilon$ and isotropic Brownian forcing of amplitude $\sqrt\epsilon$. We prove that the top Lyapunov exponent satisfies $\lambda_1^\epsilon=c_0\epsilon^{1/3}+o(\epsilon^{1/3})$ as $\epsilon\to0$, with an explicit positive coefficient. The coefficient is the Lyapunov exponent of a canonical two-dimensional linear stochastic system, multiplied by an average, over the Gaussian stationary law, of a fractional power of the noise amplitude on each periodic orbit. The main difficulty is that the averaged tangent dynamics also admit a stationary law with zero growth. We exclude this law from the small-noise limit and control the contributions near equilibria and separatrices, as well as at large amplitudes.
\end{abstract}
\tableofcontents
\section{Introduction}

Weak random forcing can turn deterministic shear into exponential instability, a mechanism known as shear-induced chaos~\cite{LinYoung_2008}. When a deterministic flow carries neighboring trajectories at different speeds or frequencies, a small transverse displacement generates a longitudinal separation along the flow that grows linearly in time. Noise can move these trajectories across the sheared layers and continuously feed longitudinal stretching back into transverse directions, which converts the linear separation into exponential divergence of nearby trajectories. A positive top Lyapunov exponent, the asymptotic exponential growth rate of tangent vectors, quantifies this instability. The qualitative mechanism is well established, and sharp small-noise asymptotics are known for linear nilpotent systems and planar oscillators. In higher-dimensional nonlinear systems, however, the exact scaling and leading constant of the top Lyapunov exponent as forcing and dissipation vanish together remain largely open.

For general conservative quadratic drifts perturbed by linear damping of order $\epsilon$ and Brownian forcing of amplitude $\sqrt\epsilon$, quantitative hypoelliptic methods~\cite{Bedrossian_2021,BedrossianPunshonSmith_2024} show that the top Lyapunov exponent $\lambda_1^\epsilon$ dominates the dissipative scale, in the sense that $\lambda_1^\epsilon/\epsilon\to\infty$ as $\epsilon\to0$. These arguments require no explicit description of the deterministic trajectories, and for the same reason they do not identify the sharp power of $\epsilon$ or its leading constant. To determine that asymptotic, one must resolve how tangent directions distribute along and across the sheared trajectories of the unperturbed flow. In this paper, we carry out this analysis for a canonical three-dimensional model of conservative quadratic transport, the stochastic Euler--Poinsot triad, whose deterministic orbits foliate space into periodic curves together with singular equilibria and separatrices. We prove that
\[
 \lambda_1^\epsilon = c_0\epsilon^{1/3} + o(\epsilon^{1/3})
 \qquad \text{as }\epsilon\to 0,
\]
with an explicit positive constant $c_0$ (Theorem~\ref{thm:exact-main}). The proof overcomes both the singular geometry of the foliation and a degenerate shear direction, which creates a competing zero-growth stationary law in the small-noise limit.

\subsection{The model and main result}

\begin{figure}[!htbp]
\centering
\includegraphics[width=0.58\textwidth]{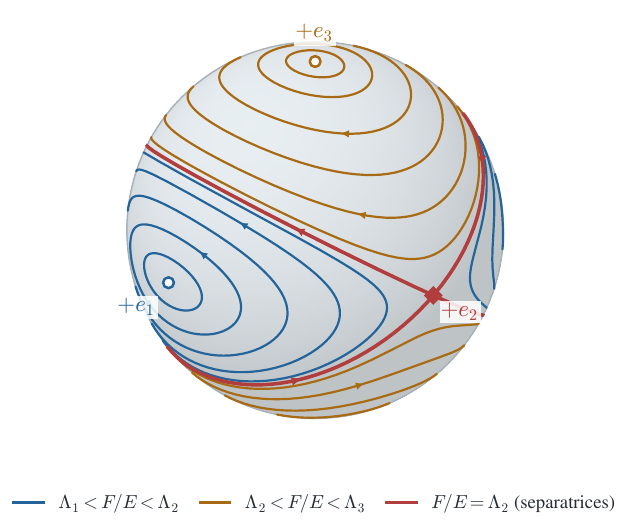}
\caption{Deterministic phase portrait on $|u|=1$ for $\Lambda=\operatorname{diag}(1,2,4)$. Periodic orbits circle the centers $\pm e_1$ (blue) and $\pm e_3$ (ochre), while the red separatrices connect the saddles $\pm e_2$. The opposite hemisphere is identical by the symmetry $u\mapsto -u$.}
\label{fig:sphere-foliation}
\end{figure}

We consider the Euler--Poinsot equations in $\R^3$ with weak scalar damping and isotropic additive noise,
\begin{equation}\label{eq:intro-model}
 du_t=\bigl(b(u_t)-\epsilon u_t\bigr)\,dt+\sqrt\epsilon\,dW_t,
 \qquad b(u)\eqdef u\times\Lambda u,
\end{equation}
where $W_t$ is a standard Brownian motion in $\R^3$, $\epsilon>0$, and $\Lambda\eqdef \operatorname{diag}(\Lambda_1,\Lambda_2,\Lambda_3)$ with $0<\Lambda_1<\Lambda_2<\Lambda_3$. As Section~\ref{sec:intro-triads} recalls, $b$ governs both the free rigid body and a single Fourier triad of two-dimensional incompressible Euler flow. Because $b(u)$ is orthogonal to $u$ and $\Lambda u$, the deterministic flow $\dot u=b(u)$ preserves the two quadratic invariants
\[
 E(u)\eqdef \frac12|u|^2,
 \qquad F(u)\eqdef \frac12 u^\top\Lambda u,
\]
which we call the \emph{energy} and the \emph{enstrophy}. A common level set of $(E,F)$ is regular when $E>0$ and $F/E\in(\Lambda_1,\Lambda_2)\cup(\Lambda_2,\Lambda_3)$. Each of its two connected components is then a periodic orbit, whose period varies across levels. The singular levels have Lebesgue measure zero and consist of the coordinate axes, which are lines of equilibria, together with the separatrices $F/E=\Lambda_2$ (Figure~\ref{fig:sphere-foliation}).

Because $b$ is divergence-free and tangent to the spheres $\{|u|=r\}$, it preserves the stationary law of the Ornstein--Uhlenbeck process $du_t=-\epsilon u_t\,dt+\sqrt\epsilon\,dW_t$. For every $\epsilon>0$, the base process~\eqref{eq:intro-model} therefore has the unique Gaussian stationary law (Lemma~\ref{lem:gaussian-base-stationarity})
\begin{equation}\label{eq:intro-gaussian}
 \gamma(du)\eqdef \pi^{-3/2}e^{-|u|^2}\,du.
\end{equation}
Since $\gamma$ does not depend on $\epsilon$, sending $\epsilon\to0$ does not confine the stationary dynamics near a single orbit. It slows diffusion across invariant levels to rate $O(\epsilon)$, while $\gamma$ keeps full support on $\R^3$. We choose scalar damping and isotropic noise for convenience, so that this stationary law is explicit and independent of $\epsilon$ (Section~\ref{sec:intro-triads} discusses more general damping and forcing).

Writing $\Phi_t^\epsilon$ for the stochastic flow of~\eqref{eq:intro-model}, we define its top Lyapunov exponent by
\[
 \lambda_1^\epsilon
 \eqdef \lim_{t\to\infty}\frac1t\log\|D\Phi_t^\epsilon(u_0)\|,
 \qquad u_0\sim\gamma,
\]
where $u_0$ is independent of the future Brownian motion and the limit is almost surely constant. In the small-noise limit, $\epsilon^{-1/3}\lambda_1^\epsilon$ converges to an average of a per-orbit growth rate against $\gamma$. To state this average, we label each connected regular orbit by $q\eqdef (E,F,\pm)$, where $\pm$ is the sign of $u_1$ for $F/E<\Lambda_2$ and of $u_3$ for $F/E>\Lambda_2$. We call these triples the regular labels and the corresponding curve the orbit $q$ (Section~\ref{sec:regular-orbits} describes the orbits and labels in detail). Writing $\varphi_t$ for the deterministic flow of $\dot u=b(u)$ and $T(q)$ for the minimal period of the orbit $q$, we denote by $m_q$ its normalized invariant time measure, defined for continuous functions $g$ and any point $u$ on the orbit $q$ by
\[
 \int g\,dm_q\eqdef \frac{1}{T(q)}\int_0^{T(q)} g(\varphi_t u)\,dt.
\]
Because the singular levels have $\gamma$-measure zero, the pushforward $\pi\eqdef q_\#\gamma$ is a probability measure on the regular labels.

On each regular orbit $q$, we express tangent vectors in intrinsic frequency--phase coordinates and rescale time and the phase component by $\epsilon^{1/3}$ (Section~\ref{sec:intro-averaging}). This yields an orbit-averaged linear stochastic system, which we call the \emph{frozen system}. Its dynamics split into a one-dimensional neutral line, consisting of perturbations that preserve both the orbital frequency and the phase to first order, and a two-dimensional sheared quotient. Up to a rescaling governed by an effective quotient-noise amplitude $\sigma(q)$, this quotient reduces to the canonical two-dimensional nilpotent It\^o system
\begin{equation}\label{eq:intro-canonical}
 dX_t=Y_t\,dt,\qquad dY_t=X_t\,dB_t,
\end{equation}
driven by a standard real Brownian motion $B$. Following the small-noise analysis of two-dimensional nilpotent systems by Auslender and Mil'shtein~\cite{AuslenderMilshtein_1982} and the closed-form evaluation of Ariaratnam and Xie~\cite{MR1057870} (see also~\cite[Section 3.2]{Baxendale_2025}, with the two coordinates interchanged), the top Lyapunov exponent of~\eqref{eq:intro-canonical} is
\[
 \lambda_0=\frac{\pi}{2^{1/3}3^{1/6}\Gamma(1/3)^2}>0,
\]
where $\Gamma$ denotes Euler's gamma function. By Brownian scaling, the quotient on the orbit $q$ then has top Lyapunov exponent $\lambda_0\sigma(q)^{2/3}$ (Section~\ref{sec:averaging}).

To write $\sigma(q)$ explicitly, we define the orbital frequency of the regular orbit through $u$ by
\begin{equation}\label{eq:intro-frequency}
 \omega(u)\eqdef \frac{2\pi}{T(q(u))},
\end{equation}
which is constant along each orbit and smooth on regular orbits (Section~\ref{sec:regular-orbits}). Writing $\omega(q)$ for its value on the orbit $q$, we define the effective quotient-noise amplitude $\sigma(q)\geq0$ by
\begin{equation}\label{eq:intro-amplitude}
 \sigma(q)^2\eqdef \frac{1}{\omega(q)^2}\int \bigl|D^2\omega(u)\,b(u)\bigr|^2\,m_q(du).
\end{equation}
Because $\frac{d}{dt}\nabla\omega(\varphi_t u)=D^2\omega(\varphi_t u)\,b(\varphi_t u)$, the amplitude $\sigma(q)$ measures the mean-square rate at which the frequency gradient $\nabla\omega$ changes along the orbit $q$, relative to $\omega(q)$.

\begin{theorem}\label{thm:exact-main}
The amplitude $\sigma(q)$ is positive on every regular orbit, $\sigma^{2/3}\in L^1(\pi)$, and
\begin{equation}\label{eq:intro-asymptotic}
 \lambda_1^\epsilon=c_0\epsilon^{1/3}+o(\epsilon^{1/3}),
 \qquad \epsilon\downarrow0,
\end{equation}
where
\begin{equation}\label{eq:intro-coefficient}
 c_0\eqdef \lambda_0\int\sigma(q)^{2/3}\,\pi(dq)\in(0,\infty).
\end{equation}
\end{theorem}

When $\Lambda_1<\Lambda_2<\Lambda_3$, the frequency gradient $\nabla\omega$ cannot remain constant along any regular orbit, so $\sigma(q)>0$ (Lemma~\ref{lem:frozen-quotient-nonvanishing}). Near the axes and separatrices the orbital speed degenerates, yet $\sigma(q)^{2/3}$ is bounded by a constant multiple of
\[
 \Bigl|\prod_{j=1}^3(F/E-\Lambda_j)\Bigr|^{-2/3},
\]
which has $\gamma$-integrable singularities (Lemmas~\ref{lem:coefficient-positive-integrable} and~\ref{lemma-7.5}).

\begin{remark}
The strict ordering $\Lambda_1<\Lambda_2<\Lambda_3$ is essential. Transverse variation of the orbital frequency alone does not produce an $\epsilon^{1/3}$ instability. When two moments coincide, say $\Lambda=\operatorname{diag}(2,2,1)$, the drift reduces to $b(u)=(-u_2u_3,u_1u_3,0)^\top$, whose deterministic trajectories are circles centered on the $u_3$-axis in planes of constant $u_3$ rotating at angular speed $\omega(u)=|u_3|$. Although this frequency varies across orbits, its gradient $\nabla\omega=\operatorname{sgn}(u_3)e_3$ is constant along each orbit, so $D^2\omega\equiv0$ and~\eqref{eq:intro-amplitude} gives $\sigma(q)\equiv0$. Correspondingly, along a tangent vector $v_t=D\Phi_t^\epsilon(u_0)v_0$, the rescaled vector $\tilde v_t\eqdef e^{\epsilon t}v_t$ solves $\dot{\tilde v}_t=Db(u_t)\tilde v_t$. Its third component $\tilde v_{3,t}=\tilde v_{3,0}$ is constant and decouples from displacements along the orbit, while the planar rotation block of $Db$ is skew-symmetric, giving $\frac{d}{dt}|\tilde v_t|^2=2\tilde v_{3,0}(u_{1,t}\tilde v_{2,t}-u_{2,t}\tilde v_{1,t})$. Taking $\tilde v_{3,0}=0$ gives $|\tilde v_t|=|\tilde v_0|$, whereas Cauchy--Schwarz yields $\frac{d}{dt}|\tilde v_t|\le|\tilde v_0||u_t|$, and hence
\[
 e^{-\epsilon t}\le\|D\Phi_t^\epsilon(u_0)\|\le e^{-\epsilon t}\!\left(1+\int_0^t|u_s|\,ds\right).
\]
By ergodicity of $u_t$ under $\gamma$ with $|u|\in L^1(\gamma)$, the integral grows linearly almost surely, giving $\lambda_1^\epsilon=-\epsilon$ for every $\epsilon>0$.
\end{remark}

\subsection{Connection to a single Fourier triad}\label{sec:intro-triads}

Beyond rigid-body mechanics~\cite[Chapter 6]{Arnold_1989}, the drift in~\eqref{eq:intro-model} arises as an elementary quadratic interaction in two-dimensional ideal fluids, familiar from Lorenz's three-mode vorticity truncation~\cite{Lorenz_1960} and Obukhov's systems of hydrodynamic type~\cite{Obukhov_1969}. For the incompressible Euler equations in vorticity form on $\mathbb T^2\eqdef\R^2/(2\pi\mathbb Z)^2$, quadratic advection couples wavevectors summing to the output mode. We choose non-collinear wavevectors with distinct lengths,
\[
 k_1,k_2,k_3\in\mathbb Z^2\setminus\{0\},
 \qquad k_1+k_2+k_3=0.
\]
Writing $k^\perp\eqdef(k^{(2)},-k^{(1)})$ for $k=(k^{(1)},k^{(2)})$, we restrict to the real subspace where the conjugate modes $\pm k_i$ share a real vorticity amplitude $x_i$, so that the velocity Fourier coefficient at $k_i$ is $\sqrt{-1}\,k_i^\perp|k_i|^{-2}x_i$. Galerkin projection onto $\{\pm k_1,\pm k_2,\pm k_3\}$ preserves this subspace, and pairing $(-k_j,-k_\ell)$ with $(-k_\ell,-k_j)$ gives
\[
 \dot x_i=(k_1^\perp\cdot k_2)
       \bigl(|k_j|^{-2}-|k_\ell|^{-2}\bigr)x_jx_\ell,
 \qquad (i,j,\ell)=(1,2,3),(2,3,1),(3,1,2).
\]

Up to a common normalization, this system conserves the fluid enstrophy and kinetic energy,
\[
 Z\eqdef\frac12\sum_{i=1}^3 x_i^2,\qquad
 K \eqdef \frac12\sum_{i=1}^3 |k_i|^{-2}x_i^2.
\]
For any real $c$, shifting by $cZ$ leaves the cross product unchanged and casts the dynamics into Euler--Poinsot form,
\[
 \dot x=x\times\operatorname{diag}
 \bigl(c-(k_1^\perp\cdot k_2)|k_i|^{-2}\bigr)x.
\]
The three diagonal entries are distinct because the $|k_i|$ are distinct and the $k_i$ are non-collinear. Choosing $c$ large makes them positive, and an orientation-preserving signed permutation orders them as $0<\Lambda_1<\Lambda_2<\Lambda_3$, matching $b(u)=u\times\Lambda u$ in~\eqref{eq:intro-model}. Under this identification,
\[
 E=Z,
 \qquad
 F=cZ-(k_1^\perp\cdot k_2)K,
\]
so the quantity $E$, which we call the energy, is the enstrophy of the fluid triad.

Adding linear damping and additive white noise gives the stochastic triad models popularized by Majda, Timofeyev, and Vanden-Eijnden~\cite{MajdaTimofeyevVandenEijnden_1999,MajdaTimofeyevVandenEijnden_2001} as prototype testbeds for stochastic mode reduction and climate modeling. When damping and noise stand in fluctuation--dissipation balance, as in our scalar-damping, isotropic-noise choice~\eqref{eq:intro-model}, the nonlinear stochastic triad preserves the explicit Gaussian stationary law~\eqref{eq:intro-gaussian}. Whereas stochastic mode reduction places strong damping and noise on fast modes to derive a reduced equation for a slow variable, here we damp and force all three modes weakly at scale $\epsilon\downarrow0$ and isolate the small-noise scaling of the top Lyapunov exponent. Scalar damping and isotropic noise also make the orbit-label law $\pi$ explicit, so that Theorem~\ref{thm:exact-main} yields a closed-form leading constant. We expect the same localization and small-noise scaling analysis to extend to general positive-definite linear damping, including the mode-dependent Navier--Stokes viscosity proportional to $-|k_i|^2x_i$, and to more general hypoelliptic forcing, with the uniform-in-$\epsilon$ upper and lower density bounds of Bedrossian and Liss~\cite{BedrossianLiss_2021} in place of the explicit Gaussian law.

\subsection{Heuristics and outline of the proof}\label{sec:intro-averaging}

\paragraph{Shear, noise, and the $\epsilon^{1/3}$ scaling.} To see where the power $\epsilon^{1/3}$ comes from, consider a tangent vector $v_t$ solving the linearized equation
\[
 \dot v_t=\bigl(Db(u_t)-\epsilon I\bigr)v_t.
\]
Each regular orbit is a periodic loop of period $T(q)=2\pi/\omega(q)$. As in action--angle coordinates, we therefore parametrize position along the orbit by an angle $\theta(u)\in\R/(2\pi\mathbb Z)$ that moves at constant angular speed $\omega(u)$ (constructed in Section~\ref{sec:periodic-fast-flow}). Under the deterministic flow $\dot u=b(u)$, the frequency and phase satisfy
\[
 \dot\omega=0,
 \qquad
 \dot\theta=\omega,
\]
that is, $b\cdot\nabla\omega=0$ and $b\cdot\nabla\theta=\omega$. Along $v_t$, we write the infinitesimal frequency and phase perturbations as
\[
 v_\omega\eqdef \nabla\omega(u_t)\cdot v_t,
 \qquad
 v_\theta\eqdef \nabla\theta(u_t)\cdot v_t.
\]
When $\epsilon=0$, linearizing $\dot\omega=0$ and $\dot\theta=\omega$ produces pure shear,
\[
 \dot v_\omega=0,
 \qquad
 \dot v_\theta=v_\omega.
\]
As $v_\theta$ grows linearly, $v_t$ aligns with the tangent vector $b(u_t)$ of the orbit. Since $\nabla\theta\cdot b=\omega$, matching $\nabla\theta\cdot v_t=v_\theta$ gives
\[
 v_t\approx \frac{v_\theta}{\omega(u_t)}\,b(u_t).
\]
The base noise $\sqrt\epsilon\,dW_t$ in~\eqref{eq:intro-model} enters $v_\omega=\nabla\omega(u_t)\cdot v_t$ through the factor $\nabla\omega(u_t)$. Up to order-$\epsilon$ damping and It\^o correction terms, which remain higher order after rescaling, substituting the longitudinal approximation for $v_t$ feeds $v_\theta$ back into $v_\omega$ and yields
\[
 dv_\omega\approx \sqrt\epsilon\,\bigl(D^2\omega(u_t)\,v_t\bigr)\cdot dW_t
 \approx \sqrt\epsilon\,\frac{1}{\omega(u_t)}\bigl(D^2\omega(u_t)\,b(u_t)\bigr)\cdot dW_t\,v_\theta,
 \qquad
 dv_\theta\approx v_\omega\,dt.
\]
To balance shear against noise, we rescale the phase perturbation by a small parameter $\delta>0$, setting $\tilde v_\theta\eqdef \delta v_\theta$ as in Pinsky and Wihstutz~\cite{MR1008234}. The system becomes
\[
 dv_\omega\approx \frac{\sqrt\epsilon}{\delta}\,\frac{1}{\omega(u_t)}\bigl(D^2\omega(u_t)\,b(u_t)\bigr)\cdot dW_t\,\tilde v_\theta,
 \qquad
 d\tilde v_\theta\approx \delta\,v_\omega\,dt,
\]
in which the shear drift acts at rate $\delta$ and the noise variance at rate $\epsilon/\delta^2$. Balancing the two gives
\[
 \delta=\frac{\epsilon}{\delta^2}
 \qquad\Longrightarrow\qquad
 \delta=\epsilon^{1/3},
\]
and from now on we fix $\delta=\epsilon^{1/3}$ (Section~\ref{subsec:The Pinsky--Wihstutz rescaling}). At this scale, both drift and diffusion in $(v_\omega,\tilde v_\theta)$ evolve at rate $\epsilon^{1/3}$, between the order-one orbital motion of $u_t$ and the order-$\epsilon$ diffusion of $(E,F)$. Over the growth time scale $\epsilon^{-1/3}$, $u_t$ loops many times around an essentially fixed orbit $q$. This averages the squared noise coefficient along $q$ to $\sigma(q)^2$ in~\eqref{eq:intro-amplitude} and reduces $(v_\omega,\tilde v_\theta)$ to the two-dimensional quotient of the frozen system
\[
 dv_\omega=\delta^{1/2}\sigma(q)\,\tilde v_\theta\,dB_t,
 \qquad
 d\tilde v_\theta=\delta\,v_\omega\,dt.
\]
Its growth rate is $\delta\lambda(q)$ with $\lambda(q)=\lambda_0\sigma(q)^{2/3}$, and averaging $\lambda(q)$ against $\pi=q_\#\gamma$ formally predicts~\eqref{eq:intro-asymptotic}--\eqref{eq:intro-coefficient}.

\paragraph{Furstenberg--Khasminskii formula and averaging.} To turn this scaling picture into a proof, we express $\lambda_1^\epsilon$ through the Furstenberg--Khasminskii formula (Section~\ref{sec:preliminaries} and Proposition~\ref{thm:stationary-family}),
\[
 \lambda_1^\epsilon=\int Q^\epsilon\,d\mu^\epsilon,
 \qquad
 Q^\epsilon(u,[v])=\Bigl\langle\frac{v}{|v|},Db(u)\frac{v}{|v|}\Bigr\rangle-\epsilon,
\]
where $[v]\in\mathbb{RP}^2$ is the projective direction of $v$ and $\mu^\epsilon$ is a stationary law of $(u_t,[v_t])$ with base marginal $\gamma$ that realizes $\lambda_1^\epsilon$. Although $\lambda_1^\epsilon$ is of order $\delta$, the Euclidean logarithmic drift $Q^\epsilon$ is of order one, so passing directly to a limit would lose the order-$\delta$ growth inside order-one oscillations.

To remove these oscillations, we change coordinates on regular orbits. Pushing $v$ forward through the Jacobian $H(u)$ of the local coordinate map $u\mapsto(\omega(u),\theta(u),F(u)/E(u))$ and rescaling the phase component by $\delta$ defines the invertible map (Proposition~\ref{prop:frequency-coframe})
\[
 y=H_\delta(u)v=\operatorname{diag}(1,\delta,1)H(u)v,
 \qquad
 H(u)=\bigl(\nabla\omega,\;\nabla\theta,\;\nabla(F/E)\bigr)^\top,
\]
and we write $\nu^\epsilon$ for the pushforward of $\mu^\epsilon$ to $(u,[s])$, where $[s]=[y]\in\mathbb{RP}^2$. Because $H(u)$ eliminates all order-one fiber stretch, the drift of $\log|y_t|$ already starts at order $\delta$, with leading term $\delta Q_1$. On a compact regular region, multiplying by a smooth orbit-invariant cutoff $\chi_\eta$ (Section~\ref{subsec:regular-FK-limit}) lets us pass from $\log|v_t|$ to $\log|y_t|$ by stationarity without picking up order-one transport errors, since $b\cdot\nabla\chi_\eta=0$. Dividing by $\delta$ reduces the localized growth rate to $Q_1$ (Lemmas~\ref{thm:cartesian-pw-comparison} and~\ref{thm:pw-effective-observable}),
\[
 \delta^{-1}\int\chi_\eta Q^\epsilon\,d\mu^\epsilon
 =\int\chi_\eta Q_1\,d\nu^\epsilon+O(\delta).
\]

In the coordinates $(u,[s])$, the joint projective generator expands as (Lemma~\ref{thm:pw-generator})
\[
 \mathcal L_\delta=\mathcal L_0+\delta\mathcal L_1+O(\delta^2),
 \qquad
 \mathcal L_0=b\cdot\nabla_u,
\]
where $\mathcal L_0$ acts on the base variable alone and $\mathcal L_1$ combines the constant shear with the leading noise. Sending $\delta\downarrow0$ in the stationarity identity $\int\mathcal L_\delta\phi\,d\nu^\epsilon=0$ forces every weak limit $\nu^0$ to be invariant along deterministic orbits, so it disintegrates into the orbit time measures $m_q$ and conditional projective laws $\nu_q$,
\[
 \nu^0(du,ds)=\pi(dq)\,m_q(du)\,\nu_q(ds).
\]
Testing instead with functions $\phi(q,[s])$ that depend on $u$ only through the orbit label $q$ annihilates $\mathcal L_0$. Dividing by $\delta$ and sending $\delta\downarrow0$ then shows that, for $\pi$-almost every $q$, $\nu_q$ is stationary for the orbit-averaged frozen generator $\overline{\mathcal L}_{1,q}$ (Lemma~\ref{thm:transported-disintegration}),
\[
 \int\overline{\mathcal L}_{1,q}\phi(q,\cdot)\,d\nu_q=0.
\]

\paragraph{Excluding the neutral line.} The Euler triad lives in $\R^3$ and has two invariants $(E,F)$ and one angle $\theta$, whereas a planar oscillator has one invariant and one angle. There is therefore a third tangent direction $n(u)$, normalized by $\nabla(F/E)\cdot n(u)=1$, that preserves both the frequency and the phase to first order,
\[
 \ker d\omega(u)\cap\ker d\theta(u)=\operatorname{span}\{n(u)\}.
\]
In the rescaled coordinates $y=H_\delta(u)v$, this neutral direction maps to the third coordinate axis $L=\operatorname{span}\{e_3\}$, on which both the frozen shear and the leading noise vanish (Section~\ref{sec:averaging}). The Dirac mass at $[e_3]$ is therefore a competing stationary law of $\overline{\mathcal L}_{1,q}$ with zero growth rate, so frozen stationarity alone does not determine the limiting integral of $Q_1$.

To rule out concentration at $[e_3]$, we retain the sub-leading transverse noise generated by $n(u)$ in an affine chart around $[e_3]$. While the leading multiplicative noise enters at amplitude $\delta^{1/2}$ proportional to the transverse distance from $[e_3]$, the transverse component along $n(u)$ injects an additive kick of amplitude $\delta^{3/2}$. The two effects balance at distance $O(\delta)$ from $[e_3]$. Magnifying the chart by $\delta^{-1}$ and averaging along the orbit $q$ produces, up to a constant shift, the affine planar system
\[
 dU=\delta\,V\,dt,
 \qquad
 dV=\delta^{1/2}\sigma(q)\,U\,dB_t^1+\delta^{1/2}\alpha(q)\,dB_t^2,
\]
driven by independent Brownian motions $B^1$ and $B^2$. Because $D^2\omega$ has rank two on $\ker d\omega$ at a point of every regular orbit, the additive amplitude satisfies $\alpha(q)>0$ (Lemmas~\ref{lem:frequency-hessian} and~\ref{lem:neutral-covariance}). A volume-preserving sheared system with independent additive forcing admits no invariant probability measure (Proposition~\ref{thm:affine-no-stationary}), which forces stationary mass out of the $O(\delta)$ neighborhood of $[e_3]$ (Lemma~\ref{lem:neutral-core}).

To propagate this non-concentration across all intermediate scales between $\delta$ and order one, we track the logarithmic projective distance from $[e_3]$. Under the frozen dynamics, the two-dimensional quotient grows at rate $\lambda(q)$, whereas the full vector grows at rate $Q_q$, the orbit average of $Q_1$. Adding a bounded angular Poisson corrector on $\mathbb{RP}^1$ produces a test function $\Phi(q,[s])$ with singularity like $\log\operatorname{dist}([s],[e_3])$ at $[e_3]$ that satisfies
\[
 \overline{\mathcal L}_{1,q}\Phi=\lambda(q)-Q_q.
\]
Truncating $\Phi$ at scale $\delta$ confines its error to the $O(\delta)$ inner ball, where the stationary mass already vanishes, and stationarity yields $\int Q_q\,d\nu_q=\lambda(q)$. Since any mass at $[e_3]$ would lower this integral to $(1-\nu_q\{[e_3]\})\lambda(q)$, we conclude (Proposition~\ref{thm:neutral-all})
\[
 \nu_q\{[e_3]\}=0,
 \qquad
 \lim_{\epsilon\downarrow0}\int\chi_\eta Q_1\,d\nu^\epsilon
 =\int\chi_\eta\lambda\,d\pi.
\]

\paragraph{Singularities and cutoff removal.} Because the Gaussian law~\eqref{eq:intro-gaussian} has full support for every $\epsilon>0$, stationary trajectories come arbitrarily close to the coordinate axes and the separatrices $F/E=\Lambda_2$, and reach arbitrarily large radii, where the frequency--phase coordinates and orbital period degenerate. We track all angular singularities at once through the orbit-invariant weight of Section~\ref{sec:regular-orbits},
\[
 w(u)=c_\Lambda\Bigl|\prod_{j=1}^3\bigl(F(u)/E(u)-\Lambda_j\bigr)\Bigr|\le1,
\]
where $c_\Lambda>0$ is a normalizing constant. Up to constants, $w^{-2/3}$ is the bound on $\sigma(q)^{2/3}$ stated after Theorem~\ref{thm:exact-main}, so $\lambda(q)\le Cw(q)^{-2/3}$, and $w^{-2/3}\in L^1(\gamma)$ despite a logarithmic loss of area near the saddle crossings $\pm e_2$ (Lemma~\ref{lemma-7.5}).

To pass from compact regular sets to the whole space without elliptic integrals near the separatrices, we work in the explicit algebraic moving frame of Section~\ref{moving-frame-section}, aligned with $u$ and $b(u)$. Locally rescaling the tangential component to balance shear against noise defines an adapted norm whose logarithmic defect $g_\delta$ satisfies (Lemma~\ref{cutoff-removal-lemma})
\[
 |Q^\epsilon+\mathcal L^\epsilon g_\delta|\le C\epsilon^{1/3}w^{-2/3}
\]
away from a small $\delta$-dependent neighborhood of the singular set, where $\mathcal L^\epsilon$ is the generator of $(u_t,[v_t])$. Smoothly localizing $g_\delta$ away from this neighborhood and from large radii introduces only an $o(\epsilon^{1/3})$ cutoff error (Proposition~\ref{thm:upper-bound} and Lemma~\ref{lem:coefficient-cutoff-residual}). Integrating against $\mu^\epsilon$ yields both the global upper bound $\lambda_1^\epsilon\le C\epsilon^{1/3}$ and, by Lemma~\ref{lem:coefficient-signed-tails}, the uniform tail bound
\[
 \lim_{\eta\downarrow0}\limsup_{\epsilon\downarrow0}
 \epsilon^{-1/3}\Bigl|\int(1-\chi_\eta)Q^\epsilon\,d\mu^\epsilon\Bigr|=0,
\]
which combines with the compact regular limit to prove Theorem~\ref{thm:exact-main}.

\subsection{Related work and open questions}

The $\epsilon^{1/3}$ scaling law in Theorem~\ref{thm:exact-main} originates in the simplest linear model of randomly perturbed shear, the two-dimensional nilpotent system~\eqref{eq:intro-canonical}. When weak multiplicative noise perturbs a constant shear, the competition between linear stretching and transverse diffusion produces a top Lyapunov exponent of order $\epsilon^{1/3}$. This scaling and its leading coefficient were first computed via Fokker--Planck integral expansions by Auslender and Mil'shtein~\cite{AuslenderMilshtein_1982}, and later placed in a general perturbation-theoretic framework through anisotropic rescaling by Pardoux and Wihstutz~\cite{PardouxWihstutz_1988} in two dimensions and Pinsky and Wihstutz~\cite{MR1008234} for general higher-dimensional nilpotent It\^o systems. Ariaratnam and Xie~\cite{MR1057870} subsequently evaluated $\lambda_0$ in closed form, and Baxendale and Goukasian~\cite{BaxendaleGoukasian_2001} extended the nilpotent scaling to systems with random coefficients. A discrete-time counterpart occurs at parabolic band edges of one-dimensional random Schr\"odinger transfer matrices, where weak disorder of variance $\epsilon$ lifts the Lyapunov exponent from the elliptic interior scaling $O(\epsilon)$ to $O(\epsilon^{1/3})$ via the same nilpotent Fokker--Planck limit~\cite{DerridaGardner_1984,SadelSchulzBaldes_2007}. In nonlinear dynamical systems, the same interaction between phase shear and random forcing was studied geometrically and numerically by Lin and Young~\cite{LinYoung_2008} under the name shear-induced chaos. Rigorous proofs of positive Lyapunov exponents and small-noise asymptotics for nonlinear sheared flows have since been established for stochastically driven limit cycles and Hopf normal forms~\cite{EngelLambRasmussen_2019,ChemnitzEngel_2023,Baxendale_2025}, where the rotating tangent coordinates and localized logarithmic-growth bounds of~\cite{ChemnitzEngel_2023} serve as methodological precedents for our analysis.

Closer to Theorem~\ref{thm:exact-main} are planar conservative oscillators perturbed by weak noise and damping. When periodic orbits with nonconstant period foliate the phase plane, small noise drives a three-scale separation between fast orbital motion, intermediate $\epsilon^{1/3}$ tangent growth, and slow diffusion across energy levels, linking tangent dynamics to the Freidlin--Wentzell averaging principle on graphs and open books~\cite{FreidlinWentzell_1993,FreidlinWentzell_2004,FreidlinWentzell_2012,BarretVonRenesse_2014}. Baxendale and Goukasian~\cite{BaxendaleGoukasian_2002} used this scale separation to prove $\epsilon^{1/3}$ leading asymptotics for small random perturbations of planar Hamiltonian systems, and Baxendale~\cite{Baxendale_2026} recently obtained a sharp expansion with an $O(\epsilon^{2/3})$ remainder (written in noise amplitude $h=\sqrt\epsilon$) for a weakly damped planar nonlinear oscillator with an $\epsilon$-independent stationary law. Our moving-frame localization near singularities and orbit-by-orbit averaging build directly on~\cite{BaxendaleGoukasian_2002,Baxendale_2026}. Moving from $\R^2$ to $\R^3$, however, introduces both a singular two-parameter foliation of energy spheres by periodic orbits and separatrices and a neutral tangent direction along which the frozen dynamics vanish.

This neutral direction also sets the Euler--Poinsot triad apart from nondegenerate integrable Hamiltonian systems in higher dimensions. For undamped integrable systems with $N$ degrees of freedom, Nguyen Thu Lam and Kurchan~\cite{NguyenThuLamKurchan_2014} gave a physics-level derivation of the $\epsilon^{1/3}$ scaling in action--angle coordinates $(I,\theta)$ over the pre-diffusive window $\epsilon^{-1/3}\ll t\ll\epsilon^{-1}$, together with an annealed calculation for second moments. Their reduction relies on an invertible twist matrix matching $N$ action variables with $N$ angles. The Euler--Poinsot triad instead carries two invariants $(E,F)$ and a single angle $\theta$, so its twist is degenerate and creates the competing zero-growth stationary law at $[e_3]$. Excluding this law is a stationary-selection problem akin to~\cite{BedrossianBlumenthalPunshonSmith_2025}, which studies stochastic systems with a manifold that is almost surely invariant for the full dynamics, whereas here the neutral line is invariant only in the frozen limit and is broken by sub-leading transverse noise. More generally, on a regular region of a conservative system $\dot u=b(u)$ in $\R^d$ foliated by periodic orbits with smooth frequency $\omega$ and phase $\theta$ satisfying $b\cdot\nabla\theta=\omega$, the coordinates built from $\nabla\omega$ and $\nabla\theta$ still put the deterministic linearized flow into constant-coefficient shear form with the same intrinsic amplitude~\eqref{eq:intro-amplitude}. Whether nondegeneracy of $D^2\omega$ on $\ker d\omega$ again rules out concentration on the $(d-2)$-dimensional neutral subspace $\ker d\omega\cap\ker d\theta$, whose projective image has dimension $d-3$ for $d>3$, remains an open question.

From the perspective of fluid mechanics, our orbit-by-orbit analysis complements the hypoelliptic regularity framework of Bedrossian, Blumenthal, and Punshon-Smith~\cite{Bedrossian_2021}, applied to high-dimensional Galerkin truncations of two-dimensional Navier--Stokes in~\cite{BedrossianPunshonSmith_2024}. That method relates $\lambda_1^\epsilon$ to a Fisher-information functional of the joint stationary density and proves $\lambda_1^\epsilon/\epsilon\to\infty$ without integrability of the deterministic flow, whereas integrability of a single triad here yields the sharp power $\epsilon^{1/3}$ and its explicit constant. A parallel contrast appears in quantitative discrete Furstenberg theory for random matrix products. Building on non-stationary Furstenberg positivity~\cite{GorodetskiKleptsyn_2026}, universal lower bounds on consecutive Lyapunov gaps under small additive noise have been established uniformly over arbitrary bounded matrix sequences~\cite{AtnipFroylandGonzalezTokmanQuas_2026} and sharpened to the order of the noise variance in~\cite{BednarskiDeWittQuas_2026}, while quantitative Furstenberg formulas with Malliavin-style smoothing yield exponent gaps of the order of the inverse block width for block-Anderson transfer matrices~\cite{Drogin_2026}. Like the hypoelliptic framework of~\cite{Bedrossian_2021,BedrossianPunshonSmith_2024}, those model-agnostic bounds do not resolve deterministic shear and therefore sit at the noise-variance scale, which corresponds to $\epsilon$ here, whereas resolving the sheared periodic orbits lifts the scaling to $\epsilon^{1/3}$. An open question is whether $\epsilon^{1/3}$ lower bounds persist for non-integrable conservative quadratic systems, such as multi-mode Galerkin truncations of two-dimensional Navier--Stokes, that contain localized regions of sheared periodic motion where noise modulates the orbital frequency. Proving such a lower bound would require capturing local shear-induced stretching without a global integrable foliation.

\paragraph{Organization of the paper.} Section~\ref{sec:preliminaries} writes the model in components, proves that the Gaussian law is the unique stationary law of the base process, describes the regular orbits and their labels, and recalls the projective growth representation. Section~\ref{sec:moving-frame} introduces the algebraic moving frame for the singular estimates and the frequency--phase coordinates on regular orbits, and derives the linearized SDE in each. Section~\ref{heuristics} carries out the Pinsky--Wihstutz rescaling and expands the joint projective generator. Section~\ref{sec:averaging} records periodic correctors along the base flow, derives the frozen system and its two-dimensional nilpotent quotient, and computes the frozen-orbit exponent $\lambda(q)$. Section~\ref{sec:stationary-measures} constructs top-exponent stationary laws and proves their tightness, proves frozen stationarity of their small-noise limits, and isolates the sub-leading transverse noise near the neutral line. Section~\ref{sec:small-noise-asymptotics} proves the global upper bound, transfers local averages to $Q_1$, excludes mass on the neutral line, controls the singular tails, and completes the proof of Theorem~\ref{thm:exact-main}.

\section{Preliminaries}\label{sec:preliminaries}

This section collects the basic structure of the stochastic Euler--Poinsot triad~\eqref{eq:intro-model} and its linearization. After writing the base and tangent equations in components, we verify that the Gaussian measure $\gamma$ is the unique stationary law of the base process, parametrize the foliation of phase space into regular periodic orbits and their label space, and record the projective growth representation and joint generator used throughout the paper.

\subsection{Model setup and tangent vectors}

Writing $u=(u_1,u_2,u_3)^\top\in\R^3$, $e_1,e_2,e_3$ for the standard Euclidean basis, and $W_t=(W_t^1,W_t^2,W_t^3)^\top$ for the Brownian motion in~\eqref{eq:intro-model}, we express the base equation in components as
\begin{equation}\label{eq:baseSDE}
  du_t = b(u_t)\,dt - \epsilon u_t\,dt + \sqrt{\epsilon}\sum_{k=1}^3 e_k\,dW_t^k.
\end{equation}
To write the conservative drift in components, set
\[
  d_1\eqdef \Lambda_3-\Lambda_2,\qquad
  d_2\eqdef \Lambda_1-\Lambda_3,\qquad
  d_3\eqdef \Lambda_2-\Lambda_1.
\]
Then
\begin{equation*}
  b(u)
  =
  \begin{pmatrix}
    d_1 u_2 u_3\\
    d_2 u_3 u_1\\
    d_3 u_1 u_2
  \end{pmatrix},
  \qquad d_1+d_2+d_3=0.
\end{equation*}
Since $d_1+d_2+d_3=0$ and $\Lambda_1 d_1+\Lambda_2 d_2+\Lambda_3 d_3=0$, the drift satisfies
\[
  u\cdot b(u)=0,\qquad
  \Lambda u\cdot b(u)=0,\qquad
  \nabla\cdot b(u)=0,
\]
so it preserves energy $E$, enstrophy $F$, and Lebesgue volume.

Throughout, $|\cdot|$ denotes the Euclidean norm on vectors and $\|\cdot\|$ the induced Euclidean operator norm on matrices. We write $E_{ij}$ for the elementary matrix with $1$ in entry $(i,j)$. Unless stated otherwise, $C$ and $c$ denote positive constants that depend only on $\Lambda$ and may change from line to line, a subscript such as $C_\eta$ records any further dependence, $A\lesssim B$ means $A\le CB$, and $A\asymp B$ means $A\lesssim B\lesssim A$. For every cutoff we use one smooth nondecreasing profile $\vartheta$ on $\R$ with
\begin{equation}\label{eq:s71-profile}
 0\le\vartheta\le1,\qquad \vartheta(t)=0\ (t\le1),\qquad
 \vartheta(t)=1\ (t\ge2).
\end{equation}

Differentiating~\eqref{eq:baseSDE} along $u_t$ gives the linearized equation for a tangent vector $v_t\in\R^3$,
\begin{equation}\label{eq:tangent}
  dv_t = \bigl(Db(u_t)-\epsilon I\bigr)v_t\,dt,
  \qquad
  Db(u)=
  \begin{pmatrix}
   0 & d_1u_3 & d_1u_2 \\
   d_2u_3 & 0 & d_2u_1 \\
   d_3u_2 & d_3u_1 & 0
  \end{pmatrix}.
\end{equation}
Its fundamental matrix is the Jacobian $D\Phi_t^\epsilon(u_0)$ of the stochastic flow $\Phi_t^\epsilon$ of~\eqref{eq:baseSDE}, equal to $I$ at $t=0$.

\subsection{The base process and its Gaussian law}\label{sec:base-process}

Because the conservative drift $b$ is divergence-free and preserves $|u|$, it leaves the Gaussian Ornstein--Uhlenbeck law~\eqref{eq:intro-gaussian} invariant, while the nondegenerate additive forcing yields uniqueness. Write $P_t(x,\Gamma)\eqdef \mathbb P_x(u_t\in \Gamma)$ for the transition kernel of the base process~\eqref{eq:baseSDE}.

\begin{lemma}\label{lem:gaussian-base-stationarity}
For every $\epsilon>0$, the Gaussian law $\gamma$ of~\eqref{eq:intro-gaussian} is the unique stationary probability of the base process~\eqref{eq:baseSDE} and of its time-one kernel $P_1$. If $\tau_c$ is the first exit from the ball of radius $c$, then
\begin{equation}\label{eq:base-exit}
 \mathbb P_x(\tau_c\le t)\le\frac{|x|^2+3\epsilon t}{c^2}.
\end{equation}
\end{lemma}
\begin{proof}
The conservative drift preserves the Gaussian law because it is divergence-free and tangent to the level sets of its density. On functions of $u$ alone, the generator is
\[
 \mathcal L^\epsilon=(b-\epsilon u)\cdot\nabla+\frac\epsilon2\Delta,
 \qquad
 \mathcal L^\epsilon|u|^2=3\epsilon-2\epsilon|u|^2.
\]
The stopped energy identity gives~\eqref{eq:base-exit}, so the locally smooth SDE is nonexplosive. With the density $p\eqdef d\gamma/du$, integration by parts gives
\[
 -\operatorname{div}(bp)=0,
 \qquad \operatorname{div}(up)+\tfrac12\Delta p=0,
 \qquad \int\mathcal L^\epsilon\phi\,p\,du=0
 \quad(\phi\in C_c^2).
\]
The Echeverr\'ia--Weiss criterion~\cite[Theorem 4.1]{DoblerGauntVollmer_2017} therefore gives invariance.

To prove uniqueness, for each fixed $\epsilon>0$, truncate the drift outside a ball. Since the constant noise fields span $\R^3$, \cite[Theorem 8.1]{Hairer_2008} makes the truncated semigroup strong Feller, and~\eqref{eq:base-exit} removes the truncation by locally uniform convergence. A smooth path joining $x$ to a nonempty open set $\Gamma\subset\R^3$ has a Brownian neighborhood of positive probability~\cite[Chapter 6, Section 4, Proposition 4.1, p.~85]{Baudoin_2013}, so bounded-drift Girsanov~\cite[Theorem D.1]{HoeksemaHoldingMaurelliTse_2024}, applied before exit, gives $P_t(x,\Gamma)>0$. The strong-Feller and accessibility criterion~\cite[Corollary 7.8]{Hairer_2008} yields uniqueness, also for the kernel $P_1$.
\end{proof}

\subsection{Regular orbits and their labels}\label{sec:regular-orbits}

The small-noise limit averages along the periodic orbits of the deterministic flow, so we describe these orbits and the labels we use for them. Recall that $\varphi_t$ denotes the flow of $\dot u=b(u)$. It is global, because it preserves $E$ and hence each sphere centered at the origin. On $\R^3\setminus\{0\}$ the ratio
\begin{equation}\label{normalized-invariant}
 f(u)\eqdef \frac{F(u)}{E(u)}=\frac{u^\top\Lambda u}{|u|^2}
\end{equation}
is a weighted average of $\Lambda_1,\Lambda_2,\Lambda_3$, so it takes values in $[\Lambda_1,\Lambda_3]$, and it is constant along orbits. The regular region is
\begin{equation}\label{eq:s71-regular-region}
 R\eqdef \{u\in\R^3 \mid E(u)>0,\ f(u)\notin\{\Lambda_1,\Lambda_2,\Lambda_3\}\}.
\end{equation}
The level $\{f=\Lambda_1\}$ is the $u_1$-axis without the origin, and $\{f=\Lambda_3\}$ is the $u_3$-axis without the origin. Since $2(F-\Lambda_2E)=d_1u_3^2-d_3u_1^2$, the level $\{f=\Lambda_2\}$ lies in the pair of planes $\sqrt{d_1}\,u_3=\pm\sqrt{d_3}\,u_1$, which meet in the $u_2$-axis and contain the separatrices. Hence
\begin{equation}\label{eq:s71-bad-set}
 \R^3\setminus R =\left(\bigcup_{j=1}^3\R e_j\right)
              \cup\{F=\Lambda_2E\}.
\end{equation}
This set lies in finitely many lines and planes, so it has Lebesgue measure zero and $\gamma(\R^3\setminus R)=0$. On the unit sphere it consists of the four centers $\pm e_1,\pm e_3$ and two great circles through the saddles $\pm e_2$ (Figure~\ref{fig:sphere-foliation}).

To compute the period, set
\[
 a\eqdef 2(F-\Lambda_1E)=d_3u_2^2+(-d_2)u_3^2,
 \qquad
 c\eqdef 2(\Lambda_3E-F)=(-d_2)u_1^2+d_1u_2^2,
\]
which are positive on $R$, since $d_1=\Lambda_3-\Lambda_2>0$, $-d_2=\Lambda_3-\Lambda_1>0$, and $d_3=\Lambda_2-\Lambda_1>0$. The region $R$ has four connected components, $R_{1,\pm}\eqdef \{F<\Lambda_2E,\ \pm u_1>0\}$ and $R_{3,\pm}\eqdef \{F>\Lambda_2E,\ \pm u_3>0\}$. On $R_{1,\pm}$, put $\kappa\eqdef d_1a/(d_3c)\in(0,1)$. The orbits there are parametrized by an angle $\phi\in\R/(2\pi\mathbb Z)$ as
\begin{equation}\label{eq:regular-orbit-parametrization}
\begin{aligned}
 u_2&=\sqrt{\frac{a}{d_3}}\sin\phi, &
 u_3&=\sqrt{\frac{a}{-d_2}}\cos\phi, &
 u_1&=\pm\sqrt{\frac{c}{-d_2}}\sqrt{1-\kappa\sin^2\phi},
\end{aligned}
\end{equation}
along which
\[
 \dot\phi=-\sqrt{d_3(-d_2)}\,u_1=\mp\sqrt{d_3c}\sqrt{1-\kappa\sin^2\phi}.
\]
On $R_{3,\pm}$ everything is the same with $(u_1,a,d_3)$ and $(u_3,c,d_1)$ exchanged, so that $\kappa\eqdef d_3c/(d_1a)$, $u_3=\pm\sqrt{a/(-d_2)}\sqrt{1-\kappa\sin^2\phi}$ and $\dot\phi=\mp\sqrt{d_1a}\sqrt{1-\kappa\sin^2\phi}$. With the complete elliptic integral
\[
 K(\kappa)\eqdef \int_0^{\pi/2}(1-\kappa\sin^2\psi)^{-1/2}\,d\psi,
 \qquad
 \Omega(\kappa)\eqdef \frac{\pi}{2K(\kappa)}
 \qquad (0<\kappa<1),
\]
integrating $dt=d\phi/|\dot\phi|$ over one revolution gives the minimal period and the orbital frequency~\eqref{eq:intro-frequency},
\begin{equation}\label{eq:explicit-period-frequency}
\begin{aligned}
 T(q)&=\frac{4K(\kappa)}{\sqrt{d_3c}}, & \omega(q)&=\sqrt{d_3c}\,\Omega(\kappa)
 \qquad (F<\Lambda_2E),\\
 T(q)&=\frac{4K(\kappa)}{\sqrt{d_1a}}, & \omega(q)&=\sqrt{d_1a}\,\Omega(\kappa)
 \qquad (F>\Lambda_2E).
\end{aligned}
\end{equation}
In particular $T$ and $\omega$ are smooth on $R$.

We label each regular orbit by its two invariants and its component. The label map
\begin{equation}\label{eq:label-map}
 q(u)=(E(u),F(u),\pm)\qquad(u\in R)
\end{equation}
of the introduction records by $\pm$ the sign of $u_1$ on $\{F<\Lambda_2E\}$ and of $u_3$ on $\{F>\Lambda_2E\}$, that is, which of $R_{1,\pm}$ and $R_{3,\pm}$ contains $u$. It is smooth on $R$ and constant along orbits, and its image is the label space
\begin{equation}\label{eq:label-space}
 q(R)=\{(E,F,\pm) \mid E>0,\ \Lambda_1E<F<\Lambda_3E,\ F\ne\Lambda_2E\},
\end{equation}
which we view as a subset of $\R^2\times\{\pm\}$. It consists of four open sectors, one for each component of $R$. By~\eqref{eq:regular-orbit-parametrization}, each fiber $q^{-1}(q)$ is a closed curve along which $\dot\phi$ does not vanish. It is therefore a single periodic orbit of minimal period $T(q)$, the orbit $q$ of the introduction, and $m_q$ is its unique $\varphi_t$-invariant probability. A function on $R$ that is constant along orbits is a function of $q$, and we use the same symbol for both.

A compact regular label set is a compact subset $C\subset q(R)$. Its preimage $q^{-1}(C)$ is compact in $R$, because on it $|u|$ is bounded above and away from zero, $f$ stays away from $\Lambda_1,\Lambda_2,\Lambda_3$, and the sign $\pm$ is locally constant. Since $\gamma(\R^3\setminus R)=0$, the label law
\begin{equation}\label{eq:s71-orbit-marginal}
 \pi=q_\#\gamma
\end{equation}
of the introduction is a probability measure on $q(R)$.

To control the approach to $\R^3\setminus R$, we use the angular weight
\begin{equation}\label{Distance function}
 w(u)\eqdef c_\Lambda\left|\prod_{j=1}^3(f(u)-\Lambda_j)\right|\leq1,
\end{equation}
where the constant $c_\Lambda>0$ is chosen so that $w\le1$. It is homogeneous of degree zero, constant along orbits and positive exactly on $R$, and we write $w(q)$ and $w(E,F)$ for its value on the orbit $q=(E,F,\pm)$.

\subsection{Projective directions and stationary growth}

The instantaneous growth rate of the tangent separation $|v_t|$ depends on $v_t$ only through its projective direction $[v_t]\in\mathbb{RP}^2$. Together with~\eqref{eq:baseSDE}, the linear equation~\eqref{eq:tangent} induces a joint Markov process $(u_t,[v_t])$ on $\R^3\times\mathbb{RP}^2$. Writing $s_t\eqdef v_t/|v_t|$ for a unit representative, differentiation shows that $\log|v_t|$ grows at the rate given by the Euclidean logarithmic drift $Q^\epsilon$,
\begin{equation}\label{eq:cartesian-radial-drift}
 \frac{d}{dt}\log|v_t|
 =Q^\epsilon(u_t,[s_t]),
 \qquad
 Q^\epsilon(u,[s])\eqdef\langle s,Db(u)s\rangle-\epsilon
 \quad(|s|=1).
\end{equation}
No stochastic integral appears in~\eqref{eq:cartesian-radial-drift} because the additive forcing in~\eqref{eq:baseSDE} does not depend on the state.

For a matrix $M\in\R^{3\times3}$, write its projective vector field on $\mathbb{RP}^2$ (identified with even functions on $\Sph^2$) as
\begin{equation}\label{eq:projective-field}
 \mathcal V_M\phi([s])\eqdef \bigl(Ms-\langle s,Ms\rangle s\bigr)\cdot\nabla_s\phi,
 \qquad |s|=1.
\end{equation}
Throughout, we write $s$ or $[s]$ interchangeably for projective directions. Extending $\mathcal L^\epsilon$ from base observables to the joint projective process $(u_t,[v_t])$ on $\R^3\times\mathbb{RP}^2$ gives the generator
\begin{equation}\label{eq:stationary-cartesian-generator}
 \mathcal L^\epsilon
 =(b-\epsilon u)\cdot\nabla_u+\frac\epsilon2\Delta_u+\mathcal V_{Db},
\end{equation}
whose fiber part is $\mathcal V_{Db}$ because the scalar damping has no projective action.

To average this pathwise rate, we use the Furstenberg--Khasminskii formula $\lambda_1^\epsilon=\int Q^\epsilon\,d\mu^\epsilon$. Proposition~\ref{thm:stationary-family} constructs, for every $\epsilon>0$, a stationary joint law $\mu^\epsilon$ on $\R^3\times\mathbb{RP}^2$ with base marginal $\gamma$ for which this formula holds, and proves that these laws and their rescaled images are tight. The choice of $\mu^\epsilon$ matters, because an arbitrary stationary direction law may instead realize a lower exponent. The formula goes back to Furstenberg~\cite{Furstenberg_1963} and Khasminskii~\cite{Khasminskii_1967}. See~\cite{ArnoldKliemannOeljeklaus_1986} for linear systems driven by a diffusion and~\cite{ImkellerLederer_1999,ImkellerLederer_2001} for related formulas. In our setting the proof of Proposition~\ref{thm:stationary-family} derives it from the pathwise identity~\eqref{eq:cartesian-radial-drift}.

\section{Geometric coordinates}\label{sec:moving-frame}

To analyze the linearized equation~\eqref{eq:tangent}, we write tangent vectors in two coordinate frames. The first is an algebraic orthonormal moving frame on the complement of the coordinate axes. Its derivatives are explicit and stay elementary up to the axes and separatrices, so we use it for the global upper bound and the singular cutoff estimates of Section~\ref{sec:two-sided-bounds}. The second consists of frequency--phase coordinates on the regular region, which are used for the rescaling and averaging in Sections~\ref{heuristics} and~\ref{sec:averaging}. In these coordinates the undamped linearized flow is a constant-coefficient shear, so the tangent dynamics have no order-one terms that oscillate along the orbit, and the noise terms isolate both the effective quotient-noise amplitude $\sigma(q)$ of~\eqref{eq:intro-amplitude} and the neutral line.

\subsection{The algebraic moving frame}\label{moving-frame-section}

\begin{figure}[!htbp]
\centering
\includegraphics[width=0.52\textwidth]{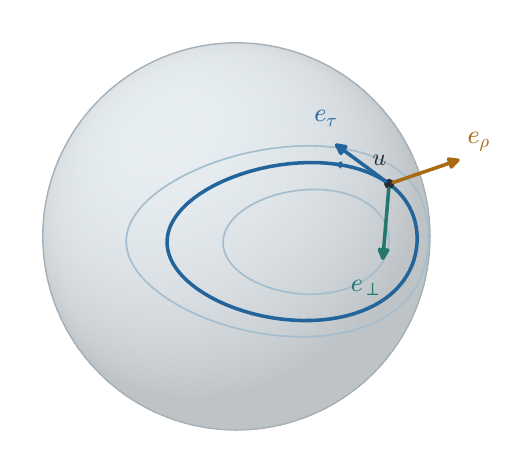}
\caption{The orthonormal moving frame at $u$ on $|u|=1$, showing the outward radial vector $e_\rho=u/r$ (ochre), the orbit tangent $e_\tau=b/|b|$ (blue), and the transverse spherical vector $e_\perp=e_\rho\times e_\tau$ (teal).}
\label{fig:moving-frame}
\end{figure}

On the open set $U\eqdef \{u\in\R^3 \mid |u|>0,\ |b(u)|>0\}$, with $r\eqdef|u|$, define the orthonormal moving frame
\begin{equation}\label{moving-basis}
 e_\rho\eqdef \frac{u}{r},\qquad
 e_\tau\eqdef \frac{b(u)}{|b|},\qquad
 e_\perp\eqdef e_\rho\times e_\tau,
\end{equation}
assembled into the rotation matrix $O(u)\eqdef [e_\rho,e_\tau,e_\perp]\in SO(3)$ (Figure~\ref{fig:moving-frame}). Because $d_1,d_2,d_3$ are all nonzero, $U=\R^3\setminus\bigcup_{j=1}^3\R e_j$ is the complement of the three coordinate axes.

Proposition~\ref{variational-SDE-proposition} and the singular estimates of Section~\ref{sec:two-sided-bounds} use the derivatives of $O$ and $|b|$. Writing $\partial_i\eqdef \partial_{u_i}$, differentiating~\eqref{moving-basis} gives
\begin{equation}\label{eq:frame-derivatives}
\begin{aligned}
 \partial_i|b|&=e_\tau\cdot Db\,e_i, &
 \partial_ie_\tau&=(I-e_\tau e_\tau^\top)Db\,e_i/|b|,\\
 \partial_ie_\rho&=(e_i-(e_\rho\cdot e_i)e_\rho)/r, &
 \partial_ie_\perp&=\partial_ie_\rho\times e_\tau+e_\rho\times\partial_ie_\tau,
\end{aligned}
\end{equation}
and differentiating once more gives
\begin{equation}\label{eq:speed-second-derivative}
 \partial_j\partial_i|b|=(\partial_je_\tau)\cdot Db\,e_i+e_\tau\cdot(\partial_jDb)e_i.
\end{equation}
To write the skew-symmetric connection matrices $M_k\eqdef O^\top\partial_kO$, denote the $k$th Cartesian component of a vector by the superscript $(k)$ and define
\begin{equation}\label{eq:frame-coefficients}
 a_k\eqdef \frac{e_\tau^{(k)}}{r},\qquad
 \zeta_k\eqdef \frac{e_\perp^{(k)}}{r},\qquad
 c_k\eqdef e_\perp\cdot\partial_ke_\tau=\frac{e_\perp\cdot Db(u)e_k}{|b|},
\end{equation}
where the last coefficient has derivative
\begin{equation}\label{eq:connection-coefficient-derivative}
 \partial_jc_i
 =\frac{(\partial_je_\perp)\cdot Db\,e_i+e_\perp\cdot(\partial_jDb)e_i}{|b|}
  -\frac{(e_\perp\cdot Db\,e_i)\partial_j|b|}{|b|^2}.
\end{equation}
The drift matrix below also involves $m\eqdef b\cdot\nabla\log|b|$ and $\Xi\eqdef e_\tau\cdot Db(u)e_\perp+(b\cdot\nabla e_\tau)\cdot e_\perp$.

\begin{proposition}\label{variational-SDE-proposition}
On compact subsets of $U$, the moving-frame coordinates $z_t\eqdef O(u_t)^\top v_t$ satisfy the Stratonovich SDE
\begin{equation}\label{variational-moving-frame-SDE}
 dz_t=S(u_t)z_t\,dt-\sqrt\epsilon\sum_{k=1}^3 M_k(u_t)z_t\circ dW_t^k,
\end{equation}
where
\begin{equation}\label{eq:frame-matrices}
 S\eqdef
 \begin{pmatrix}
  -\epsilon & 0 & 0 \\
  |b|/r & m-\epsilon & \Xi \\
  0 & 0 & -m-\epsilon
 \end{pmatrix},
 \qquad
 M_k=
 \begin{pmatrix}
  0 & -a_k & -\zeta_k \\
  a_k & 0 & -c_k \\
  \zeta_k & c_k & 0
 \end{pmatrix}.
\end{equation}
\end{proposition}
\begin{proof}
Since $v_t$ has finite variation and each column of $O$ is homogeneous of degree zero ($u\cdot\nabla O=0$), the Stratonovich chain rule applied to $z_t=O(u_t)^\top v_t$ yields
\[
 dz_t=\bigl(O^\top Db\,O+(b\cdot\nabla O^\top)O-\epsilon I\bigr)z_t\,dt
      +\sqrt\epsilon\sum_{k=1}^3(\partial_kO^\top)Oz_t\circ dW_t^k.
\]
Expanding $e_\perp=e_\rho\times e_\tau=(r|b|)^{-1}u\times(u\times\Lambda u)$ and using $\nabla f(u)=2r^{-2}(\Lambda u-f(u)u)$, obtained by differentiating~\eqref{normalized-invariant}, give
\[
 e_\perp=\frac{r\bigl(f(u)u-\Lambda u\bigr)}{|b|}=-\frac{r^3}{2|b|}\nabla f(u).
\]
Writing $v=Oz$, orthogonality of the moving frame therefore yields
\[
 u\cdot v=rz_1,\qquad
 \nabla f(u)\cdot v=-\frac{2|b|}{r^3}\,z_3.
\]
Along the undamped linearized flow ($\epsilon=0$), $r$, $u\cdot v$, and $\nabla f(u)\cdot v$ are constant, so $\dot z_1=0$ and $\frac{d}{dt}(|b|z_3)=0$, giving $\dot z_3=-mz_3$. These two equations give the first and third rows of $S$. Skew-symmetry of $(b\cdot\nabla O^\top)O$ and $\operatorname{tr}(Db)=\nabla\cdot b=0$ force the $(2,2)$ entry to be $m$. By quadratic homogeneity $Db(u)u=2b(u)$ and orthogonality $e_\tau\cdot e_\rho=0$, the $(2,1)$ entry is
\[
 e_\tau\cdot Db\,e_\rho+(b\cdot\nabla e_\tau)\cdot e_\rho
 =e_\tau\cdot Db\,e_\rho-e_\tau\cdot(b\cdot\nabla e_\rho)
 =\frac{2|b|}{r}-\frac{|b|}{r}=\frac{|b|}{r},
\]
while the $(2,3)$ entry is $\Xi$ by its definition. This gives $S$. Finally, differentiating $O^\top O=I$ gives $(\partial_kO^\top)O=-O^\top\partial_kO=-M_k$, and~\eqref{eq:frame-derivatives}--\eqref{eq:frame-coefficients} give the entries of $M_k$.
\end{proof}

\subsection{Frequency--phase coordinates on regular orbits}\label{sec:periodic-fast-flow}

To put the undamped linearized flow into constant nilpotent form, we introduce smooth coordinates on the regular region $R$ of Section~\ref{sec:regular-orbits} built from three functions, the orbital frequency $\omega$ of~\eqref{eq:intro-frequency}, an orbital phase $\theta$, and the ratio $f$ of~\eqref{normalized-invariant}. Recall from Section~\ref{sec:regular-orbits} that the regular orbits are parametrized by the angle $\phi$ in~\eqref{eq:regular-orbit-parametrization}.

The phase is $\omega$ times the time since an orbit last crossed the conical half-plane $\{\phi=0\}$, which is $\{u_2=0,\ u_3>0\}$ on $R_{1,\pm}$ and $\{u_2=0,\ u_1>0\}$ on $R_{3,\pm}$. Since $\dot\phi$ never vanishes, every regular orbit crosses this half-plane transversally, once per period, so the map $(u',t)\mapsto\varphi_t(u')$ from $\{\phi=0\}\times\R$ onto $R$ is a local diffeomorphism. Because $\omega T=2\pi$, the orbital phase
\begin{equation}\label{eq:orbital-phase}
 \theta(\varphi_t(u'))\eqdef \omega(u')\,t\pmod{2\pi},
 \qquad \phi(u')=0,\ t\in\R,
\end{equation}
is well defined, and it is smooth from $R$ to $\R/(2\pi\mathbb Z)$, with a single-valued gradient $\nabla\theta$. Directly from the definition,
\begin{equation}\label{eq:phase-along-flow}
 \theta(\varphi_tu)=\theta(u)+\omega(u)t,
 \qquad\text{so}\qquad
 b\cdot\nabla\theta=\omega.
\end{equation}
Under the map $u\mapsto(\omega(u),\theta(u),f(u))$ from $R$ to $(0,\infty)\times(\R/2\pi\mathbb Z)\times\R$, the deterministic flow $\varphi_t$ straightens into a linear shear,
\begin{equation}\label{eq:coordinates-straighten}
 (\omega,\theta,f)(\varphi_tu)=\bigl(\omega(u),\ \theta(u)+\omega(u)t,\ f(u)\bigr).
\end{equation}
By~\eqref{eq:explicit-period-frequency} and~\eqref{normalized-invariant}, $\omega$ is homogeneous of degree $1$ and $f$ is homogeneous of degree $0$. For the phase, quadratic homogeneity of $b$ gives $\varphi_t(\ell u)=\ell\varphi_{\ell t}(u)$ for every $\ell>0$, and the section $\{\phi=0\}$ is a cone, so $\ell u'$ remains in $\{\phi=0\}$. Rewriting $\ell\varphi_t(u')=\varphi_{t/\ell}(\ell u')$ yields
\[
 \theta\bigl(\ell\varphi_t(u')\bigr)
 =\theta\bigl(\varphi_{t/\ell}(\ell u')\bigr)
 =\omega(\ell u')\,\frac{t}{\ell}
 =\omega(u')\,t
 =\theta\bigl(\varphi_t(u')\bigr),
\]
so $\theta$ is also homogeneous of degree $0$. Radial scaling therefore acts diagonally in these coordinates,
\begin{equation}\label{eq:coordinates-scaling}
 (\omega,\theta,f)(\ell u)=\bigl(\ell\omega(u),\ \theta(u),\ f(u)\bigr),
 \qquad \ell>0.
\end{equation}

\begin{figure}[!tbp]
\centering
\includegraphics[width=\textwidth]{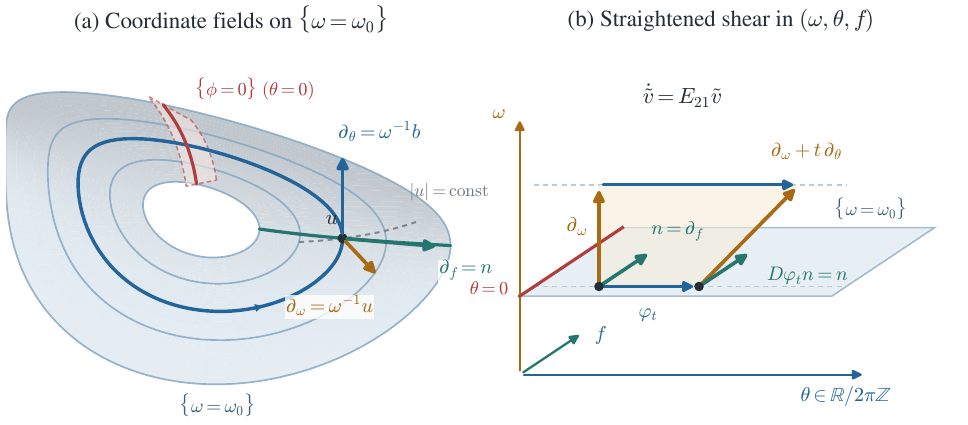}
\caption{Frequency--phase coordinates on a regular branch. Panel (a) shows a constant-frequency surface $\{\omega=\omega_0\}$ in $R_{1,+}$, the conical section $\{\phi=0\}$ anchoring $\theta=0$, an iso-phase curve (teal), and the coordinate vector fields $(\partial_\omega,\partial_\theta,\partial_f)$ at $u$, where the neutral direction $n=\partial_f$ tilts off the constant-radius sphere $|u|=\mathrm{const}$ to keep $\omega$ fixed. Panel (b) shows the straightened coordinates $(\omega,\theta,f)$, where the deterministic flow shears $\partial_\omega$ linearly into $\partial_\omega+t\,\partial_\theta$ while transporting $\partial_f=n$ rigidly.}
\label{fig:frequency-phase}
\end{figure}

Let $H(u)$ be the Jacobian of the coordinate map $u\mapsto(\omega(u),\theta(u),f(u))$,
\begin{equation}\label{eq:frequency-coframe}
 H(u)\eqdef D(\omega,\theta,f)(u)=
 \begin{pmatrix}
  \nabla\omega(u)^\top \\
  \nabla\theta(u)^\top \\
  \nabla f(u)^\top
 \end{pmatrix}.
\end{equation}
Along a deterministic trajectory $u_t=\varphi_tu_0$ and a solution of $\dot v_t=Db(u_t)v_t$, let $\tilde v_t\eqdef H(u_t)v_t$. Differentiating~\eqref{eq:coordinates-straighten} in $u$ along $v_0$ shows that the components of $\tilde v_t$ satisfy
\begin{equation}\label{eq:coordinates-along-flow}
 \frac{d}{dt}\bigl(\nabla\omega\cdot v_t\bigr)=0,\qquad
 \frac{d}{dt}\bigl(\nabla\theta\cdot v_t\bigr)=\nabla\omega\cdot v_t,\qquad
 \frac{d}{dt}\bigl(\nabla f\cdot v_t\bigr)=0,
\end{equation}
that is, $\dot{\tilde v}_t=E_{21}\tilde v_t$ (Figure~\ref{fig:frequency-phase}).

\begin{proposition}\label{prop:frequency-coframe}
On each connected component of $R$, the map $u\mapsto(\omega(u),\theta(u),f(u))$ defines smooth local coordinates whose Jacobian $H$ in~\eqref{eq:frequency-coframe} is invertible everywhere on $R$, with inverse
\begin{equation}\label{eq:coframe-inverse}
 H(u)^{-1}
 =\begin{pmatrix} \partial_\omega & \partial_\theta & \partial_f \end{pmatrix}
 =\begin{pmatrix} \omega(u)^{-1}u & \omega(u)^{-1}b(u) & n(u) \end{pmatrix},
\end{equation}
where $\partial_\omega,\partial_\theta,\partial_f$ are the coordinate vector fields and $n(u)=\partial_f$ is the neutral direction of Section~\ref{sec:intro-averaging}, spanning $\ker d\omega\cap\ker d\theta$ with $df(n)=1$. On compact subsets of $R$, the frequency--phase coordinates $\tilde v_t\eqdef H(u_t)v_t$ satisfy the Stratonovich SDE
\begin{equation}\label{eq:coframe-SDE}
 d\tilde v_t=(E_{21}-\epsilon E_{11})\tilde v_t\,dt
      +\sqrt\epsilon\sum_{k=1}^3 B_k(u_t)\tilde v_t\circ dW_t^k,
 \qquad B_k\eqdef (\partial_kH)H^{-1}.
\end{equation}
\end{proposition}
\begin{proof}
Differentiating~\eqref{eq:coordinates-scaling} at $\ell=1$ gives $H(u)u=\omega(u)e_1$, while differentiating~\eqref{eq:coordinates-straighten} at $t=0$ gives $H(u)b(u)=\omega(u)e_2$. To check invertibility of $H(u)$, suppose that
\[
 \alpha_1\nabla\omega+\alpha_2\nabla\theta+\alpha_3\nabla f=0.
\]
Dotting with $u$ and $b$ forces $\alpha_1\omega=\alpha_2\omega=0$, hence $\alpha_1=\alpha_2=0$ since $\omega>0$, leaving $\alpha_3\nabla f=0$. From the proof of Proposition~\ref{variational-SDE-proposition}, $|\nabla f|=2|b|/r^3>0$ on $U\supset R$, so $\alpha_3=0$. Thus $H(u)$ is smoothly invertible on $R$, and the map $u\mapsto(\omega(u),\theta(u),f(u))$ defines smooth local coordinates with coordinate vector fields
\[
 \partial_\omega=H^{-1}e_1=\omega^{-1}u,
 \qquad
 \partial_\theta=H^{-1}e_2=\omega^{-1}b(u),
 \qquad
 \partial_f=H^{-1}e_3=n(u),
\]
where $n(u)$ is uniquely characterized by $d\omega(n)=d\theta(n)=0$ and $df(n)=1$.

By~\eqref{eq:coordinates-along-flow}, $\tilde v_t=H(u_t)v_t$ solves $\dot{\tilde v}_t=E_{21}\tilde v_t$ at $\epsilon=0$. Now include damping and noise from~\eqref{eq:baseSDE} and~\eqref{eq:tangent}. Because $v_t$ has finite variation, the Stratonovich chain rule applied to $\tilde v_t=H(u_t)v_t$ gives
\[
 d\tilde v_t=\bigl(E_{21}H-\epsilon(u\cdot\nabla H+H)\bigr)v_t\,dt
      +\sqrt\epsilon\sum_{k=1}^3(\partial_kH)v_t\circ dW_t^k.
\]
Differentiating~\eqref{eq:coordinates-scaling} in $u$ yields
\[
 \ell H(\ell u)=\operatorname{diag}(\ell,1,1)\,H(u),
\]
and differentiating this identity in $\ell$ at $\ell=1$ gives
\[
 H(u)+u\cdot\nabla H(u)=E_{11}H(u).
\]
Substituting this identity and writing $v_t=H(u_t)^{-1}\tilde v_t$ establishes~\eqref{eq:coframe-SDE}.
\end{proof}

Along every regular orbit $q$, the coordinate vector field $n$ is transported directly by the deterministic linearized flow, so $t\mapsto n(\varphi_tu)$ is a $T(q)$-periodic solution of $\dot v=Db(\varphi_tu)v$. Indeed, differentiating~\eqref{eq:coordinates-straighten} in $u$ gives $H(\varphi_tu)D\varphi_t(u)=(I+tE_{21})H(u)$, and applying both sides to $n(u)=H(u)^{-1}e_3$ yields
\[
 H(\varphi_tu)D\varphi_t(u)n(u)
 =(I+tE_{21})e_3
 =e_3
 =H(\varphi_tu)n(\varphi_tu),
\]
whence $D\varphi_t(u)n(u)=n(\varphi_tu)$.

\section{Rescaling and the exact generator}\label{heuristics}

To balance the shear against the leading noise, we rescale the phase component of $\tilde v_t=H(u_t)v_t$ by $\delta=\epsilon^{1/3}$ and expand the generator of the resulting projective process in powers of $\delta$. Because the drift of~\eqref{eq:coframe-SDE} is the constant nilpotent matrix $E_{21}$ up to an order-$\epsilon$ diagonal term, the Pinsky--Wihstutz rescaling~\cite{MR1008234} applies to $\tilde v_t$ with no further change of coordinates, and the order-one part of the generator acts only on the base point.

\subsection{The Pinsky--Wihstutz rescaling}\label{subsec:The Pinsky--Wihstutz rescaling}

For $\epsilon>0$, define the scale $\delta$, the diagonal factor $T_\delta$, the rescaled map $H_\delta$ and the rescaled coordinates $y$ by
\begin{equation}\label{eq:pw-scaling}
 \delta\eqdef\epsilon^{1/3},\qquad
 T_\delta\eqdef \operatorname{diag}(1,\delta,1),\qquad
 H_\delta(u)\eqdef T_\delta H(u),\qquad
 y_t\eqdef H_\delta(u_t)v_t=T_\delta\tilde v_t.
\end{equation}
To see how this rescaling affects the coefficient matrices of the linearized
equation, observe that for any matrix $M=(m_{ij})\in\mathbb{R}^{3\times 3}$,
\[
T_\delta M T_\delta^{-1}
=
\begin{pmatrix}
m_{11} & \delta^{-1}m_{12} & m_{13} \\
\delta m_{21} & m_{22} & \delta m_{23} \\
m_{31} & \delta^{-1}m_{32} & m_{33}
\end{pmatrix}.
\]
Thus, conjugation by $T_\delta$ scales the shear, $T_\delta E_{21}T_\delta^{-1}=\delta E_{21}$, and fixes $E_{11}$. It splits each connection matrix $B_k=(\partial_kH)H^{-1}$ into three orders,
\begin{equation}\label{eq:pw-connection}
 T_\delta B_kT_\delta^{-1}=\delta^{-1}N_k+V_k+\delta U_k,
\end{equation}
where
\begin{equation}\label{eq:pw-connection-blocks}
\begin{aligned}
 N_k&\eqdef (B_k)_{12}E_{12}+(B_k)_{32}E_{32}
      =\frac{1}{\omega}(D^2\omega\,b)_kE_{12}+\frac{1}{\omega}(D^2f\,b)_kE_{32},\\
 V_k&\eqdef \sum_{i,j\in\{1,3\}}(B_k)_{ij}E_{ij}+(B_k)_{22}E_{22},\qquad
 U_k\eqdef (B_k)_{21}E_{21}+(B_k)_{23}E_{23}.
\end{aligned}
\end{equation}
Here $H^{-1}e_2=\omega^{-1}b(u)$ by~\eqref{eq:coframe-inverse}, so the first and third rows of $\partial_kH$ give $(B_k)_{12}=(\partial_k\nabla\omega)\cdot(\omega^{-1}b)=\omega^{-1}(D^2\omega\,b)_k$ and $(B_k)_{32}=(\partial_k\nabla f)\cdot(\omega^{-1}b)=\omega^{-1}(D^2f\,b)_k$. Each $N_k$ annihilates $e_1$ and $e_3$ and maps $e_2$ into their span, so $N_k^2=0$. Conjugating~\eqref{eq:coframe-SDE} by $T_\delta$ gives the rescaled Stratonovich SDE on compact subsets of $R$,
\begin{equation}\label{eq:pw-rescaled-SDE}
 dy_t=(\delta E_{21}-\delta^3E_{11})y_t\,dt
      +\sum_{k=1}^3\bigl(\delta^{1/2}N_k+\delta^{3/2}V_k+\delta^{5/2}U_k\bigr)y_t\circ dW_t^k.
\end{equation}

\subsection{Joint projective generator}

With the projective vector fields $\mathcal V_M$ of~\eqref{eq:projective-field}, define the component vector fields on $R\times\mathbb{RP}^2$ by
\[
 X_k\eqdef \mathcal V_{N_k},\qquad
 Y_k\eqdef \partial_{u_k}+\mathcal V_{V_k},\qquad
 Z_k\eqdef \mathcal V_{U_k}.
\]
The joint Stratonovich noise vector fields of $(u_t,[y_t])$ in physical time $t$ are $\delta^{1/2}D_k$, where
\[
 D_k\eqdef X_k+\delta Y_k+\delta^2Z_k,
\]
so in the rescaled time $\tau\eqdef \delta t$ they are the fields $D_k$ themselves.

To expand the joint generator in powers of $\delta$, write $\mathcal L_0\eqdef b\cdot\nabla_u$ for the fast generator, and define the first-order generator
\[
 \mathcal L_1\eqdef \mathcal V_{E_{21}}+\frac12\sum_{k=1}^3X_k^2,
\]
and the exact remainder
\begin{equation}\label{eq:pw-remainder}
\begin{aligned}
 \mathcal E_\delta\eqdef {}&\frac12\sum_{k=1}^3(X_kY_k+Y_kX_k)\\
 &+\delta\left[-u\cdot\nabla_u-\mathcal V_{E_{11}}
       +\frac12\sum_{k=1}^3(Y_k^2+X_kZ_k+Z_kX_k)\right]\\
 &+\frac{\delta^2}{2}\sum_{k=1}^3(Y_kZ_k+Z_kY_k)
       +\frac{\delta^3}{2}\sum_{k=1}^3Z_k^2.
\end{aligned}
\end{equation}

\begin{lemma}\label{thm:pw-generator}
For $\epsilon=\delta^3>0$, the joint generator of $(u_t,[y_t])$ on $R\times\mathbb{RP}^2$ in physical time $t$ is
\begin{equation}\label{eq:pw-full-generator}
 \mathcal L_\delta=\mathcal L_0+\delta\mathcal L_1+\delta^2\mathcal E_\delta.
\end{equation}
In rescaled time $\tau=\delta t$, the generator is $\delta^{-1}\mathcal L_\delta$. Every fixed number of derivatives of the coefficients of $\mathcal E_\delta$ is uniformly bounded on compact subsets of $R\times\mathbb{RP}^2$ for $0<\delta\le1$.
\end{lemma}
\begin{proof}
In physical time $t$, combining the base drift $b-\delta^3u$, the fiber drift $\delta E_{21}-\delta^3E_{11}$ from~\eqref{eq:pw-rescaled-SDE}, and the Stratonovich diffusion $\frac12\sum_k(\delta^{1/2}D_k)^2=\frac\delta2\sum_k D_k^2$ gives
\[
 \mathcal L_\delta=\mathcal L_0+\delta\mathcal V_{E_{21}}
                   +\delta^3(-u\cdot\nabla_u-\mathcal V_{E_{11}})
                   +\frac\delta2\sum_{k=1}^3 D_k^2.
\]
Expanding each $D_k^2$ as an ordered product yields~\eqref{eq:pw-full-generator} with $\mathcal E_\delta$ as in~\eqref{eq:pw-remainder}. Smoothness of $H$ and $H^{-1}$ on $R$ gives uniform bounds on all fixed-order derivatives of the coefficients on compact subsets of $R\times\mathbb{RP}^2$.
\end{proof}

Write $Q_\delta(u,[s])$ for the It\^o logarithmic drift of $\log|y_t|$. Because~\eqref{eq:pw-rescaled-SDE} has no order-one fiber drift and $N_k^2=0$, this drift starts at order $\delta$. We define its leading coefficient, the effective growth observable, for $|s|=1$ by
\begin{equation}\label{eq:pw-leading-radial-drift}
 Q_1(u,[s])\eqdef s_1s_2+\sum_{k=1}^3\left(\frac12|N_ks|^2-\langle s,N_ks\rangle^2\right),
\end{equation}
so that $Q_\delta(u,[s])=\delta Q_1(u,[s])+O(\delta^2)$ uniformly on compact subsets of $R\times\mathbb{RP}^2$ (Lemma~\ref{thm:pw-effective-observable}).

\section{Averaging}\label{sec:averaging}

In this section we average the first-order generator $\mathcal L_1$ over each regular orbit $q$ and identify the resulting frozen system. Because the fast generator $\mathcal L_0=b\cdot\nabla_u$ acts only on the base point and holds the fiber coordinate $[y]$ fixed, this averaging needs no further change of coordinates. The frozen system is a linear equation on $\R^3$ whose solutions starting on the third coordinate axis are constant, while its first two coordinates form a closed two-dimensional nilpotent system with noise amplitude $\sigma(q)$. We then show that $\sigma(q)>0$ and identify the top Lyapunov exponent of this two-dimensional system by scaling to the canonical equation~\eqref{eq:intro-canonical}.

\subsection{Periodic correctors along the base flow}

For a smooth observable $h$ on $R$ (or on $R\times\mathbb{RP}^2$, holding the fiber variable fixed), write $\langle h\rangle_q\eqdef \int h\,dm_q$ for its average against the orbit measure $m_q$ of Section~\ref{sec:regular-orbits}, viewed as a function of $u$ through $q=q(u)$. Along the flow, the orbit average and the periodic corrector $\psi_h$, which inverts $b\cdot\nabla_u$ on $h-\langle h\rangle_q$ (Lemma~\ref{thm:periodic-correctors}), are
\begin{equation}\label{eq:fast-average-corrector}
 \langle h\rangle_q(u)=\frac{1}{T(q)}\int_0^{T(q)}h(\varphi_tu)\,dt,
 \qquad
 \psi_h(u)\eqdef \frac{1}{T(q)}\int_0^{T(q)}t\bigl(h-\langle h\rangle_q\bigr)(\varphi_tu)\,dt,
\end{equation}
where $q=q(u)$.

\begin{lemma}\label{thm:periodic-correctors}
For every smooth $h$ on $R$, the functions $\langle h\rangle_q$ and $\psi_h$ in~\eqref{eq:fast-average-corrector} are smooth on $R$ and satisfy
\begin{equation}\label{eq:fast-corrector-identities}
 b\cdot\nabla_u\psi_h=h-\langle h\rangle_q,
 \qquad
 \langle\psi_h\rangle_q=0.
\end{equation}
The same holds when $h$ depends smoothly on $(u,[s])\in R\times\mathbb{RP}^2$.
\end{lemma}
\begin{proof}
The period $T(q)$ is smooth on each branch of $q(R)$ by~\eqref{eq:explicit-period-frequency}. Substituting $t=T(q)\xi$ writes both integrals in~\eqref{eq:fast-average-corrector} over $\xi\in[0,1]$. Since $(u,\xi)\mapsto\varphi_{\xi T(q(u))}u$ has bounded fixed-order derivatives on compact regular sets, differentiating under the integral gives, for compact regular label sets $C\subset\operatorname{int}C'\Subset q(R)$ and any integer $j\ge0$,
\begin{equation}\label{eq:fast-corrector-bound}
 \|\psi_h\|_{C^j(q^{-1}(C))}\le c_j\|h\|_{C^j(q^{-1}(C'))},
\end{equation}
where $c_j$ depends only on $C,C'$, and $j$. For the centered function $g\eqdef h-\langle h\rangle_q$, integration by parts yields
\[
 b\cdot\nabla_u\psi_h
 =\frac{1}{T(q)}\int_0^{T(q)}t\frac{d}{dt}g(\varphi_tu)\,dt
 =\frac{1}{T(q)}\bigl[tg(\varphi_tu)\bigr]_0^{T(q)}-\frac{1}{T(q)}\int_0^{T(q)}g(\varphi_tu)\,dt
 =g(u),
\]
and averaging again over one period gives $\langle\psi_h\rangle_q=0$. The same identities and bounds hold uniformly in the fiber when $h$ depends smoothly on $(u,[s])\in R\times\mathbb{RP}^2$.
\end{proof}

\subsection{The frozen system and its two-dimensional quotient}

To write the frozen system, fix a regular label $q\in q(R)$ and define the orbit-averaged covariance matrix of the coefficients of the leading noise blocks $N_k$ in~\eqref{eq:pw-connection-blocks} by
\begin{equation}\label{eq:weighted-frozen-covariance}
 \Sigma_q\eqdef \frac{1}{\omega(q)^2}\int\sum_{k=1}^3
 \begin{pmatrix}
  (D^2\omega\,b)_k \\
  (D^2f\,b)_k
 \end{pmatrix}
 \begin{pmatrix}
  (D^2\omega\,b)_k \\
  (D^2f\,b)_k
 \end{pmatrix}^\top m_q(du).
\end{equation}
Using its symmetric nonnegative square root $\Sigma_q^{1/2}$, set
\[
 N_{q,i}\eqdef (\Sigma_q^{1/2})_{1i}E_{12}+(\Sigma_q^{1/2})_{2i}E_{32},
 \qquad i=1,2.
\]
For independent standard real Brownian motions $B^1,B^2$, the frozen system is the linear equation on $\R^3$
\begin{equation}\label{leading-averaged-SDE}
 dy_t=E_{21}y_t\,dt+\sum_{i=1}^2N_{q,i}y_t\,dB_t^i.
\end{equation}
Since $N_{q,i}^2=0$, its It\^o and Stratonovich forms agree. Both $\frac12\sum_{i=1}^2\mathcal V_{N_{q,i}}^2$ and the orbit average of $\frac12\sum_{k=1}^3\mathcal V_{N_k}^2$ depend on the coefficient vectors of $E_{12}$ and $E_{32}$ only through their Gram matrix $\Sigma_q$, so the projective generator of~\eqref{leading-averaged-SDE} is the orbit-averaged operator
\begin{equation}\label{eq:weighted-frozen-generator}
 \overline{\mathcal L}_{1,q}\phi([s])
 \eqdef \int\mathcal L_1(u)\phi([s])\,m_q(du)
 =\mathcal V_{E_{21}}\phi([s])+\frac12\sum_{i=1}^2\mathcal V_{N_{q,i}}^2\phi([s]).
\end{equation}

In the coordinates $(y_1,y_2,y_3)$, the frozen system~\eqref{leading-averaged-SDE} splits into the neutral line and a closed two-dimensional system. Let $L\eqdef\operatorname{span}\{e_3\}=\{y_1=y_2=0\}$ be the third coordinate axis, which corresponds to the neutral line $\ker d\omega\cap\ker d\theta=\operatorname{span}\{n\}$ of Proposition~\ref{prop:frequency-coframe}. It lies in $\ker E_{21}\cap\ker N_{q,1}\cap\ker N_{q,2}$, so every solution starting in $L$ is constant, and the Dirac mass at $[e_3]$ is stationary for~\eqref{eq:weighted-frozen-generator} with zero radial growth.

The fields $\mathcal V_{E_{21}}$, $\mathcal V_{N_{q,1}}$, $\mathcal V_{N_{q,2}}$ vanish at $[e_3]$, hence so do their iterated Lie brackets, and H\"ormander's bracket condition~\cite{Hormander_1967} fails there. Hypoellipticity fails too: $(\overline{\mathcal L}_{1,q}\phi)([e_3])=0$ for every smooth $\phi$, so the Dirac mass at $[e_3]$ is a nonsmooth distributional solution of $\overline{\mathcal L}_{1,q}^*\mu=0$, and $\overline{\mathcal L}_{1,q}^*$ is not hypoelliptic near $[e_3]$. For the same reason there is no smooth corrected logarithm on all of $\mathbb{RP}^2$: for smooth $g$, the drift of $\log|y_t|+g([y_t])$ vanishes at $[e_3]$. We therefore pass to the quotient $\R^3/L$, identified with $\R^2$ by $\Pi(y)\eqdef(y_1,y_2)$, whose coordinates form a closed two-dimensional nilpotent system,
\begin{equation}\label{frozen-orbit-SDE}
 dy_{2,t}=y_{1,t}\,dt,\qquad
 dy_{1,t}=y_{2,t}\sum_{i=1}^2(\Sigma_q^{1/2})_{1i}\,dB_t^i.
\end{equation}
Its noise variance is the $(1,1)$ entry of $\Sigma_q$, which is the amplitude~\eqref{eq:intro-amplitude},
\[
 \sum_{i=1}^2(\Sigma_q^{1/2})_{1i}^2
 =(\Sigma_q)_{11}
 =\frac{1}{\omega(q)^2}\int\bigl|D^2\omega(u)\,b(u)\bigr|^2\,m_q(du)
 =\sigma(q)^2.
\]
When $\sigma(q)>0$, the process $B_t\eqdef \sigma(q)^{-1}\sum_{i=1}^2(\Sigma_q^{1/2})_{1i}B_t^i$ is a standard real Brownian motion.
For such $q$, the angular diffusion induced by
the quotient system satisfies H\"ormander's bracket condition
on $\mathbb{RP}^1$. We verify this condition in the proof of
Lemma~\ref{lem:neutral-angular} and use it there to construct a smooth angular
Poisson corrector. However, the induced projective map
\[
\mathbb{RP}^2\setminus\{[e_3]\}
\longrightarrow\mathbb{RP}^1,
\qquad [y]\longmapsto[\Pi(y)],
\]
is undefined at the neutral direction. Consequently, the
quotient dynamics alone cannot rule out concentration of
the rescaled stationary measures at $[e_3]$ in the
small-noise limit. Section~\ref{sec:neutral-exclusion} rules this out.
\subsection{Positivity and the frozen-orbit exponent}

We next show that $\sigma(q)>0$ on every regular orbit, and that the two-dimensional quotient then has top Lyapunov exponent $\lambda_0\sigma(q)^{2/3}$.

\begin{lemma}\label{lem:frozen-quotient-nonvanishing}
For every regular orbit $q\in q(R)$, the quotient-noise amplitude~\eqref{eq:intro-amplitude} satisfies $\sigma(q)>0$.
\end{lemma}
\begin{proof}
Viewing $\omega$ as a smooth function of $(E,F)$ on each branch of $R$, its gradient is $\nabla\omega(u)=(\partial_E\omega)u+(\partial_F\omega)\Lambda u$. By degree-one homogeneity of $\omega$, Euler's theorem gives $u\cdot\nabla\omega=\omega>0$, so the constants $\partial_E\omega$ and $\partial_F\omega$ along the orbit $q$ are not both zero. Differentiating $\nabla\omega(\varphi_tu)$ in $t$ yields
\begin{equation}\label{eq:hessian-along-orbit}
 D^2\omega(u)\,b(u)=\bigl(\partial_E\omega\,I+\partial_F\omega\,\Lambda\bigr)b(u).
\end{equation}
Because $\Lambda_1<\Lambda_2<\Lambda_3$ are distinct, at most one diagonal entry of $\partial_E\omega\,I+\partial_F\omega\,\Lambda$ vanishes. On the other hand, at any crossing of a coordinate plane $\{u_k=0\}$ on the regular orbit $q$, the remaining two coordinates are nonzero (otherwise $b=0$), so $\dot u_k\ne0$ and crossings are isolated. At any point of $q$ with $u_1u_2u_3\ne0$, all three entries of $b(u)$ are nonzero, so $D^2\omega(u)\,b(u)\ne0$. Continuity along the orbit gives $\sigma(q)>0$.
\end{proof}

On every regular orbit $q\in q(R)$, Lemma~\ref{lem:frozen-quotient-nonvanishing} gives $\sigma(q)>0$, so identifying $(X,Y)=(y_2,y_1)$ in~\eqref{frozen-orbit-SDE} yields the two-dimensional nilpotent equation
\[
 dX_t=Y_t\,dt,\qquad dY_t=\sigma(q)X_t\,dB_t.
\]
The Brownian scaling
\[
 (\widetilde X_s,\widetilde Y_s)
 \eqdef\bigl(\sigma^{1/3}X_{\sigma^{-2/3}s},\;\sigma^{-1/3}Y_{\sigma^{-2/3}s}\bigr),
 \qquad
 \widetilde B_s\eqdef \sigma^{1/3}B_{\sigma^{-2/3}s},
\]
with $\sigma=\sigma(q)$, transforms this system into the canonical equation~\eqref{eq:intro-canonical} while rescaling time by $\sigma(q)^{2/3}$. Since the canonical equation has top Lyapunov exponent $\lambda_0$~\cite{AuslenderMilshtein_1982,MR1057870} (see also~\cite[Section 3.2]{Baxendale_2025}), the two-dimensional quotient has top Lyapunov exponent equal to the frozen-orbit exponent
\begin{equation}\label{eq:frozen-orbit-exponent}
 \lambda(q)\eqdef \lambda_0\sigma(q)^{2/3}.
\end{equation}

\section{Stationary measures}\label{sec:stationary-measures}

To link the orbitwise frozen dynamics of Section~\ref{sec:averaging} with the top Lyapunov exponent $\lambda_1^\epsilon$, we pass from finite-time trajectory growth to stationary laws of the joint projective process $(u_t,[v_t])$. In Section~\ref{Stationary Measure for the Projective Process}, we construct stationary laws $\mu^\epsilon$ realizing $\lambda_1^\epsilon$ through the Furstenberg--Khasminskii formula and show that every small-noise limit of their rescaled pushforwards disintegrates into orbitwise stationary laws of the frozen generator $\overline{\mathcal L}_{1,q}$. Because the Dirac mass at $[e_3]$ also solves this frozen stationarity equation with zero growth, Section~\ref{sec:stationary-selection} then isolates the sub-leading transverse noise near $[e_3]$ and rules out stationary probability measures for the resulting affine planar model.

\subsection{Stationary measures for the projective process}\label{Stationary Measure for the Projective Process}

With the rescaled coordinate map $H_\delta(u)=T_\delta H(u)$ of~\eqref{eq:pw-scaling}, define the Pinsky--Wihstutz (PW) map $\Psi_\delta\colon \R^3\times\mathbb{RP}^2\to\R^3\times\mathbb{RP}^2$ by
\[
 \Psi_\delta(u,[v])\eqdef \bigl(u,\,[H_\delta(u)v]\bigr)
 \qquad (u\in R),
\]
extended by the identity off $R$. Combining the multiplicative ergodic theorem over the stationary base process with Krylov--Bogoliubov time averaging produces stationary laws $\mu^\epsilon$ of $(u_t,[v_t])$ realizing $\lambda_1^\epsilon$ through the Euclidean logarithmic drift $Q^\epsilon$ of~\eqref{eq:cartesian-radial-drift}, whose PW images remain tight as $\epsilon\downarrow0$.

\begin{proposition}
\label{thm:stationary-family}
For every $\epsilon>0$ there is a stationary law $\mu^\epsilon$ of $(u_t,[v_t])$ with base marginal $\gamma$ such that
\begin{equation}\label{eq:stationary-top-FK}
 \lambda_1^\epsilon=\int Q^\epsilon\,d\mu^\epsilon.
\end{equation}
The laws $\mu^\epsilon$ and their PW images $\nu^\epsilon=(\Psi_\delta)_\#\mu^\epsilon$ are tight.
\end{proposition}
\begin{proof}
We first choose an initial direction that realizes the top exponent almost surely, then pass to a stationary limit by time averaging. Since $\|Db(u)\|\le C|u|$, the fundamental matrix $V_t\eqdef D\Phi_t^\epsilon(u_0)$ of~\eqref{eq:tangent} satisfies
\[
 \log^+\|V_1^{\pm1}\|\le\int_0^1(C|u_t|+\epsilon)\,dt,
 \qquad \int(C|u|+\epsilon)^2\,d\gamma<\infty.
\]
The stationary chain of unit path segments has a unique invariant law. Indeed, its endpoint marginal is the unique invariant law $\gamma$ of the base kernel $P_1$ by Lemma~\ref{lem:gaussian-base-stationarity}, and the transition rule then determines the next segment. Uniqueness makes this invariant law extreme, so its stationary shift is ergodic by~\cite[Theorem 5.1 and Definition 4.1]{Hairer_2008}, and the multiplicative ergodic theorem~\cite[Theorem 2.2.6]{Filip_2017} applies. An independent uniform initial unit vector $v_0$ avoids the proper lower-growth subspace, conditional on the full base path, and hence achieves top growth almost surely. Moreover, $\int_n^{n+1}(C|u_t|+\epsilon)\,dt$ has bounded second moments, so Borel--Cantelli gives $n^{-1}\int_n^{n+1}(C|u_t|+\epsilon)\,dt\to0$, extending the integer-time growth to continuous time.

For this initial vector $v_0$,
\[
 \left|t^{-1}\log|V_tv_0|\right|
 \le t^{-1}\int_0^t(C|u_s|+\epsilon)\,ds.
\]
By Jensen's inequality and stationarity of $u_s$, the right-hand side is bounded in $L^2$ uniformly in $t\ge1$, giving uniform integrability, so the top-growth limit holds in $L^1$. Write $\mathcal P_h$ for the joint projective transition semigroup at time $h\ge0$. The time-averaged law $\mu_t\eqdef t^{-1}\int_0^t\operatorname{Law}(u_s,[V_sv_0])\,ds$ satisfies
\[
 \int Q^\epsilon\,d\mu_t\longrightarrow\lambda_1^\epsilon,
 \qquad
 \left|\int\mathcal P_h\phi\,d\mu_t-\int\phi\,d\mu_t\right|
 \le 2h\|\phi\|_\infty/t
\]
for every bounded measurable $\phi$. The Gaussian marginal and compact fiber imply tightness, so Prokhorov's theorem~\cite[Theorem 2.5]{PakshirajanSreehari_2021} supplies a weak limit $\mu^\epsilon$. Stopped smooth continuous dependence and the exit estimate~\eqref{eq:base-exit} make the joint semigroup Feller, so $\mu^\epsilon$ is stationary. Since $|Q^\epsilon|\le C|u|+\epsilon$ and all laws share the Gaussian marginal $\gamma$, truncation at $|u|=c$ passes the growth integral to the limit and gives~\eqref{eq:stationary-top-FK}.

Because the PW map $\Psi_\delta$ fixes the base everywhere, both families have Gaussian base marginal and are tight.
\end{proof}

Since $\Psi_\delta$ fixes the base, every weak limit of $\mu^\epsilon$ or $\nu^\epsilon$ as $\epsilon\downarrow0$ has base marginal $\gamma$, hence orbit-label marginal $\pi=q_\#\gamma$ of~\eqref{eq:s71-orbit-marginal} on the label space~\eqref{eq:label-space}. If $C$ is a compact regular label set with $\pi(\partial C)=0$, then $\partial q^{-1}(C)\subset q^{-1}(\partial C)$, so weak convergence also holds after restriction to $q^{-1}(C)\times\mathbb{RP}^2$ by the bounded almost-everywhere continuous test form of the portmanteau theorem~\cite[Theorem 3.5]{PisztoraSullivan_2010}.

Because $\mathcal L_0=b\cdot\nabla_u$ acts on the base variable alone, any small-noise limit of $\nu^\epsilon$ disintegrates into orbit time measures and fiber laws that are stationary for the frozen dynamics. Here $P_t^q$ denotes the projective transition semigroup on $\mathbb{RP}^2$ of the frozen equation~\eqref{leading-averaged-SDE}, whose generator is the orbit-averaged operator $\overline{\mathcal L}_{1,q}$ in~\eqref{eq:weighted-frozen-generator}.

\begin{lemma}
\label{thm:transported-disintegration}
Let $\nu^{\epsilon_n}=(\Psi_{\epsilon_n^{1/3}})_\#\mu^{\epsilon_n}\Rightarrow\nu^0$, where $\mu^{\epsilon_n}$ are stationary laws of $(u_t,[v_t])$ with Gaussian base marginal and $\epsilon_n\downarrow0$. Then
\begin{equation}\label{eq:transported-disintegration}
 \nu^0(du,ds)=\pi(dq)\,m_q(du)\,\nu_q(ds)
\end{equation}
for a measurable family of projective probabilities $\nu_q$, and $\nu_q$ is stationary for $P_t^q$ for $\pi$-almost every $q$.
\end{lemma}
\begin{proof}
The generator expansion~\eqref{eq:pw-full-generator} separates fast base invariance from the next-order stationarity identity. For any smooth test function $h$ on $R\times\mathbb{RP}^2$ with compact regular base support, pullback by $\Psi_\delta$ and zero extension give a smooth test function on $\R^3\times\mathbb{RP}^2$. Stationarity and~\eqref{eq:pw-full-generator} therefore imply
\[
 \int\mathcal L_0h\,d\nu^\epsilon
 =-\delta\int\mathcal L_1h\,d\nu^\epsilon
   -\delta^2\int\mathcal E_\delta h\,d\nu^\epsilon\longrightarrow0.
\]
Since all coefficients and derivatives are bounded on the fixed regular support, $\int(b\cdot\nabla_u h)\,d\nu^0=0$. The shifted tests $h(\varphi_tu,[s])$ remain supported in one compact orbit family on bounded time intervals, whence
\[
 \frac{d}{dt}\int h(\varphi_tu,[s])\,\nu^0(du,ds)
 =\int(b\cdot\nabla_u)\bigl(h(\varphi_tu,[s])\bigr)\,\nu^0(du,ds)=0.
\]
These tests determine measures on the full-mass regular region $R$, proving invariance under $(u,[s])\mapsto(\varphi_tu,[s])$.

Disintegrating $\nu^0$ first over $(q,[s])$ via~\cite[Theorems 1 and 2(iii)]{ChangPollard_1997} yields orbit-invariant conditional laws on each regular orbit (simultaneously for all $t$ by countable rational times and continuity), which must equal the unique flow-invariant probability $m_q$. Disintegrating the remaining marginal over $q$ gives~\eqref{eq:transported-disintegration}.

For $a\in C_c^\infty$ on a regular label component and $\phi\in C^\infty(\mathbb{RP}^2)$, set $h(u,[s])\eqdef a(q(u))\phi([s])$, so that $\mathcal L_0h=0$. Dividing the stationarity identity by $\delta$ and passing to the limit gives
\[
 0=\int\mathcal L_1h\,d\nu^0
  =\int a(q)\left[\int\overline{\mathcal L}_{1,q}\phi\,d\nu_q\right]\pi(dq).
\]
Varying $a$ over smooth compactly supported functions, followed by a countable $C^2$-dense family of $\phi$, shows that $\int\overline{\mathcal L}_{1,q}\phi\,d\nu_q=0$ for every smooth $\phi$ outside one $\pi$-null set.

Finally, to pass from the generator to the semigroup, fix such a $q$ and let $M_t$ be the fundamental matrix of~\eqref{leading-averaged-SDE}. The equation $d(M_t^{-1})=-M_t^{-1}E_{21}\,dt-\sum_i M_t^{-1}N_{q,i}\,dB_t^i$ with $M_0^{-1}=I$ has a global solution, and It\^o's rule gives $M_t^{-1}M_t=I$ because $N_{q,i}^2=0$. Both $M_t$ and $M_t^{-1}$ have finite moments of every fixed order on bounded time intervals, and derivatives of their projective action are bounded by polynomials in these norms. Consequently $P_t^q$ preserves smooth functions, and
\[
 \frac{d}{dt}\int P_t^q\phi\,d\nu_q
 =\int\overline{\mathcal L}_{1,q}P_t^q\phi\,d\nu_q=0.
\]
Density of smooth functions in $C(\mathbb{RP}^2)$ proves semigroup stationarity.
\end{proof}

\subsection{Transverse noise at the neutral line}\label{sec:stationary-selection}

Recall from Section~\ref{sec:averaging} that the Dirac mass at $[e_3]$ is stationary for $P_t^q$ with zero radial growth, because $e_3$ is annihilated by $E_{21}$ and every $N_{q,i}$ in~\eqref{leading-averaged-SDE}. Lemma~\ref{thm:transported-disintegration} alone therefore leaves a stationary-selection problem, which requires retaining the sub-leading noise fields of Lemma~\ref{thm:pw-generator} near $[e_3]$. In the rescaled frequency--phase coordinates $(u,[y])$ and rescaled time $\tau=\delta t$, the joint Stratonovich noise vector fields are $D_k=X_k+\delta Y_k+\delta^2Z_k$ from Section~\ref{heuristics}, so the carr\'e du champ of $\delta^{-1}\mathcal L_\delta$ on a smooth observable $h$ is
\[
 \delta^{-1}\bigl(\mathcal L_\delta(h^2)-2h\mathcal L_\delta h\bigr)
 =\sum_{k=1}^3(D_kh)^2.
\]
On the plane $\{y_2=0\}$ containing $[e_3]$, we have $N_ky=0$, so the leading fiber fields $X_k=\mathcal V_{N_k}$ vanish, leaving
\begin{equation}\label{eq:neutral-plane-noise}
 \sum_{k=1}^3(D_kh)^2
 =\delta^2\sum_{k=1}^3(Y_kh+\delta Z_kh)^2=O(\delta^2)
\end{equation}
on compact regular sets. The sub-leading field $Y_k=\partial_{u_k}+\mathcal V_{V_k}$ moves $[e_3]$ only through its fiber part $\mathcal V_{V_k}$, whose value at $[e_3]$ is $(V_k)_{13}e_1$ by~\eqref{eq:pw-connection-blocks}. Because the first row of $H$ is $\nabla\omega^\top$ and $H^{-1}e_3=n$ by~\eqref{eq:coframe-inverse}, this coefficient is
\begin{equation}\label{eq:neutral-transverse-entry}
 (B_k)_{13}=(\partial_k\nabla\omega)\cdot n=(D^2\omega\,n)_k.
\end{equation}

\begin{figure}[!htbp]
\centering
\includegraphics[width=\textwidth]{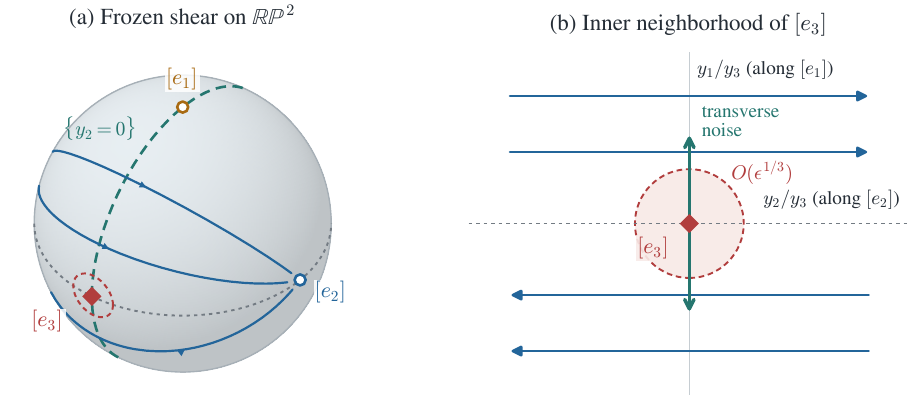}
\caption{Projective geometry of neutral-line exclusion. Panel (a) shows the frozen shear on $\mathbb{RP}^2$ sweeping points toward $[e_2]$ except at the neutral point $[e_3]$, and panel (b) shows the inner neighborhood of $[e_3]$, where sub-leading transverse noise kicks trajectories into the sheared region.}
\label{fig:neutral-selection}
\end{figure}

In Section~\ref{sec:neutral-exclusion} we rescale transverse displacements from $[e_3]$ by $\delta^{-1}$ and average along the orbit $q$. After an affine coordinate change, this produces a sheared planar system in which this sub-leading transverse noise contributes an additive Brownian driver independent of the multiplicative quotient driver (Figure~\ref{fig:neutral-selection}). The following auxiliary proposition shows that this independent additive forcing rules out any invariant probability measure at the inner scale.

\begin{proposition}\label{thm:affine-no-stationary}
For independent standard real Brownian motions $B^1,B^2$, $\sigma\in\R$, and $c>0$,
\begin{equation}\label{eq:affine-neutral-model}
 dX=Y\,dt,\qquad dY=\sigma X\,dB^1+c\,dB^2
\end{equation}
has no invariant probability.
\end{proposition}
\begin{proof}
In this proof, let $M_t$ be the homogeneous fundamental matrix of~\eqref{eq:affine-neutral-model}, which has determinant one because its drift and noise matrices are nilpotent and trace-free. By variation of constants, the solution from $z_0\in\R^2$ is the volume-preserving random affine map
\[
 Z_t=M_tz_0+\xi_t,
 \qquad
 \xi_t\eqdef c M_t\int_0^t g_s\,dB^2_s,
 \qquad
 g_s\eqdef M_s^{-1}e_2.
\]
Since the noise matrix annihilates $e_2$, differentiating $M_s^{-1}$ gives $g_s'=-M_s^{-1}e_1$ and $\det(g_s,g_s')=1$, so conditional on $B^1$ the additive part $\xi_t$ is Gaussian with strictly positive definite covariance for $t>0$. Any stationary probability therefore has a Lebesgue density $p$ satisfying
\[
 p(z)=\mathbb E\bigl[p\bigl(M_t^{-1}(z-\xi_t)\bigr)\bigr]
 \qquad\text{for almost every }z.
\]
Applying Jensen's inequality to the strictly convex function $G(a)\eqdef a^2/(1+a)\le a$ and integrating over $\R^2$ gives
\[
 \int_{\R^2}G(p(z))\,dz
 \le \mathbb E\int_{\R^2}G\bigl(p(M_t^{-1}(z-\xi_t))\bigr)\,dz
 =\int_{\R^2}G(p(x))\,dx<\infty,
\]
where the equality uses $\det M_t=1$. Strict convexity forces $p(M_t^{-1}(z-\xi_t))=p(z)$ almost surely for almost every $z$, and conditional Gaussian nondegeneracy of $\xi_t$ then forces $p$ to be invariant under almost every translation and hence constant, contradicting $\int_{\R^2}p=1$.
\end{proof}

Independence of $B^2$ from $B^1$ is essential here. When $B^2=B^1$ and $\sigma\ne0$, the equation $dY=(\sigma X+c)\,dB^1$ instead admits the stationary point mass at $(-c/\sigma,0)$, and exclusion fails.

\section{Proofs of the main results}\label{sec:small-noise-asymptotics}

We now assemble the coordinate frames, averaging identities, and stationary-measure results of Sections~\ref{sec:moving-frame}--\ref{sec:stationary-measures} to prove Theorem~\ref{thm:exact-main}. Recall $\delta=\epsilon^{1/3}$, and let $\mu^\epsilon$ be the stationary law of $(u_t,[v_t])$ from Proposition~\ref{thm:stationary-family} attaining the top Lyapunov exponent. The Furstenberg--Khasminskii formula~\eqref{eq:stationary-top-FK} gives
\begin{equation*}
    \lambda_1^\epsilon
    =
    \int_{\mathbb{R}^3\times\mathbb{RP}^2}
    Q^\epsilon(u,s)\,\mu^\epsilon(du,ds).
\end{equation*}

Let $\chi_\eta$ be the smooth cutoffs constructed in Section~\ref{subsec:regular-FK-limit} (see~\eqref{eq:s71-cutoff} and Lemma~\ref{lem:s71-cutoff-invariance}). Each $\chi_\eta$ satisfies $0\leq\chi_\eta\leq1$, has compact support in $R$, is invariant along the deterministic orbits of $\varphi_t$, and increases to $1$ on $R$ as $\eta\downarrow0$. Because $\chi_\eta$ is invariant along every regular orbit, it depends on $u$ only through the orbit label $q$, so $\chi_\eta(q)$ is well defined. We split the normalized growth integral as
\begin{equation*}
    \frac{\lambda_1^\epsilon}{\delta}
    = \frac{1}{\delta}
        \int \chi_\eta(u)Q^\epsilon(u,s)\,
        \mu^\epsilon(du,ds)
    +
   \frac{1}{\delta}
        \int \bigl(1-\chi_\eta(u)\bigr)Q^\epsilon(u,s)\,
        \mu^\epsilon(du,ds)
    \,.
\end{equation*}

The proof rests on two assertions. First, for every fixed $\eta>0$, the compact regular contribution satisfies (see~\eqref{eq:coefficient-local-limit} below)
\begin{equation*}
    \lim_{\epsilon\downarrow0} \frac{1}{\delta}
        \int \chi_\eta(u)Q^\epsilon(u,s)\,
        \mu^\epsilon(du,ds)
    =
    \int
    \chi_\eta(q)\lambda(q)\,\pi(dq).
\end{equation*}
Here $\lambda(q)=\lambda_0\sigma(q)^{2/3}$ is the frozen-orbit exponent~\eqref{eq:frozen-orbit-exponent}, and $\pi=q_\#\gamma$ is the orbit-label marginal~\eqref{eq:s71-orbit-marginal}.

Second, the cutoff is removed uniformly in $\epsilon$ (Lemma~\ref{lem:coefficient-signed-tails}),
\begin{equation*}
    \lim_{\eta\downarrow0}
    \limsup_{\epsilon\downarrow0}
    \left| \frac{1}{\delta}
        \int \bigl(1-\chi_\eta(u)\bigr)Q^\epsilon(u,s)\,
        \mu^\epsilon(du,ds) \right|
    =0.
\end{equation*}

Together with the positivity and integrability of $\lambda$ established in Lemma~\ref{lem:coefficient-positive-integrable}, these assertions allow us to take $\epsilon\downarrow0$ first and then $\eta\downarrow0$. Since $\chi_\eta(q)\uparrow1$ on $q(R)$, we obtain
\begin{equation*}
    \lim_{\epsilon\downarrow0}
    \frac{\lambda_1^\epsilon}{\epsilon^{1/3}}
    =
    \int \lambda(q)\,\pi(dq)
    =c_0\in(0,\infty).
\end{equation*}

The remainder of this section carries out these steps. Section~\ref{sec:two-sided-bounds} develops the moving-frame and adapted-norm estimates that yield the global upper bound and control the singular cutoff errors. Section~\ref{subsec:regular-FK-limit} constructs the regular cutoffs $\chi_\eta$ and transfers the localized growth integral to the effective observable $Q_1$, while Section~\ref{sec:neutral-exclusion} rules out concentration on the neutral line $[e_3]$ to identify the compact regular limit. Finally, Section~\ref{sec:exact-coefficient} proves integrability of $\lambda$ and uniform cutoff removal, and combines the two limits to complete the proof of Theorem~\ref{thm:exact-main}.

\subsection{The upper bound and cutoff estimates}\label{sec:two-sided-bounds}

To bound the stationary integral of the Euclidean logarithmic drift $Q^\epsilon$ of~\eqref{eq:cartesian-radial-drift} by $O(\epsilon^{1/3})$ and to control the singular tails when removing the regular cutoffs $\chi_\eta$ in Section~\ref{sec:exact-coefficient}, we work in the algebraic moving frame of Section~\ref{moving-frame-section}, whose derivatives remain elementary up to the coordinate axes and separatrices. Using the invariant ratio $f$ of~\eqref{normalized-invariant} and the angular weight $w$ of~\eqref{Distance function}, we build an adapted norm whose drift is bounded by $C\epsilon^{1/3}w^{-2/3}$ away from a small $\delta$-dependent neighborhood of the singular set, and integrate this bound against the Gaussian marginal $\gamma$ of~\eqref{eq:intro-gaussian}.

We begin by comparing the angular speed $\beta\eqdef |b(u)|/r^2$ with the angular weight $w$, which is proportional to the product of the distances from $f$ to the three critical values $\Lambda_j$.

\begin{lemma}\label{beta-inequality}
For $u\ne0$, the angular speed $\beta$ satisfies
\[
 \beta(u)^2\ge
 \frac{w(u)}{c_\Lambda(\Lambda_3-\Lambda_1)}.
\]
\end{lemma}
\begin{proof}
Put $p_i\eqdef (u_i/|u|)^2$. The definition of $f$ and Lagrange's identity $|u\times\Lambda u|^2=|u|^2|\Lambda u|^2-(u\cdot\Lambda u)^2$ give
\[
 f=\sum_i\Lambda_ip_i,\qquad \sum_i p_i=1,\qquad
 \beta^2=\sum_i\Lambda_i^2p_i-f^2.
\]
If $f\in[\Lambda_1,\Lambda_2]$, summing $p_i(\Lambda_i-\Lambda_1)(\Lambda_i-\Lambda_2)\ge0$ gives
\begin{align*}
 \beta^2
 &\ge (\Lambda_1+\Lambda_2)f-\Lambda_1\Lambda_2-f^2
   =(f-\Lambda_1)(\Lambda_2-f),\\
 w&=c_\Lambda(f-\Lambda_1)(\Lambda_2-f)(\Lambda_3-f)
 \le c_\Lambda(\Lambda_3-\Lambda_1)(f-\Lambda_1)(\Lambda_2-f).
\end{align*}
For $f\in[\Lambda_2,\Lambda_3]$, use $p_i(\Lambda_i-\Lambda_2)(\Lambda_i-\Lambda_3)\ge0$ instead, which gives
\[
 \beta^2\ge(f-\Lambda_2)(\Lambda_3-f),\qquad
 w\le c_\Lambda(\Lambda_3-\Lambda_1)(f-\Lambda_2)(\Lambda_3-f).
\]
The endpoints are included by continuity.
\end{proof}

On $\{r>0,w>0\}$, with the moving frame $O$ of~\eqref{moving-basis}, define the gauge $A_{\delta}$ and its logarithmic \emph{norm defect} $g_{\delta}$ by
\begin{equation}\label{eq:upper-adapted-norm}
 \begin{aligned}
     A_\delta & \eqdef \operatorname{diag}
 \left(1,\frac{\delta w^{1/3}}{r\beta},\beta\right)O^\top, \\
 g_\delta(u,[s])& \eqdef \log|A_\delta(u)s|,\qquad |s| = 1.
 \end{aligned}
\end{equation}
The factors $\beta^{-1}$ and $\beta$ cancel the diagonal fast drift of the moving-frame equation, while the transverse scale $\delta w^{1/3}/r$ balances shear against connection noise, so that the adapted drift is bounded by $C\delta w^{-2/3}$, which is integrable against $\gamma$.

We next prove the estimates needed for the global upper bound and the uniform cutoff removal. Lemma~\ref{lemma-7.5} gives integrability of $w^{-2/3}$ and sublevel estimates for $w$, while Lemma~\ref{cutoff-removal-lemma} bounds the adapted logarithmic drift and the gradient of the norm defect.

The function $w^{-2/3}$ is singular exactly on the critical levels $f(u)=\Lambda_j$, $j\in\{1,2,3\}$. Since $w$ is homogeneous of degree zero, we study its angular singularities on the unit sphere. Writing $u=r\hat u$, with $r=|u|>0$ and $\hat u\in\mathbb S^2$, we have $w(u)=w(\hat u)$. On the unit sphere, the strict ordering of the eigenvalues implies that the extreme levels $f=\Lambda_1$ and $f=\Lambda_3$ consist only of the elliptic equilibria $\pm e_1$ and $\pm e_3$, respectively, since the corresponding level equations reduce to definite quadratic forms.

The middle level has a different geometry. Indeed,
\[
 f(\hat u)-\Lambda_2
 =(\Lambda_3-\Lambda_2)\hat u_3^2
  -(\Lambda_2-\Lambda_1)\hat u_1^2.
\]
Cancellation between the two squared terms allows this expression to vanish away from the hyperbolic equilibria $\pm e_2$. More precisely,
\[
 f(\hat u)=\Lambda_2
 \quad\Longleftrightarrow\quad
 \hat u_3=\pm
 \sqrt{\frac{\Lambda_2-\Lambda_1}{\Lambda_3-\Lambda_2}}\,\hat u_1.
\]
These two planes through the origin intersect $\mathbb S^2$ in two great circles meeting at $\pm e_2$. Thus the middle critical level contains the entire separatrix structure, not just the hyperbolic equilibria.

On the region where the adapted norm is used, the rescaled adapted Furstenberg--Khasminskii integrand is bounded in absolute value by $Cw^{-2/3}$ (Lemma~\ref{cutoff-removal-lemma}). The integrability of this upper bound therefore depends on how $w$ vanishes along these circles and at their crossings. This integrability is needed for the global estimate in Proposition~\ref{thm:upper-bound} and the cutoff removal in Lemma~\ref{lem:coefficient-signed-tails}, which allows us to pass from the localized asymptotic formula to the global scaling law in Theorem~\ref{thm:exact-main}.

To estimate the angular weight, we therefore distinguish neighborhoods of the elliptic equilibria, neighborhoods of the hyperbolic equilibria, and neighborhoods of the regular portions of the separatrix. The different local forms of $w$ in these regions determine both the integrability of $w^{-2/3}$ and the area of the sublevel sets of $w$. The sublevel estimate loses a logarithm at the separatrix crossings $\pm e_2$, and this loss is mild enough that $w^{-2/3}$ remains integrable on the sphere.

\begin{lemma}\label{lemma-7.5}
Write $\operatorname{area}$ for unnormalized surface area on $\mathbb S^2$ and $dS$ for surface measure, so
$\operatorname{area}(\mathbb S^2)=4\pi$. With $w$ as in~\eqref{Distance function}:
\begin{enumerate}[label=(\roman*),ref=(\roman*)]
\item\label{item:integrability} $w^{-2/3}\in L^1(\gamma)$.
\item\label{item:spherical-measure} For $0<h\le1$,
$\operatorname{area}\{\hat u\in\mathbb S^2 \mid w(\hat u)<h\}\le Ch(1+|\log h|)$.
\item\label{item:shell-estimate} For $p>0$ and $0<c_1<c_2$,
\[
 \int_{\{c_1h\le w(\hat u)\le c_2h\}}w(\hat u)^{-p}\,dS(\hat u)
 \le C_{p,c_1,c_2}h^{1-p}(1+|\log h|),\qquad 0<h\le1.
\]
\end{enumerate}
\end{lemma}
\begin{proof}
Using spherical coordinates (see for example~\cite{Evans_PDE}, Appendix C.3), we get
\begin{align*}
 \int_{\mathbb R^3}w(u)^{-2/3}\,\gamma(du)
 &=\pi^{-3/2}\int_0^\infty\int_{\mathbb S^2}
       w(\hat u)^{-2/3}e^{-r^2}r^2\,dS(\hat u)\,dr\\
 &=\pi^{-3/2}
   \left(\int_0^\infty e^{-r^2}r^2\,dr\right)
   \left(\int_{\mathbb S^2}w(\hat u)^{-2/3}\,dS(\hat u)\right).
\end{align*}
The Gaussian makes the radial integral finite, so part~(i) reduces to proving integrability on the sphere $\mathbb{S}^2$. We establish this together with the sublevel estimate in part~(ii), examining the three types of neighborhoods described above.

Near the equilibria $\pm e_1$, coordinates $(x,y)=(\hat u_2,\hat u_3)$ give
\[
 f-\Lambda_1
 =(\Lambda_2-\Lambda_1)x^2+(\Lambda_3-\Lambda_1)y^2.
\]
The other two factors in $w$ are bounded away from zero on a sufficiently small neighborhood, so $w\asymp x^2+y^2$. Near $\pm e_3$, the same conclusion follows in coordinates $(x,y)=(\hat u_1,\hat u_2)$ from
\[
 \Lambda_3-f
 =(\Lambda_3-\Lambda_1)\hat u_1^2
  +(\Lambda_3-\Lambda_2)\hat u_2^2.
\]
In each of these charts, the surface-area element is comparable to planar area. For example, near $\pm e_1$,
\[
 \hat u_1=\pm\sqrt{1-x^2-y^2},
 \qquad
 dS=(1-x^2-y^2)^{-1/2}\,dx\,dy\asymp dx\,dy.
\]
Local integrability of $w^{-2/3}$ around $\pm e_1$ and $\pm e_3$ therefore follows by comparison with the planar integral
\[
 \int_{\{x^2+y^2<1\}}(x^2+y^2)^{-2/3}\,dx\,dy
 =2\pi\int_0^1 t^{-4/3}t\,dt
 =2\pi\int_0^1 t^{-1/3}\,dt<\infty.
\]
Moreover, $w<h$ implies $x^2+y^2<Ch$. The sublevel set in each chart is therefore contained in a disk of radius $C\sqrt h$, giving sublevel area $O(h)$ near each of $\pm e_1,\pm e_3$.

Near $\pm e_2$, set $x=\hat u_1$, $y=\hat u_3$ and introduce
\[
 \xi_-\eqdef
 \sqrt{\Lambda_3-\Lambda_2}\,y-\sqrt{\Lambda_2-\Lambda_1}\,x,
 \qquad
 \xi_+\eqdef
 \sqrt{\Lambda_3-\Lambda_2}\,y+\sqrt{\Lambda_2-\Lambda_1}\,x.
\]
These coordinates factor the middle-level function as
\[
 f-\Lambda_2=\xi_-\xi_+.
\]
The linear coordinate change has nonzero Jacobian, and the surface-area density is bounded above and below on a sufficiently small chart. Since the other factors in $w$ stay bounded away from zero there,
\[
 w\asymp|\xi_-\xi_+|.
\]
Choose a fixed square $[-L,L]^2$, with $L>0$, containing the coordinate image of the chart. Local integrability follows from
\begin{align*}
 \int_{[-L,L]^2}
       |\xi_-\xi_+|^{-2/3}\,d\xi_-\,d\xi_+
 &=
 \left(\int_{-L}^{L}|\xi_-|^{-2/3}\,d\xi_-\right)
 \left(\int_{-L}^{L}|\xi_+|^{-2/3}\,d\xi_+\right)\\
 &<\infty.
\end{align*}

For the sublevel estimate, fix $\xi_->0$ in the first quadrant. The condition $\xi_-\xi_+<h$ restricts the permitted $\xi_+$-interval to length $\min\{L,h/\xi_-\}$. By symmetry and integration in $\xi_-$, for $0<h<L^2$,
\begin{align*}
 |\{|\xi_-\xi_+|<h\}\cap[-L,L]^2|
 &=4\int_0^L\min\{L,h/\xi_-\}\,d\xi_-\\
 &=4\left(
       \int_0^{h/L}L\,d\xi_-
       +\int_{h/L}^L\frac h{\xi_-}\,d\xi_-
       \right)\\
 &=4h\bigl(1+\log(L^2/h)\bigr).
\end{align*}
Since $w\asymp|\xi_-\xi_+|$, applying this calculation with $h$ multiplied by a fixed constant, and using the bounded surface-area density, gives sublevel area $O\bigl( h(1+|\log h|) \bigr)$ near $\pm e_2$ for sufficiently small $h$. The logarithm comes from integrating the width $h/\xi_-$ near the crossing.

On the middle level away from $\pm e_2$, the spherical gradient
\[
 \nabla_{\mathbb S^2}f=2(\Lambda\hat u-f\hat u)
\]
is nonzero. Indeed, its vanishing on this level would imply $\Lambda\hat u=\Lambda_2\hat u$, hence $\hat u=\pm e_2$. After removing fixed open neighborhoods of these two points, the remaining portion of the middle level is compact. Since $\nabla_{\mathbb S^2}f\ne0$ there, near each remaining point we may choose local coordinates $(x,y)$ with $\partial_x f\ne0$ at that point. The map
\[
 (x,y)\longmapsto \bigl(f(x,y)-\Lambda_2,y\bigr)
\]
has nonzero Jacobian determinant $\partial_x f$. The inverse function theorem therefore gives a coordinate neighborhood with coordinates $(f-\Lambda_2,t)$, where $t=y$. These neighborhoods cover the remaining portion of the middle level, and compactness allows us to select a finite subcover.

On each sufficiently small chart, the surface-area density is bounded above and below, the $t$-coordinate ranges over a bounded interval, and
\[
 w\asymp|f-\Lambda_2|.
\]
Integration in the transverse coordinate gives
\[
 \int_{\Lambda_2-L}^{\Lambda_2+L}
       |f-\Lambda_2|^{-2/3}\,df<\infty
\]
for any fixed $L>0$, proving local integrability. Also, $w<h$ is contained in a strip $|f-\Lambda_2|<Ch$ of bounded length in the $t$-direction, giving sublevel area $O(h)$.

These neighborhoods cover the zero set of $w$. On the remaining compact set, $w$ is bounded below by a positive constant. Summing the local integrability estimates gives
\[
 \int_{\mathbb S^2}w(\hat u)^{-2/3}\,dS(\hat u)<\infty.
\]
Together with the initial radial factorization, this proves~(i). The finite cover and the local sublevel estimates prove~(ii) for sufficiently small $h$. For the remaining $h\in(0,1]$, the same estimate follows by increasing the constant and using $\operatorname{area}(\mathbb S^2)=4\pi$.

Finally, on the shell, $w^{-p}\le(c_1h)^{-p}$ and $\{c_1h\le w\le c_2h\}\subset\{w<2c_2h\}$. We apply (ii) for small $h$ and the total area bound for the remaining $h$.
\end{proof}

To differentiate the adapted norm~\eqref{eq:upper-adapted-norm}, write its transverse scale as $h_\delta\eqdef \delta w^{1/3}/r$ and its diagonal factor as $S_\delta\eqdef \operatorname{diag}(1,h_\delta/\beta,\beta)$, so that $A_\delta=S_\delta O^\top$. In the next lemma, $R$ is the regular region of Section~\ref{sec:regular-orbits}, and $\mathcal L^\epsilon$ and $Q^\epsilon$ are the joint projective generator~\eqref{eq:stationary-cartesian-generator} and the Euclidean logarithmic drift~\eqref{eq:cartesian-radial-drift}. Lemma~\ref{beta-inequality} gives $\beta^2\ge cw$.

\begin{lemma}\label{cutoff-removal-lemma}
Let $0<\delta\le1$, $\epsilon=\delta^3$, and
$\Gamma_i\eqdef (\partial_iA_\delta)A_\delta^{-1}$. On $ R $,
\begin{align*}
 \|\Gamma_i\|&\le C(\delta^{-1}w^{-1/3}+r^{-1}w^{-1}
                              +\delta r^{-2}w^{-7/6}),\\
 \|\partial_j\Gamma_i\|&\le C(\delta^{-1}r^{-1}w^{-4/3}+r^{-2}w^{-2}
                              +\delta r^{-3}w^{-13/6}).
\end{align*}
Moreover, on $r w^{2/3}\ge\delta$,
\begin{equation}\label{item:adapted-drift-bound}
 |Q^\epsilon+\mathcal L^\epsilon g_\delta|\le C\delta w^{-2/3},\qquad
 |\nabla_ug_\delta|\le C\delta^{-1}w^{-1/3},\qquad
 \epsilon(\|\Gamma_i\|^2+\|\partial_j\Gamma_i\|)\le C\delta w^{-2/3},
\end{equation}
where $g_\delta$ is the norm defect in~\eqref{eq:upper-adapted-norm} and
$Q^\epsilon+\mathcal L^\epsilon g_\delta$
is the adapted logarithmic radial drift pulled back to projective directions $[v]$.
All constants are independent of $u,\delta$ and the direction.
\end{lemma}
\begin{proof}
The bound comes from estimates on the matrices $\Gamma_i$, together with the cancellation of the fast diagonal drift. Starting from the moving-frame coordinates $z_t=O(u_t)^\top v_t$ of Proposition~\ref{variational-SDE-proposition}, set $y_t\eqdef S_\delta(u_t)z_t=A_\delta(u_t)v_t$. The Stratonovich chain and product rules give
\[
 dy_t=M(u_t)y_t\,dt
 +\sqrt{\epsilon}\sum_i \Gamma_i(u_t)y_t\circ dW_t^i,
\]
where
\begin{align*}
 M
 &=S_\delta S S_\delta^{-1}
 +\bigl((b-\epsilon u)\cdot\nabla S_\delta\bigr)S_\delta^{-1},\\
 \Gamma_i
 &=-S_\delta M_iS_\delta^{-1}
 +(\partial_iS_\delta)S_\delta^{-1}
 =(\partial_iA_\delta)A_\delta^{-1}.
\end{align*}
We now estimate these coefficients.

Recall that the orbit speed is $|b|=r^2\beta$, and use the frame coefficients $a_i,\zeta_i,c_i$ from~\eqref{eq:frame-coefficients}. Since $b(u) = u \times \Lambda u$ is a quadratic nonlinearity, we have $|b|\le Cr^2$, $\|Db\|\le Cr$, $\|\partial_jDb\|\le C$, and $\operatorname{tr}Db=0$. Equations~\eqref{eq:frame-derivatives} and~\eqref{eq:speed-second-derivative} give
\[
 |\partial_i|b||\le Cr,\qquad
 |\partial_ie_\tau|+|\partial_ie_\perp|\le C/(r\beta),\qquad
 |\partial_j\partial_i|b||\le C/\beta.
\]
The product rule gives
\begin{align*}
 \partial_i\beta&=r^{-2}\partial_i|b|-2u_ir^{-4}|b|,\\
 \partial_j\partial_i\beta
 &=r^{-2}\partial_j\partial_i|b|
 -2r^{-4}(u_j\partial_i|b|+u_i\partial_j|b|)
 +(8u_iu_jr^{-6}-2\delta_{ij}r^{-4})|b|.
\end{align*}
Consequently,
\begin{align*}
 |\partial_i\beta|&\le C/r,&
 |\partial_j\partial_i\beta|&\le C/(r^2\beta),\\
 |\partial_ja_i|+|\partial_j\zeta_i|&\le C/(r^2\beta),&
 |\partial_jc_i|&\le C/(r^2\beta^2),\\
 |\partial_i\log\beta|&\le C/(r\beta),&
 |\partial_j\partial_i\log\beta|&\le C/(r^2\beta^2),
\end{align*}
where we have used~\eqref{eq:connection-coefficient-derivative} for the $c_i$ estimate. The derivatives of $f$ are
\begin{align*}
 \partial_if&=2(\Lambda u)_i/r^2-2fu_i/r^2,\\
 \partial_j\partial_if
 &=2\Lambda_i\delta_{ij}/r^2-4(\Lambda u)_iu_j/r^4
 -2(\partial_jf)u_i/r^2-2f\delta_{ij}/r^2+4fu_iu_j/r^4.
\end{align*}
Thus $|\nabla w|\le C/r$, $|\partial_j\partial_iw|\le C/r^2$ on $ R $, since the signed polynomial defining $w$ has bounded first two derivatives on the eigenvalue interval. For the adapted scale, $\log h_\delta=\log\delta+\tfrac13\log w-\log r$ gives
\[
 |\partial_i\log h_\delta|\le C/(rw),\qquad
 |\partial_j\partial_i\log h_\delta|\le C/(r^2w^2).
\]

Using the connection matrix in~\eqref{eq:frame-matrices}, the adapted connection is
\[
 \Gamma_i=\begin{pmatrix}
 0&\beta a_i/h_\delta&\zeta_i/\beta\\
 -h_\delta a_i/\beta&\partial_i\log(h_\delta/\beta)&h_\delta c_i/\beta^2\\
 -\beta \zeta_i&-\beta^2c_i/h_\delta&\partial_i\log\beta
 \end{pmatrix}.
\]
The two entries containing $h_\delta^{-1}$ have cancellations. Since $(u\times b)/r^3=\beta e_\perp$, these entries become
\[
 \Gamma_{i,12}=\delta^{-1}w^{-1/3}\frac{b_i}{r^2},
 \qquad \Gamma_{i,32}=-\delta^{-1}w^{-1/3}\frac{(u\times b)\cdot Db\,e_i}{r^4}.
\]
The functions $b_i/r^2$ and $(u\times b)\cdot Db\,e_i/r^4$ are bounded and their first derivatives are $O(r^{-1})$. Therefore these entries are bounded by $C\delta^{-1}w^{-1/3}$ and their first derivatives by $C\delta^{-1}r^{-1}w^{-4/3}$.

For the other entries we use $|c_i|\le C/(r\beta)$, which follows from~\eqref{eq:frame-coefficients}, the comparison $\beta^{-1}\le Cw^{-1/2}$ of Lemma~\ref{beta-inequality}, and $w\le C$. The entries $\Gamma_{i,13}$, $\Gamma_{i,31}$, $\Gamma_{i,22}$ and $\Gamma_{i,33}$ are then at most $Cr^{-1}w^{-1}$, with first derivatives at most $Cr^{-2}w^{-2}$. The entries $\Gamma_{i,21}$ and $\Gamma_{i,23}$ carry the factor $h_\delta=\delta w^{1/3}/r$, and $\Gamma_{i,23}$, with $\beta^{-2}$, is the larger, so
\[
 |\Gamma_{i,21}|+|\Gamma_{i,23}|\le C\delta r^{-2}w^{-7/6},\qquad
 |\partial_j\Gamma_{i,21}|+|\partial_j\Gamma_{i,23}|\le C\delta r^{-3}w^{-13/6}.
\]
The derivative bound uses $|\partial_jh_\delta|\le C\delta r^{-2}w^{-2/3}$ and the bounds on $\partial_jc_i$ and $\partial_j\beta$ above. Adding the three groups gives the two matrix estimates of the lemma. With the dimensionless scale ratio $n_\delta\eqdef\delta/(rw^{2/3})$, on $n_\delta\le1$, that is, on $rw^{2/3}\ge\delta$, they give
\begin{align*}
 \|\Gamma_i\|&\le C\delta^{-1}w^{-1/3}(1+n_\delta+n_\delta^2w^{1/2}) ,\\
 \epsilon\|\partial_j\Gamma_i\|
 &\le C\delta w^{-2/3}(n_\delta+n_\delta^2+n_\delta^3w^{1/2}).
\end{align*}
Squaring the first bound proves the required quadratic noise estimate.

For the deterministic adapted drift, use Proposition~\ref{variational-SDE-proposition} and $|b|/r=r\beta$. Since $b\cdot\nabla e_\tau=Db\,e_\tau-me_\tau$, the shear coefficient satisfies
\[
 \Xi=e_\tau\cdot Db\,e_\perp+e_\perp\cdot Db\,e_\tau,\qquad |\Xi|\le Cr.
\]
Since $b\cdot\nabla r=0$ and $|b|=r^2\beta$, the diagonal coefficient satisfies $m=b\cdot\nabla\log\beta$. Since $r,w$ are first integrals,
\begin{align*}
 (b\cdot\nabla S_\delta)S_\delta^{-1}
 &=\operatorname{diag}\bigl(0,b\cdot\nabla\log(h_\delta/\beta),
                                      b\cdot\nabla\log\beta\bigr)\\
 &=\operatorname{diag}(0,-m,m).
\end{align*}
For $a>0$ and fixed $\delta$, radial scaling gives
\[
 S_\delta(au)
 =\operatorname{diag}\left(
 1,\,
 a^{-1}\frac{h_\delta(u)}{\beta(u)},\,
 \beta(u)
 \right).
\]
Thus the three diagonal entries are homogeneous in $u$ of degrees $0,-1,0$, respectively. Also, $u\cdot\nabla O=0$. Consequently, the transformed drift matrix is
\begin{align*}
 M&
=S_\delta S S_\delta^{-1}
+\bigl((b-\epsilon u)\cdot\nabla S_\delta\bigr)S_\delta^{-1}\\
&=
\underbrace{
\begin{pmatrix}
-\epsilon&0&0\\
rh_\delta&m-\epsilon&h_\delta\Xi/\beta^2\\
0&0&-m-\epsilon
\end{pmatrix}
}_{\text{conjugated moving-frame drift}}
+
\underbrace{
\begin{pmatrix}
0&0&0\\
0&-m+\epsilon&0\\
0&0&m
\end{pmatrix}
}_{\text{full gauge derivative}}\\
&=
\delta w^{1/3}
\begin{pmatrix}
0&0&0\\
1&0&\Xi/(r\beta^2)\\
0&0&0
\end{pmatrix}
-\epsilon\operatorname{diag}(1,0,1).
\end{align*}
Thus $\|M\|\le C\delta w^{-2/3}$. The joint noise field is $\sqrt\epsilon(e_i,\Gamma_i y)$. Its derivative in its own direction has fiber component $\epsilon(\partial_i\Gamma_i+\Gamma_i^2)y$. Hence the drift of $\log|y|$ in terms of $x=y/|y|$ is
\begin{align*}
 &\langle x,Mx\rangle
 +\frac\epsilon2\sum_i\bigl[
 \langle x,(\partial_i\Gamma_i+\Gamma_i^2)x\rangle
 +|\Gamma_ix|^2-2\langle x,\Gamma_ix\rangle^2\bigr].
\end{align*}
Every term is bounded by $C\delta w^{-2/3}$, by the bounds on $\|M\|$ and on $\epsilon(\|\Gamma_i\|^2+\|\partial_j\Gamma_i\|)$ above. To pull this drift back to projective directions $[v]$, substitute
\[
 x
 =
 \frac{A_\delta(u)s}{|A_\delta(u)s|},
 \qquad |s|=1.
\]
Since $\log|A_\delta v|=\log|v|+g_\delta(u,[v])$, the pullback is $Q^\epsilon+\mathcal L^\epsilon g_\delta$, and
\[
 \partial_ig_\delta
 =\langle x,\Gamma_ix\rangle.
\]
This proves the gradient bound. The estimates include simultaneous approaches to the origin, axes and separatrix within $rw^{2/3}\ge\delta$.
\end{proof}
\begin{proposition}\label{thm:upper-bound}
There is $C<\infty$, depending only on $\Lambda$, such that for
$0<\epsilon\leq1$ every stationary law $\mu$ of $(u_t,[v_t])$ with base
marginal $\gamma$ satisfies
\[
 \left|\int Q^\epsilon\,d\mu\right|\leq C\epsilon^{1/3}.
\]
In particular, $\lambda_1^\epsilon\leq C\epsilon^{1/3}$.
\end{proposition}

\begin{proof}
We estimate the stationary logarithmic drift by localizing the adapted logarithmic norm defect $g_{\delta}$. Use the joint projective generator $\mathcal L^\epsilon$ from~\eqref{eq:stationary-cartesian-generator}. The estimates of Lemmas~\ref{beta-inequality}, \ref{lemma-7.5} and \ref{cutoff-removal-lemma} give
\begin{equation}\label{eq:upper-frame-input}
 \int w^{-2/3}\,d\gamma<\infty,\qquad
 |Q^\epsilon+\mathcal L^\epsilon g_\delta|
 \leq C\delta w^{-2/3},\qquad
 |\nabla_u g_\delta|\leq C\delta^{-1}w^{-1/3}
 \quad\hbox{if }rw^{2/3}\geq\delta.
\end{equation}
The logarithmic norm defect $g_\delta$ cannot be used directly as a stationary test function. We therefore construct a localized logarithmic observable that uses the adapted norm where the gauge estimates apply and reverts to the Euclidean norm near the singular set and in the far Gaussian tail. A smooth $\delta$-dependent cutoff provides the transition between these regions, with the cutoff scales chosen so that the resulting error has integral $o(\delta)$.

For $0<\delta\leq e^{-1}$, choose the inner cutoff scale $a_\delta\eqdef \delta^{3/4}$. This keeps the support inside $rw^{2/3}\geq\delta$ and makes the three cutoff errors, divided by $\delta$ and up to logarithmic factors, tend to zero,
\[
 \delta^{-1}a_\delta^{3/2}=\delta^{1/8},\qquad
 \delta^2a_\delta^{-3/2}=\delta^{7/8},\qquad
 \delta a_\delta^{-1/2}=\delta^{5/8}.
\]
With the profile $\vartheta$ of~\eqref{eq:s71-profile}, the inner cutoff is $\phi_\delta\eqdef \vartheta(rw^{2/3}/a_\delta)$. Choose the outer radius $R_\delta\eqdef \sqrt{2\log(1/\delta)}$ to control the Gaussian tail, and let $\rho_\delta\eqdef 1-\vartheta(r/R_\delta)$ be its radial cutoff. Their product $\zeta_\delta\eqdef \phi_\delta\rho_\delta$ localizes the norm defect to
\[
 G_\delta\eqdef \zeta_\delta g_\delta.
\]
Extend $G_\delta$ by zero across $\{r=0\}\cup\{w=0\}$. This extension is smooth, since every finite point of this set has a neighborhood on which $rw^{2/3}<a_\delta$. Its support is contained in
\[
 \left\{a_\delta\leq r\leq2R_\delta,
 \quad w\geq(a_\delta/(2R_\delta))^{3/2}\right\}.
\]
On this support, the inner cutoff also ensures $rw^{2/3}\ge a_\delta\ge\delta$, so \eqref{eq:upper-frame-input} applies.

The logarithmic observable $\log|v|+G_\delta(u,[v])$ has It\^o drift $Q^\epsilon+\mathcal L^\epsilon G_\delta$. On the regular region, the definition of the norm defect gives
\[
 \log|v|+G_\delta(u,[v])
 =
 (1-\zeta_\delta(u))\log|v|
 +\zeta_\delta(u)\log|A_\delta(u)v|.
\]
Thus the observable agrees with the adapted logarithmic norm where $\zeta_\delta=1$ and with the Euclidean logarithmic norm where $\zeta_\delta=0$. In particular, the adapted norm is used when $rw^{2/3}\ge2a_\delta$ and $r\le R_\delta$, while the Euclidean norm is used when $rw^{2/3}\le a_\delta$ or $r\ge2R_\delta$.

Since $r,w$ are first integrals of $b$, the cutoff has no fast transport derivative. Writing $E_\delta$ for the cutoff error, the product rule gives
\begin{align}
 Q^\epsilon+\mathcal L^\epsilon G_\delta
 &=\zeta_\delta
 (Q^\epsilon+\mathcal L^\epsilon g_\delta)+E_\delta,
 \label{eq:upper-compact-gauge}\\
 E_\delta
 &\eqdef (1-\zeta_\delta)Q^\epsilon
 +g_\delta\mathcal L^\epsilon\zeta_\delta
 +\epsilon\nabla\zeta_\delta\cdot\nabla g_\delta.\nonumber
\end{align}

Since \(G_\delta\) is smooth and compactly supported, stationarity gives $\int\mathcal L^\epsilon G_\delta\,d\mu=0$. Integrating \eqref{eq:upper-compact-gauge} and applying \eqref{eq:upper-frame-input}, we therefore obtain
\[
\begin{aligned}
\left|\int Q^\epsilon\,d\mu\right|
&=\left|\int\zeta_\delta
(Q^\epsilon+\mathcal L^\epsilon g_\delta)\,d\mu
+\int E_\delta\,d\mu\right|\\
&\le C\delta\int w^{-2/3}\,d\gamma
+\int|E_\delta|\,d\mu.
\end{aligned}
\]
The first integral on the right side above is finite by Lemma~\ref{lemma-7.5} \ref{item:integrability}. In the rest of this proof we show that, uniformly over all probability measures $\mu$ on $\mathbb R^3\times\mathbb{RP}^2$ with base marginal $\gamma$,
\begin{equation}\label{bound-error-estimate-order-delta}
    \lim_{\delta \to 0}\frac{1}{\delta}\int|E_\delta|\,d\mu= 0.
\end{equation}
The cutoff removal of Section~\ref{sec:exact-coefficient} uses this estimate again (Lemma~\ref{lem:coefficient-cutoff-residual}).

On $I_\delta\eqdef \{a_\delta\leq rw^{2/3}\leq2a_\delta\}$ and $J_\delta\eqdef \{R_\delta\leq r\leq2R_\delta\}$, respectively,
\begin{align*}
 |\nabla\phi_\delta|&\leq\frac C{rw},&
 |u\cdot\nabla\phi_\delta|&\leq C,&
 |\Delta\phi_\delta|&\leq\frac C{r^2w^2},\\
 |\nabla\rho_\delta|&\leq\frac C{R_\delta},&
 |u\cdot\nabla\rho_\delta|&\leq C,&
 |\Delta\rho_\delta|&\leq\frac C{R_\delta^2}.
\end{align*}
They follow from $|\nabla w|\leq C/r$, $|\Delta w|\leq C/r^2$ (proof of Lemma~\ref{cutoff-removal-lemma}) on each regular component and the homogeneity of $rw^{2/3}$. The radial derivative gives two sharper cross terms,
\[
 |\nabla\phi_\delta\cdot\nabla\rho_\delta|
 \leq CR_\delta^{-2}1_{I_\delta\cap J_\delta},\qquad
 |\nabla\rho_\delta\cdot\nabla g_\delta|
 \leq CR_\delta^{-2}1_{J_\delta}.
\]
Indeed, $(u\cdot\nabla A_\delta)A_\delta^{-1}=\operatorname{diag}(0,-1,0)$, so $|u\cdot\nabla g_\delta|\leq1$. Also $|g_\delta|\leq C(1+|\log\delta|)$ where a derivative of the cutoff is nonzero, by $\beta^2\geq cw$ (Lemma~\ref{beta-inequality}) and the displayed support bounds.

For fixed $r\geq a_\delta$, the angular section of $I_\delta$ is $\{h_r\leq w\leq2^{3/2}h_r\}$, where $h_r\eqdef (a_\delta/r)^{3/2}$ is its lower angular level. Using spherical coordinates and the shell estimate (Lemma~\ref{lemma-7.5}, \ref{item:shell-estimate}) with $p=2$,
\begin{align*}
 \int_{I_\delta}\frac{d\gamma}{r^2w^2}
 &=\frac{1}{\pi^{3/2}}\int_{a_\delta}^{\infty}e^{-r^2}
 \left(\int_{\{h_r\leq w(\hat u)\leq2^{3/2}h_r\}}
 w(\hat u)^{-2}\,dS(\hat u)\right)dr\\
 &\lesssim\int_{a_\delta}^{\infty}e^{-r^2}h_r^{-1}(1+|\log h_r|)\,dr\\
 &\lesssim a_\delta^{-3/2}(1+|\log\delta|)
 \int_{a_\delta}^{\infty}e^{-r^2}r^{3/2}(1+\log(1+r))\,dr \\
 &\lesssim a_\delta^{-3/2}(1+|\log\delta|).
\end{align*}
The same calculation with $p=4/3$ gives the second bound below,
\begin{equation}\label{eq:upper-cutoff-integrals}
 \int_{I_\delta}\frac{d\gamma}{r^2w^2}
 \leq Ca_\delta^{-3/2}(1+|\log\delta|),
 \qquad
 \int_{I_\delta}\frac{d\gamma}{rw^{4/3}}
 \leq Ca_\delta^{-1/2}(1+|\log\delta|).
\end{equation}
The two contributions of the inner cutoff on $I_\delta$ are consequently bounded by
\begin{align}
 \delta^{-1}\epsilon\int |g_\delta|\rho_\delta
 \bigl(|u\cdot\nabla\phi_\delta|+|\Delta\phi_\delta|\bigr)\,d\mu
 &\leq C\delta^2(1+|\log\delta|)
 \left(1+\int_{I_\delta}\frac{d\gamma}{r^2w^2}\right),
 \label{second-term-inner}\\
 \delta^{-1}\epsilon\int
 |\rho_\delta\nabla\phi_\delta\cdot\nabla g_\delta|\,d\mu
 &\leq C\delta\int_{I_\delta}\frac{d\gamma}{rw^{4/3}}.
 \label{cross-gradient-inner}
\end{align}
The sublevel estimate of Lemma~\ref{lemma-7.5} and $|Q^\epsilon|\leq Cr+\epsilon$ control the part outside the cutoff. For every probability $\mu$ with base marginal $\gamma$, these calculations yield the three bounds
\begin{align}
 \delta^{-1}\int(1-\zeta_\delta)|Q^\epsilon|\,d\mu
 &\leq C(\delta^2+\delta^{1/8}(1+|\log\delta|)+\delta(1+|\log\delta|)),\nonumber\\
 \delta^{-1}\int|g_\delta\mathcal L^\epsilon\zeta_\delta|\,d\mu
 &\leq C(\delta^2(1+|\log\delta|)+\delta^{7/8}(1+|\log\delta|)^2),
 \label{eq:upper-three-errors}\\
 \delta^{-1}\epsilon\int|\nabla\zeta_\delta\cdot\nabla g_\delta|\,d\mu
 &\leq C(\delta^{5/8}(1+|\log\delta|)+\delta^2).\nonumber
\end{align}
For the first line, split $\{rw^{2/3}<2a_\delta\}$ at $r=2a_\delta$ and use $\int_{\{rw^{2/3}<2a_\delta\}}r\,d\gamma \leq C(a_\delta^4+a_\delta^{3/2}(1+|\log\delta|))$. The outer tail uses $e^{-R_\delta^2}=\delta^2$. The second and third lines use \eqref{eq:upper-cutoff-integrals}, and the outer and overlap terms are bounded by the radial cross terms above. Summing the three bounds proves~\eqref{bound-error-estimate-order-delta}, uniformly in the projective conditional law.

For $0<\epsilon\le e^{-3}$, equations \eqref{eq:upper-frame-input}--\eqref{eq:upper-three-errors} therefore imply
\begin{equation}\label{eq:global-upper-bound}
 \left|\int Q^\epsilon\,d\mu\right|
 \leq C\delta\int w^{-2/3}\,d\gamma+o(\delta)
 \leq C\epsilon^{1/3}.
\end{equation}
For $e^{-3}\leq\epsilon\leq1$, the same bound follows after increasing $C$, from $\int|Q^\epsilon|\,d\mu\leq C\int r\,d\gamma+1$ and $\epsilon^{1/3}\geq e^{-1}$. Applied to the stationary law $\mu^\epsilon$ of Proposition~\ref{thm:stationary-family}, which satisfies~\eqref{eq:stationary-top-FK}, it gives $\lambda_1^\epsilon\le C\epsilon^{1/3}$.
\end{proof}

\subsection{Local averaging}
\label{subsec:regular-FK-limit}\label{sec:s71-compact-regular}
\begin{figure}[!hbp]
\centering
\includegraphics[width=\textwidth]{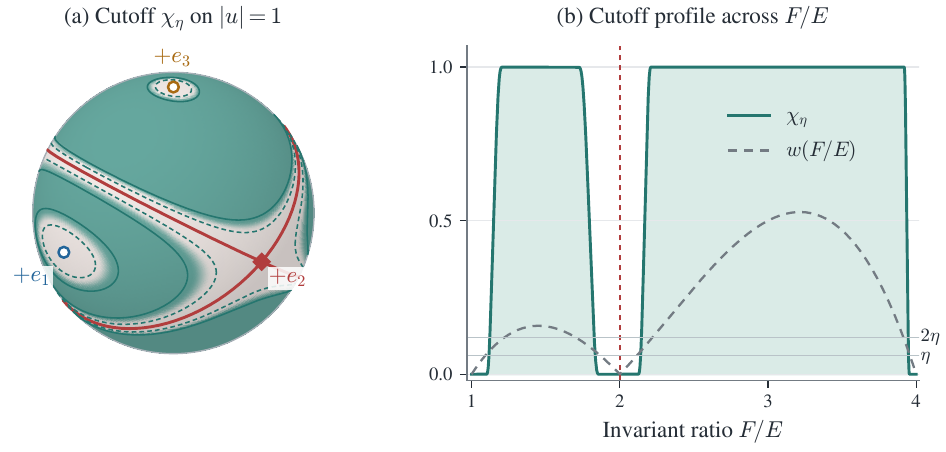}
\caption{The regular cutoff $\chi_\eta$ on $|u|=1$. It vanishes near the coordinate axes and the red separatrices, transitions between the dashed ($w=\eta$) and solid ($w=2\eta$) contours, and equals one in the interior teal region. Panel (b) shows its profile across $F/E$.}
\label{fig:regular-cutoff}
\end{figure}

We now construct the smooth orbit-invariant cutoffs $\chi_\eta$ on compact regular subsets of $R$ and transfer the localized Furstenberg--Khasminskii integral from the Euclidean logarithmic drift $Q^\epsilon$ to the leading PW observable $Q_1$. To compare $Q^\epsilon$ with the rescaled logarithmic drift $Q_\delta$ uniformly, the support of $\chi_\eta$ must stay away from the coordinate axes, the separatrices, and spatial infinity. Recall the regular region $R$ of~\eqref{eq:s71-regular-region}, its complement~\eqref{eq:s71-bad-set}, and the angular weight $w$ of~\eqref{Distance function}. The compact regular sets
\begin{equation}\label{eq:s71-regular-compacts}
  K_\eta\eqdef \{u\in R \mid \eta\le|u|\le2/\eta,
                                      \ w(u)\ge\eta\}
\end{equation}
are closed subsets of annuli and satisfy
\begin{equation}\label{eq:s71-exhaustion}
  K_\eta\Subset R ,\qquad
  K_\eta\subset K_{\eta'}\ (0<\eta'<\eta),\qquad
 \bigcup_{\eta>0} K_\eta= R .
\end{equation}
For the fixed-$\eta$ product cutoff, we use the profile $\vartheta$ of~\eqref{eq:s71-profile} in
\begin{equation}\label{eq:s71-cutoff}
 \chi_\eta(u)\eqdef \vartheta(|u|/\eta)\vartheta(w(u)/\eta)
                    [1-\vartheta(\eta|u|)]\quad(u\in R ),
 \qquad \chi_\eta(u)\eqdef 0\quad(u\notin R ).
\end{equation}
It has the properties
\begin{equation}\label{eq:s71-cutoff-support}
 0\le\chi_\eta\le1,\quad\operatorname{supp}\chi_\eta\subset K_\eta,
 \quad\chi_\eta=1\text{ on } K_{2\eta},
\end{equation}
\begin{equation}\label{eq:s71-cutoff-limit}
 \chi_\eta\uparrow1\text{ on } R \quad\text{as }\eta\downarrow0.
\end{equation}
To express the cutoff through the conserved invariants, write
\begin{equation}
\label{cutoff-in-conserved-quantities}
    \chi_\eta(E,F)=\vartheta\left(\sqrt{2E}/\eta\right)\vartheta\left(w(E,F)/\eta\right)
                        \left[1-\vartheta(\eta\sqrt{2E})\right],
\end{equation}
as illustrated on $|u|=1$ in Figure~\ref{fig:regular-cutoff}.

The two cutoffs play different roles. The cutoff $\zeta_\delta$ in the proof of Proposition~\ref{thm:upper-bound} switches smoothly between logarithmic norms while retaining a global growth observable, whereas $\chi_\eta$ localizes the growth integrand $Q^\epsilon$ by restricting its support to a compact regular set at a positive distance from the singular set. We keep $\eta$ fixed while carrying out the local PW analysis as $\delta \rightarrow 0$.

\begin{lemma}
\label{lem:s71-cutoff-invariance}
For every $\eta>0$, the zero extension~\eqref{eq:s71-cutoff} belongs to $C_c^\infty(\R^3)$ and
\begin{equation}\label{eq:s71-fast-annihilation}
 b\cdot\nabla\chi_\eta=0,\qquad
 \chi_\eta(\varphi_tu)=\chi_\eta(u)\quad(t\in\R).
\end{equation}
\end{lemma}
\begin{proof}
Fix $\eta>0$. On the regular set $R$, all factors defining $\chi_\eta$ are smooth. Near the origin, the first factor vanishes because $\vartheta(|u|/\eta)=0$ for $|u|\le\eta$. At every nonzero point $u_0\notin R$, we have $w(u_0)=0$. By continuity, $w(u)<\eta$ in a neighborhood of $u_0$, so the second factor vanishes there. Thus the zero extension is smooth on $\mathbb R^3$. Moreover, the last factor vanishes for $|u|\ge 2/\eta$, which gives compact support.

For $u \in R$, using~\eqref{cutoff-in-conserved-quantities} and recalling that $\nabla E(u)=u$ and $\nabla F(u)=\Lambda u$, the chain rule gives
\begin{align*}
 b\cdot\nabla_u\chi_\eta
 &=b \cdot \left[(\partial_E\chi_\eta)\,\nabla_u E
+
(\partial_F\chi_\eta)\,\nabla_u F \right]
 =(\partial_E\chi_\eta)\,u\cdot b
  +(\partial_F\chi_\eta)\,\Lambda u\cdot b=0,
\end{align*}
where the partial derivatives are evaluated at $(E(u),F(u))$. Both scalar products vanish because $b(u)=u\times\Lambda u$ is perpendicular to both $u$ and $\Lambda u$. Outside $R$, the cutoff is locally zero, so~\eqref{eq:s71-fast-annihilation} holds there as well.

Energy conservation keeps each deterministic trajectory on a compact sphere and hence gives a global flow. Along $u_t=\varphi_t(u)$,
\[
 \frac{d}{dt}\chi_\eta(u_t)
 =\nabla_u\chi_\eta(u_t)\cdot b(u_t)=0,
\]
which proves invariance.
\end{proof}
We use the same symbol for the cutoff on the label space,
\begin{equation}\label{eq:s71-orbit-cutoff}
 \chi_\eta(u)=\chi_\eta(q(u)),\qquad q=(E,F,\pm).
\end{equation}

Recall that $Q_\delta$ denotes the It\^o drift of $\log|y_t|$, where $y_t=H_\delta(u_t)v_t$ from~\eqref{eq:pw-scaling}. In Lemmas~\ref{thm:cartesian-pw-comparison} and~\ref{thm:pw-effective-observable}, $\mu^\epsilon$ may be any stationary law of $(u_t,[v_t])$, with $\nu^\epsilon$ denoting its PW image from the setup of Proposition~\ref{thm:stationary-family}, and $Q^\epsilon$ is the logarithmic drift~\eqref{eq:cartesian-radial-drift}.

Every such stationary law gives zero mass to the singular set, $\mu^\epsilon((\R^3\setminus R)\times\mathbb{RP}^2)=0$. Indeed, the occupation-time identity \cite[Section 5, p. 71 and Proposition 5.10]{Fehrman_2020} gives $\int_0^t1_{\{X_s=0\}}d\langle X\rangle_s=0$ for a continuous semimartingale $X$, and each base coordinate has quadratic variation $\epsilon\,dt$. For the critical-level function $F-\Lambda_iE$,
\[
 d\langle (F-\Lambda_iE)(u)\rangle_t
 =\epsilon|(\Lambda-\Lambda_iI)u_t|^2\,dt.
\]
Its zero level has zero occupation time where the gradient is nonzero, by restricting to squared gradient at least $1/n$. Its zero-gradient set is the $i$th axis and is contained in a coordinate zero set. Stationarity and expectation now give the claim.

\begin{lemma}\label{thm:cartesian-pw-comparison}
For $0<\epsilon\le1$, let $\delta=\epsilon^{1/3}$. For every fixed product
cutoff~\eqref{eq:s71-cutoff},
\[
 \left|\delta^{-1}\int\chi_\eta Q^\epsilon\,d\mu^\epsilon
       -\delta^{-1}\int\chi_\eta Q_\delta\,d\nu^\epsilon\right|
 \le C_\eta(\delta^2|\log\delta|+\delta),
\]
where $C_\eta$ is independent of $\epsilon$ and the stationary law.
\end{lemma}
\begin{proof}
Consider the norm defect
\begin{equation}\label{norm-defect}
    g(u,[v]) \eqdef
    \log|H_\delta(u) v|-\log|v|.
\end{equation}
The PW map $\Psi_\delta$ of Section~\ref{Stationary Measure for the Projective Process} is a smooth diffeomorphism of $R\times\mathbb{RP}^2$ for every $\delta>0$. By It\^o's formula, the Euclidean and PW logarithmic drifts $Q^{\epsilon}$ and $Q_{\delta}$ differ by the generator applied to the norm defect,
\begin{equation}\label{norm-defect-identity}
    \mathcal{L}^\epsilon g(u,[v])
    =
    Q_\delta\bigl(\Psi_\delta(u,[v])\bigr)
    -Q^\epsilon(u,[v]).
\end{equation}
The zero extension of $\chi_\eta g$ is a smooth compactly supported test function on $\R^3\times\mathbb{RP}^2$, so for fixed $\delta>0$ both its generator and its stochastic integrand are bounded, which justifies stationary It\^o expectations. Stationarity therefore gives $\int \mathcal{L}^{\epsilon} \left( \chi_{\eta} g\right) d\mu^{\epsilon} = 0$, and the product rule gives
\begin{equation} \label{generator-norm-defect-with-chi}
    \begin{aligned}
        \int\chi_\eta\mathcal L^\epsilon g\,d\mu^\epsilon
 &=-\int\left(g\mathcal L^\epsilon\chi_\eta
       +\epsilon\nabla\chi_\eta\cdot\nabla_ug\right)d\mu^\epsilon,\\
 \mathcal L^\epsilon\chi_\eta
 &=\epsilon(-u\cdot\nabla\chi_\eta+\tfrac12\Delta\chi_\eta),
    \end{aligned}
\end{equation}
where the second line uses $b \cdot \nabla \chi_{\eta} = 0$ from Lemma~\ref{lem:s71-cutoff-invariance}. Since $\nu^{\epsilon} = \left( \Psi_{\delta} \right)_{\#} \mu^{\epsilon}$ and $\chi_\eta\circ\Psi_\delta=\chi_\eta$, because $\Psi_{\delta}$ leaves $u$ unchanged,
\begin{equation*}
    \int \chi_{\eta} (u) Q_\delta\bigl(\Psi_\delta(u,[v])\bigr) d \mu^{\epsilon} = \int \chi_{\eta} (u) Q_{\delta} (u, [v]) d \left( \left( \Psi_{\delta} \right)_{\#} \mu^{\epsilon} \right) = \int \chi_{\eta} (u) Q_{\delta} (u, [v]) d \nu^{\epsilon}.
\end{equation*}
Multiplying~\eqref{norm-defect-identity} by $\chi_\eta$, integrating against $\mu^\epsilon$ and dividing by $\delta$ therefore gives
\begin{equation}
    \left| \delta^{-1}\int\chi_\eta Q^\epsilon\,d\mu^\epsilon
       -\delta^{-1}\int\chi_\eta Q_\delta\,d\nu^\epsilon \right| = \left| \delta^{-1} \int\chi_\eta\mathcal L^\epsilon g\,d\mu^\epsilon  \right|.
       \label{pushforward-with-delta-dividing}
\end{equation}
The singular values of $T_\delta$ lie between $\delta$ and $1$, while $H$ is smooth and invertible with bounded derivatives on $K_\eta$ for every fixed $\eta>0$. Consequently, on each $K_\eta \times \mathbb{RP}^2$,
\begin{equation}
    \|g\|_{\infty} \le C_\eta+|\log\delta|,\qquad
 \|\partial_{u_{k}}g\|_{\infty}
 \le \left\| \frac{|T_\delta(\partial_{u_{k}}H)v|}{|T_\delta H v|} \right\|_{\infty}
 \le C_\eta\delta^{-1},\qquad
 \|\mathcal L^\epsilon\chi_\eta\|_{\infty} \le C_\eta\epsilon.
 \label{inequalities-after-(7.25)}
\end{equation}
Combining~\eqref{generator-norm-defect-with-chi}, \eqref{pushforward-with-delta-dividing} and~\eqref{inequalities-after-(7.25)} with $\epsilon = \delta^3$ gives
\begin{align*}
    \left| \delta^{-1}\int\chi_\eta Q^\epsilon\,d\mu^\epsilon
       -\delta^{-1}\int\chi_\eta Q_\delta\,d\nu^\epsilon \right|
       & \leq
       \delta^{-1} \left| \int\left(g\mathcal L^\epsilon\chi_\eta
       +\epsilon\nabla\chi_\eta\cdot\nabla_ug\right)d\mu^\epsilon \right|\\
       &\leq \delta^{-1} C_{\eta} \left( \delta^3 (1+|\log\delta|) + \delta^2 \right)\\
       &\leq C_{\eta} \left( \delta^2 |\log\delta| + \delta \right),
\end{align*}
which is the claimed estimate.
\end{proof}

Because the frequency--phase coordinates already eliminate the order-one fiber stretch, the rescaled logarithmic drift $Q_\delta$ compares directly with the order-one effective observable $Q_1$ from~\eqref{eq:pw-leading-radial-drift}, with no periodic corrector needed.

\begin{lemma}\label{thm:pw-effective-observable}
For $0<\epsilon\le1$ and the product cutoff~\eqref{eq:s71-cutoff},
\[
 \left|\delta^{-1}\int\chi_\eta Q_\delta\,d\nu^\epsilon
       -\int\chi_\eta Q_1\,d\nu^\epsilon\right|
 \le C_\eta\delta,
\]
where $Q_1$ is defined in~\eqref{eq:pw-leading-radial-drift}. For fixed $\eta$, the constant $C_\eta$ is uniform in $\epsilon$ and the stationary law.
\end{lemma}
\begin{proof}
Write the Stratonovich noise matrices in~\eqref{eq:pw-rescaled-SDE} as $K_k^\delta\eqdef \delta^{1/2}N_k+\delta^{3/2}V_k+\delta^{5/2}U_k$. Converting~\eqref{eq:pw-rescaled-SDE} to It\^o form adds the drift matrix $\frac12\sum_k\bigl(\delta^{3/2}\partial_kK_k^\delta+(K_k^\delta)^2\bigr)$, which is $O(\delta^2)$ on $K_\eta$ because $N_k^2=0$. Hence the It\^o drift matrix of $y_t$ is $\delta E_{21}+O(\delta^2)$ and its It\^o diffusion matrices are $\delta^{1/2}N_k+O(\delta^{3/2})$ uniformly on $K_\eta$. Applying It\^o's formula to $\log|y_t|$ therefore gives
\[
 Q_\delta(u,[s])=\delta Q_1(u,[s])+\xi_\delta(u,[s]),
 \qquad \|\xi_\delta\|_{L^\infty(K_\eta\times\mathbb{RP}^2)}\le C_\eta\delta^2.
\]
Integrating against $\delta^{-1}\chi_\eta\,d\nu^\epsilon$ yields the claimed estimate.
\end{proof}

\subsection{Exclusion of the neutral line}\label{sec:neutral-exclusion}
By Lemma~\ref{thm:transported-disintegration}, every small-noise limit $\nu^0$ of the PW laws $\nu^\epsilon$ disintegrates into orbitwise stationary laws $\nu_q$ of the frozen generator $\overline{\mathcal L}_{1,q}$, which still allows competing mass on the zero-growth neutral line $[e_3]$. To rule out this concentration, we retain the sub-leading transverse noise~\eqref{eq:neutral-plane-noise} in an affine chart around $[e_3]$. We show that $D^2\omega$ has rank two on $\ker d\omega$ at a point of every regular orbit (Lemmas~\ref{lem:frequency-hessian} and~\ref{lem:neutral-covariance}), which yields an independent additive noise driver at the inner scale $\delta$ and, via Proposition~\ref{thm:affine-no-stationary}, eliminates concentration near $[e_3]$ (Lemma~\ref{lem:neutral-core}). A corrected logarithmic identity then excludes $[e_3]$ from every limiting law and identifies the orbitwise stationary growth as $\lambda(q)$ (Proposition~\ref{thm:neutral-all}).

Throughout this subsection, $\mu^\epsilon$ is any stationary law of $(u_t,[v_t])$ for~\eqref{eq:baseSDE}--\eqref{eq:tangent}, with $\epsilon=\delta^3$ and base marginal $\gamma$, and $\nu^\epsilon=(\Psi_\delta)_\#\mu^\epsilon$ is its PW image from Proposition~\ref{thm:stationary-family}. In the coordinates $y=H_\delta(u)v$ from~\eqref{eq:pw-scaling}, the neutral line of the frozen equation~\eqref{leading-averaged-SDE} is the axis $L=\operatorname{span}\{e_3\}$ of Section~\ref{sec:averaging}. On the affine chart $\{y_3\ne0\}$ around $[e_3]$, set
\begin{equation}\label{eq:neutral-chart}
 x_1\eqdef \frac{y_1}{y_3}=\frac{\nabla\omega\cdot v}{\nabla f\cdot v},\qquad
 x_2\eqdef \frac{y_2}{y_3}=\delta\frac{\nabla\theta\cdot v}{\nabla f\cdot v}.
\end{equation}
By Proposition~\ref{prop:frequency-coframe}, the undamped deterministic flow satisfies $\dot x_1=0$ and $\dot x_2=\delta x_1$. We use the projective distance
\begin{equation}\label{eq:neutral-projective-distance}
 \operatorname{dist}([v],[v'])\eqdef
 \left(1-\frac{(v\cdot v')^2}{|v|^2|v'|^2}\right)^{1/2}.
\end{equation}
In the chart~\eqref{eq:neutral-chart}, a projective point $[s]=[x_1:x_2:1]$ satisfies
\[
 \operatorname{dist}([s],[e_3])=\frac{|(x_1,x_2)|}{\sqrt{1+x_1^2+x_2^2}},
\]
which is comparable to $|(x_1,x_2)|$ on bounded sets of $(x_1,x_2)$.

To isolate the multiplicative and additive transverse noise in the chart~\eqref{eq:neutral-chart}, we collect two entries of the connection matrices $B_k=(\partial_kH)H^{-1}$, computed in~\eqref{eq:pw-connection-blocks} and~\eqref{eq:neutral-transverse-entry}, into the smooth vector fields $K=(K_1,K_2,K_3)$ and $J=(J_1,J_2,J_3)$ on $R$,
\begin{equation}\label{eq:coefficient-inner-match}
 K_k\eqdef (B_k)_{12}=\frac{1}{\omega}(D^2\omega\,b)_k,\qquad
 J_k\eqdef (B_k)_{13}=(D^2\omega\,n)_k,
\end{equation}
so that $\langle|K|^2\rangle_q=\sigma(q)^2$ by~\eqref{eq:intro-amplitude}, where $\langle\cdot\rangle_q$ is the orbit average~\eqref{eq:fast-average-corrector}. Define their orbit-averaged Gram matrix by
\[
 G_q\eqdef
 \begin{pmatrix}
  \sigma(q)^2 & \langle K\cdot J\rangle_q \\
  \langle K\cdot J\rangle_q & \langle|J|^2\rangle_q
 \end{pmatrix}.
\]

The following calculation gives a point of each regular orbit at which the orbital frequency has two independent transverse derivatives.

\begin{lemma}\label{lem:frequency-hessian}
For every regular orbit, with frequency $\omega(u)=2\pi/T(q(u))$, there is a point $u_*$ on the orbit such that
\[
 \operatorname{rank}D^2\omega(u_*)=2,\qquad
 \ker D^2\omega(u_*)=\R u_*.
\]
\end{lemma}
\begin{proof}
Recall from Section~\ref{sec:regular-orbits} the complete elliptic integral $K(\kappa)=\int_0^{\pi/2}(1-\kappa\sin^2\psi)^{-1/2}\,d\psi$ and $\Omega(\kappa)=\pi/(2K(\kappa))$ for $0<\kappa<1$. Differentiating under the integral gives
\begin{align*}
 K'(\kappa)&=\frac12\int_0^{\pi/2}\frac{\sin^2\psi}{(1-\kappa\sin^2\psi)^{3/2}}\,d\psi>0,\\
 K''(\kappa)&=\frac34\int_0^{\pi/2}\frac{\sin^4\psi}{(1-\kappa\sin^2\psi)^{5/2}}\,d\psi>0.
\end{align*}
Combining the integrals for $K$ and $K'$ yields
\[
 K(\kappa)-2(1-\kappa)K'(\kappa)=\int_0^{\pi/2}\frac{\cos^2\psi}{(1-\kappa\sin^2\psi)^{3/2}}\,d\psi>0,
\]
and Cauchy--Schwarz gives $3(K'(\kappa))^2\le K(\kappa)K''(\kappa)$. Since $\Omega'=-\pi K'/(2K^2)$ and $\Omega''=\pi(2(K')^2-KK'')/(2K^3)$, it follows that
\begin{equation}\label{eq:neutral-elliptic-signs}
 \Omega'<0,\qquad \Omega''<0,\qquad
 \Omega+2(1-\kappa)\Omega'>0,\qquad \Omega'+2\kappa \Omega''<0
\end{equation}
on $(0,1)$.

Recall $a=2(F-\Lambda_1E)$ and $c=2(\Lambda_3E-F)$. For $F<\Lambda_2E$, \eqref{eq:explicit-period-frequency} gives $\omega=\sqrt{d_3c}\,\Omega(\kappa)$ with $\kappa=d_1a/(d_3c)$. Viewing $\omega$ as a function of $(a,c)$ gives
\[
 \omega_c=\frac{\sqrt{d_3}}{\sqrt c}(\Omega/2-\kappa \Omega'),\qquad
 \omega_a=\frac{d_1}{\sqrt{d_3c}}\Omega',\qquad
 \omega_{aa}=\frac{d_1^2}{d_3^{3/2}c^{3/2}}\Omega''.
\]
At the section point $u_*\eqdef (\pm\sqrt{c/(-d_2)},0,\sqrt{a/(-d_2)})$ on the orbit ($\phi=0$ in~\eqref{eq:regular-orbit-parametrization}), the entries $\omega_{ij}$ of $D^2\omega(u_*)$ satisfy $\omega_{12}=\omega_{23}=0$ by evenness in $u_2$, while
\begin{align*}
 \omega_{22}
 &=2d_1\omega_c+2d_3\omega_a
  =\frac{d_1\sqrt{d_3}}{\sqrt c}\bigl[\Omega+2(1-\kappa)\Omega'\bigr]>0,\\
 \omega_{33}
 &=2(-d_2)\omega_a+4d_2^2u_3^2\omega_{aa}
  =\frac{2(-d_2)d_1}{\sqrt{d_3c}}\bigl[\Omega'+2\kappa \Omega''\bigr]<0.
\end{align*}
Thus the $(2,3)$ principal minor of $D^2\omega(u_*)$ is negative. Because $D^2\omega(u)u=0$ by degree-one homogeneity of $\omega$, the Hessian $D^2\omega(u_*)$ has rank two and kernel $\R u_*$.

For $F>\Lambda_2E$, \eqref{eq:explicit-period-frequency} gives $\omega=\sqrt{d_1a}\,\Omega(\kappa)$ with $\kappa=d_3c/(d_1a)$. Exchanging $(d_3,c)$ and $(d_1,a)$ at the section point $u_*\eqdef (\sqrt{c/(-d_2)},0,\pm\sqrt{a/(-d_2)})$ yields
\[
 \omega_{22}=\frac{d_3\sqrt{d_1}}{\sqrt a}\bigl[\Omega+2(1-\kappa)\Omega'\bigr]>0,\qquad
 \omega_{11}=\frac{2(-d_2)d_3}{\sqrt{d_1a}}\bigl[\Omega'+2\kappa \Omega''\bigr]<0,\qquad
 \omega_{12}=0,
\]
again giving rank two and kernel $\R u_*$.
\end{proof}

\begin{lemma}\label{lem:neutral-covariance}
For every regular label $q\in q(R)$, the Gram matrix $G_q$ is positive definite. In particular,
\[
 \sigma(q)^2>0,\qquad
 \alpha(q)^2\eqdef (G_q)_{22}-\frac{(G_q)_{12}^2}{\sigma(q)^2}>0.
\]
These functions are smooth and bounded below by positive constants on every compact regular label set.
\end{lemma}
\begin{proof}
By Lemma~\ref{lem:frequency-hessian}, choose a section point $u_*$ on the orbit $q$ at which $D^2\omega(u_*)$ has rank two and kernel $\R u_*$. Degree-one homogeneity gives $d\omega(u_*)u_*=\omega(u_*)>0$, so $\R u_*\cap\ker d\omega(u_*)=\{0\}$. The independent vectors $b(u_*)$ and $n(u_*)$ lie in $\ker d\omega(u_*)$, so $K(u_*)=\omega^{-1}D^2\omega(u_*)b(u_*)$ and $J(u_*)=D^2\omega(u_*)n(u_*)$ are linearly independent. For every nonzero $(v_1,v_2)\in\R^2$, continuity along the orbit therefore gives
\[
 (v_1,v_2)G_q(v_1,v_2)^\top=\langle|v_1K+v_2J|^2\rangle_q>0.
\]
Smooth periodic dependence yields smoothness of the Gram entries, and compactness gives positive lower bounds on $\sigma(q)^2$ and $\alpha(q)^2=\det G_q/\sigma(q)^2$.
\end{proof}

\subsubsection{The inner scale}

We now compute the exact joint generator in the affine chart~\eqref{eq:neutral-chart} and on the magnified inner scale
\[
 (U,V)\eqdef \delta^{-1}(x_2,x_1).
\]
On the slice $y_3=1$, \eqref{eq:coframe-inverse} gives the representative
\begin{equation}\label{eq:neutral-representative}
 v=H_\delta(u)^{-1}(x_1,x_2,1)^\top=\omega(u)^{-1}x_1u+\delta^{-1}\omega(u)^{-1}x_2b(u)+n(u).
\end{equation}
From~\eqref{eq:pw-connection} and~\eqref{eq:pw-rescaled-SDE}, in rescaled time $\tau=\delta t$ the Stratonovich noise fields $D_k$ satisfy $D_k y_i=\delta(T_\delta B_kT_\delta^{-1}y)_i$. Differentiating $x_1=y_1/y_3$ and $x_2=y_2/y_3$ at $y=(x_1,x_2,1)^\top$ gives the exact outer noise fields in time $\tau=\delta t$,
\begin{equation}\label{eq:neutral-exact-fields}
\begin{aligned}
 D_k&=\delta\partial_{u_k}+(D_kx_1)\partial_{x_1}+(D_kx_2)\partial_{x_2},\\
 D_kx_1&=K_kx_2+\delta J_k-(B_k)_{32}x_1x_2+\delta x_1\bigl((B_k)_{11}-(B_k)_{33}\bigr)-\delta x_1^2(B_k)_{31},\\
 D_kx_2&=-(B_k)_{32}x_2^2+\delta x_2\bigl((B_k)_{22}-(B_k)_{33}-x_1(B_k)_{31}\bigr)
       +\delta^2\bigl((B_k)_{23}+x_1(B_k)_{21}\bigr).
\end{aligned}
\end{equation}
Likewise, the drift $(\delta E_{21}-\delta^3E_{11})y$ in~\eqref{eq:pw-rescaled-SDE} and the base drift $b-\delta^3u$ give the exact Stratonovich drift in time $\tau=\delta t$,
\begin{equation}\label{eq:neutral-exact-drift}
 \delta^{-1}b\cdot\nabla_u+x_1\partial_{x_2}-\delta^2u\cdot\nabla_u-\delta^2x_1\partial_{x_1}.
\end{equation}
Substituting $x_1=\delta V$ and $x_2=\delta U$ into~\eqref{eq:neutral-exact-fields}--\eqref{eq:neutral-exact-drift} gives the rescaled joint generator on the inner chart,
\begin{equation}\label{eq:neutral-inner-generator}
 \delta^{-1}\mathcal L_\delta
 =\delta^{-1}b\cdot\nabla_u+V\partial_U
  +\frac12\bigl|K(u)U+J(u)\bigr|^2\partial_{VV}
  +\delta\mathcal R_1+\delta^2\mathcal R_{2,\delta}.
\end{equation}
Here $\delta\mathcal R_1+\delta^2\mathcal R_{2,\delta}$ collects the remaining terms of the substitution. On every compact regular base set times a bounded $(U,V)$ set, its coefficients and every fixed number of their derivatives are $O(\delta)$. The leading noise field is $(K_kU+J_k)\partial_V$, whose coefficient does not depend on $V$, so its square contributes no first-order term.

\begin{lemma}\label{lem:neutral-core}
For every compact $C\Subset q(R)$ and every $M<\infty$,
\[
 \lim_{\delta\downarrow0}\nu^\epsilon\bigl\{q(u)\in C \mid |U|+|V|\le M\bigr\}=0.
\]
\end{lemma}
\begin{proof}
We show that every vague limit of $\nu^\epsilon$ in the inner coordinates $(u,U,V)$ disintegrates over orbits into invariant measures of an orbit-averaged inner generator, which has no invariant probability. In terms of the averaged Gram matrix $G_q$, this generator is
\[
 \mathcal I_q\eqdef V\partial_U
 +\frac12\bigl(\sigma(q)^2U^2+2(G_q)_{12}U+(G_q)_{22}\bigr)\partial_{VV}.
\]
By Lemma~\ref{lem:neutral-covariance}, $\alpha(q)>0$, so $\mathcal I_q$ is the generator of
\[
 dU=V\,d\tau,\qquad
 dV=\sigma(q)\left(U+\frac{(G_q)_{12}}{\sigma(q)^2}\right)dB_\tau^1+\alpha(q)\,dB_\tau^2
\]
for independent Brownian motions $B^1,B^2$. Replacing $U$ by $U+(G_q)_{12}/\sigma(q)^2$ gives $dU=V\,d\tau$, $dV=\sigma(q)U\,dB_\tau^1+\alpha(q)\,dB_\tau^2$, which has no invariant probability by Proposition~\ref{thm:affine-no-stationary}.

In this proof, we also write $\nu^\epsilon$ for the image of its restriction to the chart in $(u,U,V)$ coordinates. Its total mass is at most one. A compact exhaustion and diagonal extraction on countable dense families of continuous compactly supported test functions yield a vaguely convergent subsequence $\nu^\epsilon\to\nu$, where $\nu$ is a finite Radon measure on $R\times\R^2$ whose base marginal is dominated by $\gamma$.

For $\phi\in C_c^\infty(R\times\R^2)$, the chart pullback extends smoothly by zero across $\{y_3=0\}$ because approaching $\{y_3=0\}$ makes at least one inner ratio unbounded. Stationarity and~\eqref{eq:neutral-inner-generator} give
\[
 0=\int\left[\delta^{-1}b\cdot\nabla_u\phi+V\partial_U\phi
   +\frac12|KU+J|^2\partial_{VV}\phi
   +(\delta\mathcal R_1+\delta^2\mathcal R_{2,\delta})\phi\right]d\nu^\epsilon.
\]
Multiplying by $\delta$ and passing to the limit yields $\int(b\cdot\nabla_u\phi)\,d\nu=0$. Differentiating $\int\phi(\varphi_tu,U,V)\,d\nu$ shows invariance under the base Euler flow, since on bounded time intervals the supports remain inside one compact regular family.

Disintegration under $(u,U,V)\mapsto(q,U,V)$ via~\cite[Theorems 1 and 2(iii)]{ChangPollard_1997}, together with uniqueness of the flow-invariant probability $m_q$ on each regular orbit, gives
\begin{equation}\label{eq:neutral-inner-disintegration}
 \nu(du,dU,dV)=m_q(du)\,\zeta(dq)\,\eta_q(dU,dV),
 \qquad \zeta\le\pi,
\end{equation}
with probability measures $\eta_q$ for $\zeta$-almost every $q$. Testing against products $a(q)\phi(U,V)$ with $a,\phi$ smooth and compactly supported annihilates $b\cdot\nabla_u$, so passing to the limit gives
\[
 \int a(q)\left[\int\mathcal I_q\phi\,d\eta_q\right]\zeta(dq)=0.
\]
Varying $a$ and $\phi$ over countable $C^2$-dense families yields
\begin{equation}\label{eq:neutral-inner-invariance}
 \int\mathcal I_q\phi\,d\eta_q=0
 \qquad\text{for all }\phi\in C_c^\infty(\R^2)
\end{equation}
outside one $\zeta$-null set.

We promote~\eqref{eq:neutral-inner-invariance} to semigroup stationarity without imposing moments on $\eta_q$. After the shift above, write the transition as $Z_t\eqdef M_tz+\xi_t$ with linear part $M_t$, translation $\xi_t$, and generator $\mathcal I_q$. It\^o's formula for even powers and Gr\"onwall's inequality give, for every finite $T$ and $p$,
\[
 \sup_{t\le T}\mathbb E\bigl(\|M_t\|^p+\|M_t^{-1}\|^p+|\xi_t|^p\bigr)<\infty,
\]
using $\det M_t=1$ and the two-dimensional adjugate for $M_t^{-1}$. If $g\in C_c^\infty(\R^2)$ is supported in $\{|z|\le c_g\}$, then $|M_tz+\xi_t|\le c_g$ implies $|z|\le\|M_t^{-1}\|(c_g+|\xi_t|)$. Differentiating $P_tg(z)=\mathbb E g(M_tz+\xi_t)$ and applying H\"older's inequality with arbitrarily high moments give rapid decay,
\begin{equation}\label{eq:neutral-affine-decay}
 \sup_{t\le T}|D^jP_tg(z)|\le C_{T,j,N}(1+|z|)^{-N}
 \qquad (j,N\ge0).
\end{equation}
The same argument for $\mathcal I_qg$ and It\^o's formula give the backward equation $\partial_tP_tg=\mathcal I_qP_tg=P_t\mathcal I_qg$. For any finite measure $\eta$ annihilating $\mathcal I_q$ on $C_c^\infty(\R^2)$, we test the identity $\int\mathcal I_q\phi\,d\eta=0$ with $\phi=\chi_cP_tg$, where $\chi_c=1$ on $\{|z|\le c\}$ and $\chi_c=0$ on $\{|z|\ge2c\}$. Since the first-order coefficients of $\mathcal I_q$ grow at most linearly and the second-order coefficients at most quadratically, \eqref{eq:neutral-affine-decay} yields
\[
 \|\mathcal I_q(\chi_cP_tg)-\chi_c\mathcal I_qP_tg\|_\infty\longrightarrow0
 \qquad\text{uniformly for }t\le T
\]
as $c\to\infty$. Thus $\int\mathcal I_qP_tg\,d\eta=0$ and $\frac{d}{dt}\int P_tg\,d\eta=0$, so $\eta P_t=\eta$. Applied with $\eta=\eta_q$ through~\eqref{eq:neutral-inner-invariance}, this makes $\eta_q$ an invariant probability of $\mathcal I_q$ for $\zeta$-almost every $q$, which Proposition~\ref{thm:affine-no-stationary} rules out after the shift above. Hence $\zeta=0$ and $\nu=0$ for every vague sublimit. Testing against a continuous compactly supported function equal to one on $\{q\in C \mid |U|+|V|\le M\}$ completes the proof.
\end{proof}

\subsubsection{A corrected logarithm}

The next lemma constructs a corrected logarithm with constant positive drift for the two-dimensional quotient equation, depending smoothly on the amplitude $\sigma$.

\begin{lemma}\label{lem:neutral-angular}
For $\sigma>0$, let $L_\sigma\eqdef x\partial_y+\frac{\sigma^2}{2}y^2\partial_{xx}$ on $\R^2\setminus\{0\}$, and write $(x,y)=|(x,y)|(\cos\theta,\sin\theta)$. There is a smooth $\pi$-periodic function $k_\sigma(\theta)$, jointly smooth in $(\sigma,\theta)$, such that
\begin{equation}\label{eq:neutral-angular-growth}
 L_\sigma\bigl(\log|(x,y)|+k_\sigma(\theta)\bigr)=\sigma^{2/3}\lambda_0.
\end{equation}
All fixed-order derivatives of $k_\sigma$ are bounded on compact subsets of $(0,\infty)\times(\R/\pi\mathbb Z)$.
\end{lemma}
\begin{proof}
We solve the angular Poisson equation on $\R/\pi\mathbb Z$. The angular generator and radial drift are
\begin{gather*}
 L_\theta=X_0+\frac12X_1^2, \qquad
 X_0\eqdef \cos^2\theta\,\partial_\theta, \qquad
 X_1\eqdef -\sigma\sin^2\theta\,\partial_\theta,\\
 g(\theta)\eqdef \cos\theta\sin\theta+\frac{\sigma^2}{2}\sin^2\theta(\sin^2\theta-\cos^2\theta).
\end{gather*}
Away from $\sin\theta=0$, $X_1$ spans the tangent line, while at $\sin\theta=0$ we have $[X_0,[X_0,X_1]]=-2\sigma\,\partial_\theta$. Thus H\"ormander's condition holds~\cite{Hormander_1967}, and~\cite[Theorem 8.1]{Hairer_2008} gives the strong Feller property. For $c<0$, the controlled field $X_0+cX_1$ is strictly positive with full-turn time $\pi/\sqrt{|c|\sigma}$, so varying $c$ reaches any point at any positive time. By~\cite[Theorem 8.4 and Corollary 7.8]{Hairer_2008}, there is a unique stationary angular law $\mu_\sigma$. By~\cite[Assumption 1(ii) and Theorem 4.1]{MattinglyStuartTretyakov_2010}, there is a smooth $\pi$-periodic solution of
\[
 L_\theta k=\lambda-g,\qquad \lambda\eqdef \int g\,d\mu_\sigma.
\]
For the linear diffusion $dy_t=x_t\,dt$, $dx_t=\sigma y_t\,dB_t$, It\^o's formula gives
\[
 \log|(x_t,y_t)|+k(\theta_t)=\log|(x_0,y_0)|+k(\theta_0)+\lambda t+N_t,
 \qquad \langle N\rangle_t\le Ct.
\]
The martingale strong law yields $N_t/t\to0$, so every nonzero initial vector grows at rate $\lambda$, identifying $\lambda$ with the top Lyapunov exponent $\lambda_0\sigma^{2/3}$ from~\eqref{eq:frozen-orbit-exponent}. Finally, setting $x=(\sigma^2/2)^{1/3}x'$ reduces $L_\sigma$ to $(\sigma^2/2)^{1/3}L_{\sqrt2}$. Pulling back one fixed corrector for $L_{\sqrt2}$ and adding $\log|(x',y)|-\log|(x,y)|$ gives the smooth dependence on $\sigma$ and uniform derivative bounds.
\end{proof}

\subsubsection{Selection and stationary growth}

For the frozen equation~\eqref{leading-averaged-SDE}, the drift of $\log|y_t|$ is
\begin{equation}\label{eq:frozen-radial-drift}
 Q_q([s])
 \eqdef s_1s_2+\sum_{i=1}^2\left(\frac12|N_{q,i}s|^2-\langle s,N_{q,i}s\rangle^2\right)
 =\int Q_1(u,[s])\,m_q(du),
 \qquad |s|=1,
\end{equation}
where $Q_1$ is defined in~\eqref{eq:pw-leading-radial-drift}, and the second equality holds because $|N_ks|^2$ and $\langle s,N_ks\rangle^2$ are quadratic in $\bigl((B_k)_{12},(B_k)_{32}\bigr)$ and hence depend on the orbit average only through $\Sigma_q$ in~\eqref{eq:weighted-frozen-covariance}. The drift $Q_q$ is smooth on $\mathbb{RP}^2$ and vanishes at $[e_3]$.

\begin{proposition}\label{thm:neutral-all}
Every weak limit $\nu^0$ of the stationary family $\nu^\epsilon=(\Psi_\delta)_\#\mu^\epsilon$ has conditional laws $\nu_q$ from Lemma~\ref{thm:transported-disintegration} satisfying
\[
 \nu_q\{[e_3]\}=0,\qquad
 \int\int Q_1(u,[s])\,m_q(du)\,\nu_q(ds)=\int Q_q\,d\nu_q=\lambda(q)
\]
for $\pi$-almost every regular $q$, where $\lambda(q)$ is given in~\eqref{eq:frozen-orbit-exponent}. Moreover, for every compact $C\Subset q(R)$,
\begin{equation}\label{eq:neutral-all-occupation}
 \lim_{s_*\downarrow0}\limsup_{\delta\downarrow0}
 \nu^\epsilon\bigl\{q(u)\in C \mid \operatorname{dist}([s],[e_3])<s_*\bigr\}=0.
\end{equation}
\end{proposition}
\begin{proof}
We compute the stationary drift of a corrected logarithm $\Phi$ of the distance from $[e_3]$ twice, once along $\nu^\epsilon$, where truncating $\Phi$ at scale $\delta$ costs nothing in the limit by Lemma~\ref{lem:neutral-core}, and once along a frozen-stationary law, where any mass at $[e_3]$ lowers the growth below $\lambda(q)$. We work on a compact regular label set, enlarged to support smooth label cutoffs. Write $\Pi(s)\eqdef (s_1,s_2)$ for the quotient projection. Under $\overline{\mathcal L}_{1,q}$, the quotient $\Pi s$ has generator $L_{\sigma(q)}$, so with $k_q\eqdef k_{\sigma(q)}$ from Lemma~\ref{lem:neutral-angular}, It\^o's formula shows that the corrected logarithm on $\mathbb{RP}^2\setminus\{[e_3]\}$ satisfies
\begin{equation}\label{eq:neutral-global-log}
 \Phi(q,[s])\eqdef \log\frac{|\Pi s|}{|s|}+k_q([\Pi s]),
 \qquad \overline{\mathcal L}_{1,q}\Phi=\lambda(q)-Q_q.
\end{equation}

With the profile $\vartheta$ from~\eqref{eq:s71-profile}, define the regularized logarithm
\[
 \Phi_\delta\eqdef \log\delta+\vartheta\bigl(|(x_1,x_2)|/\delta\bigr)(\Phi-\log\delta)
\]
in the chart~\eqref{eq:neutral-chart} near $[e_3]$ and $\Phi_\delta\eqdef \Phi$ elsewhere. In the chart,
\[
 \Phi=\log|(x_1,x_2)|+k_q([x_1:x_2])-\frac12\log(1+x_1^2+x_2^2).
\]
Thus $|\Phi_\delta|\le C(1+|\log\delta|)$, and with base derivatives taken at fixed $(x_1,x_2)$,
\[
 |\partial_u^\alpha D_{(x_1,x_2)}^j\Phi_\delta|\le C_{\alpha,j}(|(x_1,x_2)|+\delta)^{-j}
 \quad (1\le j\le4),\qquad
 |\partial_u^\alpha\Phi_\delta|\le C_\alpha
 \quad (|\alpha|\ge1).
\]
By Lemma~\ref{thm:pw-generator},
\[
 \delta^{-1}\mathcal L_\delta=\delta^{-1}b\cdot\nabla_u+\mathcal L_1+\delta\mathcal S+\delta^2\mathcal R_\delta,
 \qquad
 \mathcal S\eqdef \frac12\sum_{k=1}^3(X_kY_k+Y_kX_k),
\]
where $\mathcal R_\delta$ has uniformly bounded smooth coefficients on compact regular sets. In the chart~\eqref{eq:neutral-chart}, the leading noise fields~\eqref{eq:neutral-exact-fields} are $X_k=x_2K_k\partial_{x_1}-x_2(B_k)_{32}(x_1\partial_{x_1}+x_2\partial_{x_2})$, which vanish to order one at $(x_1,x_2)=(0,0)$, so $\mathcal L_1$ has first- and second-order coefficients vanishing to orders one and two there. The difference $\mathcal L_1\Phi_\delta-\overline{\mathcal L}_{1,q}\Phi_\delta$ has zero orbit average. Let $\psi_\delta$ be its periodic corrector~\eqref{eq:fast-average-corrector}, which after the substitution $t\mapsto tT(q)$ reads
\[
 \psi_\delta(u,[s])=T(q)\int_0^1 t\,\bigl(\mathcal L_1\Phi_\delta-\overline{\mathcal L}_{1,q}\Phi_\delta\bigr)(\varphi_{tT(q)}u,[s])\,dt.
\]
Holding $[s]$ (and hence $(x_1,x_2)$) fixed along the orbit, Lemma~\ref{thm:periodic-correctors} gives $b\cdot\nabla_u\psi_\delta=\mathcal L_1\Phi_\delta-\overline{\mathcal L}_{1,q}\Phi_\delta$, and differentiation under this fixed-interval integral yields $|\partial_u^\alpha D_{(x_1,x_2)}^j\psi_\delta|\le C_{\alpha,j}(|(x_1,x_2)|+\delta)^{-j}$ for $0\le j\le2$. Consequently,
\begin{align*}
 |\delta\mathcal S\Phi_\delta|&\le C\left(\delta+\frac{\delta}{|(x_1,x_2)|+\delta}\right),\\
 |\delta^2\mathcal R_\delta\Phi_\delta|&\le C\left(\delta^2+\frac{\delta^2}{(|(x_1,x_2)|+\delta)^2}\right),
\end{align*}
while $|\delta\mathcal L_1\psi_\delta|+|\delta^2\mathcal S\psi_\delta|+|\delta^3\mathcal R_\delta\psi_\delta|\le C\delta$. For a smooth compactly supported label cutoff $a(q)$, since $\delta^{-1}\mathcal L_\delta a=\delta^2(\frac12\Delta-u\cdot\nabla)a$ and the noise derivatives of $\Phi_\delta-\delta\psi_\delta$ are bounded, the product rule gives
\begin{align*}
 &\left|\delta^{-1}\mathcal L_\delta\bigl[a(\Phi_\delta-\delta\psi_\delta)\bigr]
        -a(\lambda-Q_q)\right|\\
 &\qquad\le C_a\left[1_{\{|(x_1,x_2)|\le2\delta\}}
   +\frac{\delta}{|(x_1,x_2)|+\delta}
   +\frac{\delta^2}{(|(x_1,x_2)|+\delta)^2}
   +\delta+\delta^2|\log\delta|\right].
\end{align*}
Outside the chart, all derivatives of $\Phi_\delta$ and $\psi_\delta$ are uniformly bounded, giving the same $O(\delta)$ bound. Stationarity $\int\delta^{-1}\mathcal L_\delta[a(\Phi_\delta-\delta\psi_\delta)]\,d\nu^\epsilon=0$ and Lemma~\ref{lem:neutral-core} (splitting at $|(x_1,x_2)|\le M\delta$ and then letting $M\to\infty$) yield
\begin{equation}\label{eq:neutral-log-limit}
 \int a(q)\bigl(\lambda(q)-Q_q([s])\bigr)\,\nu^\epsilon(du,ds)\longrightarrow0.
\end{equation}

On the other hand, for any frozen-stationary probability $\varpi$ of $\overline{\mathcal L}_{1,q}$, choose smooth $\theta_N$ with $0\le\theta_N'\le1$, $\theta_N'=0$ below $-2N$, $\theta_N'=1$ above $-N$, and $|\theta_N''|\le C/N$. Then $\theta_N(\Phi)$ extends smoothly across $[e_3]$, and $\langle\sum_k(X_k\Phi)^2\rangle_q$ is bounded. Stationarity gives
\[
 0=\int_{\mathbb{RP}^2\setminus\{[e_3]\}}
   \left[\theta_N'(\Phi)(\lambda(q)-Q_q)
         +\frac12\theta_N''(\Phi)\left\langle\sum_{k=1}^3(X_k\Phi)^2\right\rangle_q\right]d\varpi.
\]
Sending $N\to\infty$ by dominated convergence and using $Q_q([e_3])=0$ yields $\int Q_q\,d\varpi=(1-\varpi\{[e_3]\})\lambda(q)$. Applying this to $\varpi=\nu_q$ from Lemma~\ref{thm:transported-disintegration} and comparing with~\eqref{eq:neutral-log-limit} gives
\[
 \int a(q)\lambda(q)\nu_q\{[e_3]\}\,\pi(dq)=0.
\]
Since $\lambda(q)>0$ by Lemma~\ref{lem:frozen-quotient-nonvanishing}, varying nonnegative cutoffs $a(q)$ forces $\nu_q\{[e_3]\}=0$ for $\pi$-almost every $q$, and hence $\int Q_q\,d\nu_q=\lambda(q)$, which matches $\int\int Q_1\,dm_q\,d\nu_q$ by~\eqref{eq:frozen-radial-drift}. Finally, if~\eqref{eq:neutral-all-occupation} failed, a tight subsequence would retain positive mass in shrinking closed tubes around $\{[e_3]\}$ over $C$, and the portmanteau theorem would give positive limiting mass on $\{[e_3]\}$, a contradiction.
\end{proof}

\subsection{The exact coefficient}\label{sec:exact-coefficient}

Proposition~\ref{thm:neutral-all} identifies the localized growth limit on compact regular subsets of $R$. To pass to the full Furstenberg--Khasminskii integral and prove Theorem~\ref{thm:exact-main}, we show that the frozen-orbit exponent $\lambda$ is positive and integrable against $\pi$, and use the localized adapted norm of Section~\ref{sec:two-sided-bounds} to remove the cutoff $\chi_\eta$ uniformly in $\epsilon$.

\begin{lemma}\label{lem:coefficient-positive-integrable}
For every regular label $q$,
\[
 \sigma(q)>0,\qquad
 0<\lambda(q)\leq C w(q)^{-2/3}.
\]
In particular, $\lambda\in L^1(\pi)$ and $\int\lambda\,d\pi\in(0,\infty)$.
\end{lemma}
\begin{proof}
Lemma~\ref{lem:frozen-quotient-nonvanishing} gives $\sigma(q)>0$. To bound $\sigma(q)$ above, recall~\eqref{eq:hessian-along-orbit}, $D^2\omega(u)\,b(u)=(\partial_E\omega\,I+\partial_F\omega\,\Lambda)b(u)$. By degree-one homogeneity of $\omega$, Euler's identity $2E\partial_E\omega+2F\partial_F\omega=\omega$ gives $\partial_E\omega+f\partial_F\omega=\omega/r^2$, and hence
\[
 \frac{1}{\omega}D^2\omega(u)\,b(u)
 =\frac{b(u)}{r^2}+\frac{\partial_F\omega}{\omega}(\Lambda-fI)b(u).
\]
For $F<\Lambda_2E$, \eqref{eq:explicit-period-frequency} gives $\omega=\sqrt{d_3c}\,\Omega(\kappa)$ with $a=r^2(f-\Lambda_1)$, $c=r^2(\Lambda_3-f)$, and $\kappa=d_1a/(d_3c)$. Since $1-\kappa=(-d_2)r^2(\Lambda_2-f)/(d_3c)$ and $\partial_F\kappa=2d_1(-d_2)r^2/(d_3c^2)$, the inequality $0<-\Omega'(\kappa)/\Omega(\kappa)<1/(2(1-\kappa))$ from~\eqref{eq:neutral-elliptic-signs} yields
\[
 \left|\frac{\partial_F\omega}{\omega}\right|
 =\left|-\frac{1}{c}+\frac{\Omega'(\kappa)}{\Omega(\kappa)}\partial_F\kappa\right|
 \le \frac{1}{c}+\frac{d_1}{c(\Lambda_2-f)}
 \le \frac{C}{r^2(\Lambda_3-f)(\Lambda_2-f)}.
\]
Because $|b(u)|\le Cr^2$ and $w(q)\asymp(f-\Lambda_1)(\Lambda_2-f)(\Lambda_3-f)$, it follows that $|\omega^{-1}D^2\omega\,b|\le C\bigl(1+(\Lambda_3-f)^{-1}(\Lambda_2-f)^{-1}\bigr)\le Cw(q)^{-1}$. Exchanging $(d_3,c)$ and $(d_1,a)$ gives the symmetric bound for $F>\Lambda_2E$. Squaring and averaging over $m_q$ yields $\sigma(q)\le Cw(q)^{-1}$ and therefore $\lambda(q)=\lambda_0\sigma(q)^{2/3}\le Cw(q)^{-2/3}$. Orbit averages depend smoothly on the regular label by the construction in Lemma~\ref{thm:periodic-correctors}. Thus $\lambda$ is measurable, and Lemma~\ref{lemma-7.5} \ref{item:integrability}, together with $\pi=q_\#\gamma$, gives integrability. Since $\lambda>0$ on the regular label space, which has full $\pi$-measure, $\int\lambda\,d\pi>0$.
\end{proof}

To remove the cutoff, we reuse the localized observable $G_\delta$ from the proof of Proposition~\ref{thm:upper-bound}. Recall from that proof the inner scale $a_\delta=\delta^{3/4}$, the outer radius $R_\delta=\sqrt{2\log(1/\delta)}$, the combined cutoff $\zeta_\delta=\phi_\delta\rho_\delta$, the localized norm defect $G_\delta=\zeta_\delta g_\delta$, where $g_\delta$ is the norm defect~\eqref{eq:upper-adapted-norm}, and its residual $E_\delta$ in~\eqref{eq:upper-compact-gauge}. On functions of $u$, $\mathcal L^\epsilon$ is the base part of~\eqref{eq:stationary-cartesian-generator}, and products involving the gauge are extended smoothly by zero outside their regular supports. The next lemma records the error estimate from that proof.

\begin{lemma}\label{lem:coefficient-cutoff-residual}
For every probability $\mu$ with base marginal $\gamma$ and $0<\delta\leq e^{-1}$,
\[
 \delta^{-1}\int|E_\delta|\,d\mu\leq o(1),\qquad \delta\downarrow0,
\]
where $o(1)$ is uniform over the projective conditional laws.
\end{lemma}
\begin{proof}
The proof of Proposition~\ref{thm:upper-bound} establishes \eqref{bound-error-estimate-order-delta} uniformly over all probability measures with base marginal $\gamma$. The estimates for $E_\delta$ use only this marginal condition and do not require $\mu$ to be stationary.
\end{proof}

\begin{lemma}\label{lem:coefficient-signed-tails}
Every family of stationary laws $\mu^\epsilon$ of $(u_t,[v_t])$ with base marginal $\gamma$ satisfies
\begin{equation}\label{eq:coefficient-signed-tails}
 \lim_{\eta\downarrow0}\limsup_{\epsilon\downarrow0}
 \epsilon^{-1/3}\left|\int(1-\chi_\eta)Q^\epsilon
 \,d\mu^\epsilon\right|=0.
\end{equation}
\end{lemma}
\begin{proof}
The tail weight $1-\chi_\eta$ is nonnegative and invariant under $b$ by Lemma~\ref{lem:s71-cutoff-invariance}, and its derivatives have compact regular support. Recall that $G_\delta$ is the localized norm defect and $Q^\epsilon+\mathcal L^\epsilon g_\delta$ the adapted logarithmic drift. Stationarity applied to $(1-\chi_\eta)G_\delta$ and~\eqref{eq:upper-compact-gauge} gives
\begin{align*}
 \int(1-\chi_\eta)Q^\epsilon\,d\mu^\epsilon
 &=\int(1-\chi_\eta)\bigl(\zeta_\delta(Q^\epsilon+\mathcal L^\epsilon g_\delta)+E_\delta \bigr)\,d\mu^\epsilon\\
 &\quad+\int G_\delta\mathcal L^\epsilon(1-\chi_\eta)\,d\mu^\epsilon
 +\epsilon\int\nabla(1-\chi_\eta)\cdot\nabla G_\delta\,d\mu^\epsilon.
\end{align*}
For fixed $\eta$ and sufficiently small $\delta$, $\zeta_\delta=1$ on a neighborhood of $\operatorname{supp}\nabla(1-\chi_\eta)$. There
\[
 |G_\delta|\leq C_\eta(1+|\log\delta|),\qquad
 |\nabla G_\delta|\leq C_\eta\delta^{-1},\qquad
 |\mathcal L^\epsilon(1-\chi_\eta)|\leq C_\eta\delta^3.
\]
These estimates, together with Lemmas~\ref{cutoff-removal-lemma} and~\ref{lem:coefficient-cutoff-residual}, imply
\[
 \left|\delta^{-1}\int(1-\chi_\eta)Q^\epsilon\,d\mu^\epsilon\right|
 \leq C\int(1-\chi_\eta)w^{-2/3}\,d\gamma
       +o(1)+C_\eta(\delta^2(1+|\log\delta|)+\delta).
\]
First let $\delta\downarrow0$. Then let $\eta\downarrow0$ and use Lemma~\ref{lemma-7.5} and dominated convergence.
\end{proof}

\begin{proof}[\textbf{Proof of Theorem~\ref{thm:exact-main}}]
Choose the top-exponent stationary family from Proposition~\ref{thm:stationary-family} and its PW images $\nu^\epsilon=(\Psi_\delta)_\#\mu^\epsilon$. Every sequence $\epsilon\downarrow0$ has a weakly convergent subsequence, since the base marginal is the fixed Gaussian and projective space is compact. Proposition~\ref{thm:neutral-all} and Lemma~\ref{thm:transported-disintegration} give
\begin{gather*}
 \nu^0(du,ds)=\pi(dq)\,m_q(du)\,\nu_q(ds),\\
 \nu_q\{[e_3]\}=0
 \quad\hbox{for }\pi\hbox{-almost every }q.
\end{gather*}
For fixed $\eta$, $\chi_\eta Q_1$ is bounded and continuous, with compact regular base support. Weak convergence, the disintegration above and Proposition~\ref{thm:neutral-all} therefore identify its limit along each such subsequence as
\[
 \int\chi_\eta Q_1\,d\nu^\epsilon
 \longrightarrow
 \int\chi_\eta(q)\lambda(q)\,\pi(dq).
\]
Every subsequential scalar limit is the same, so this convergence holds for the whole family. Lemmas~\ref{thm:cartesian-pw-comparison} and \ref{thm:pw-effective-observable} give
\begin{equation}\label{eq:coefficient-local-limit}
 \lim_{\epsilon\downarrow0}\epsilon^{-1/3}
 \int\chi_\eta Q^\epsilon\,d\mu^\epsilon
 =\int\chi_\eta\lambda\,d\pi.
\end{equation}
We now remove the cutoff. The stationary formula~\eqref{eq:stationary-top-FK}, the local limit above, Lemma~\ref{lem:coefficient-signed-tails}, Lemma~\ref{lem:coefficient-positive-integrable}, and dominated convergence, applied as $\epsilon\downarrow0$ and then $\eta\downarrow0$, yield
\[
 \lim_{\epsilon\downarrow0}\epsilon^{-1/3}\lambda_1^\epsilon
 =\int\lambda(q)\,\pi(dq)
 =\lambda_0\int\sigma(q)^{2/3}\,\pi(dq)=c_0\in(0,\infty).\qedhere
\]
\end{proof}

\begin{acknowledgements}
Both authors were partially supported by the National Science Foundation under CAREER Award DMS-2443774. SP was also supported by an Alfred P. Sloan Research Fellowship.
\end{acknowledgements}

\begingroup
\subsection*{Declaration of AI use}
\small This work is part of K.K.'s dissertation research and was carried out by the authors over an extended period. The central mathematical ideas, the overall proof strategy, and the principal mathematical developments of this work are the authors' original contributions. During the preparation of the manuscript, large language models were used to assist with mathematical exploration, proof structuring and verification checks, prose editing, \LaTeX{} typesetting, and the code used to generate the figures. All mathematical arguments, calculations, and claims were verified by the authors, who take full responsibility for the content of the paper.
\endgroup

\bibliographystyle{bbpaper}
\begingroup \small
\bibliography{References}
\endgroup
\end{document}